\documentclass[reqno]{amsart}
\usepackage{amsmath,amssymb,bm,amsthm,mathrsfs,mathtools,enumitem}
\usepackage[utf8]{inputenc}
\usepackage{graphicx}
\usepackage{hyperref}
\usepackage{tikz-cd}
\usetikzlibrary{cd}

\usepackage[colorinlistoftodos]{todonotes}

\theoremstyle{plain}
\newtheorem{theorem}{Theorem}[section]
\newtheorem{proposition}[theorem]{Proposition}
\newtheorem{lemma}[theorem]{Lemma}
\newtheorem{corollary}[theorem]{Corollary}

\theoremstyle{definition}
\newtheorem{definition}[theorem]{Definition}

\newtheorem{remark}[theorem]{Remark}
\newtheorem*{remark*}{Remark}

\newcommand{\sslash}{\mathbin{/\mkern-6mu/}}

\newcommand{\R}{\mathbb{R}}
\newcommand{\C}{\mathbb{C}}
\newcommand{\N}{\mathbb{N}}
\newcommand{\K}{\mathbb{K}}
\newcommand{\SL}{\mathrm{SL}}
\newcommand{\M}{\mathrm{M}}
\newcommand{\nn}{\nonumber}

\title[$L^p$-improving for well-curved surfaces]{$L^p$-improving for averaging with well-curved surfaces of codimension $2$ in $\mathbb{R}^{n}$, $n$ even}
\date{}

\author{Spyridon Dendrinos}
\address[S. Dendrinos]{School of Mathematical Sciences, University College Cork, Cork, Ireland}
\email{sd@ucc.ie}

\author{Andrei Musta\c{t}\u{a}}
\address[A. Musta\c{t}\u{a}]{School of Mathematical Sciences, University College Cork, Cork, Ireland}
\email{andrei.mustata@ucc.ie}

\author{Marco Vitturi}
\address[M. Vitturi]{Department of Mathematics, Munster Technological University, Cork, Ireland}
\email{marco.vitturi@mtu.ie}

\begin{document}

\begin{abstract}
We consider the affine invariant measure of Gressman \cite{Gressman2018}, which dominates any measure supported on a submanifold that satisfies an endpoint $L^p$-improving convolution estimate, and use it to define a well-curved submanifold -- one where the density of the affine invariant measure is bounded uniformly from below. We prove that, indeed, averaging on a well-curved submanifold of codimension $2$ in even ambient dimension, that is given as a graph of a polynomial, gives endpoint $L^p$-improving. We use notions of Geometric Invariant Theory to give a geometric structure to our proof.
\end{abstract}

\maketitle

\tableofcontents

\section{Introduction}

The role of curvature-type quantities for operators such as averaging on a surface or Fourier restriction, is well documented and widely known in harmonic analysis. The quantity is Gaussian curvature for the case of hypersurfaces and torsion for the case of curves. When these quantities are bounded below by a positive constant, it is known that one has best possible $L^p$-improving bounds and in that sense one is dealing with a well-curved or non-degenerate surface. However, for intermediate dimensions, the analogous quantities have been largely elusive over a long period of time. We will not attempt an exhaustive history of this subject, but instead highlight a couple of articles that have especially influenced our point of view.

The first such article is \cite{OberlinMich}. Here, D. Oberlin follows the simple observation made earlier in \cite{Oberlin2000}, that if $\lambda$ is a non-negative Borel measure on $\R^n$ and the convolution estimate
\begin{equation}  \label{conv}
\|\lambda \ast f \|_q \le C \|f\|_p
\end{equation}
holds for some $1\le p, q \le \infty$ and for all $f\in L^p(\R^n)$, then
\begin{equation} \label{Oberlincondition}
\lambda(R) \le C |R|^{\alpha/n}
\end{equation}
for any rectangle $R\subset \R^n$, where $\alpha = n(1/p-1/q)$. The same condition with a different exponent $\alpha$ is necessary for $L^p-L^q$ boundedness of the Fourier restriction operator. Condition \eqref{Oberlincondition} can be viewed as analogous to the isodiametric inequality
\begin{equation} \label{isodiam}
\mathcal{H}^d(\gamma(E)) \le C_{d,n,\deg \gamma}  (\textrm{diam} \, \gamma(E))^d,
\end{equation}
for polynomial maps $\gamma:\R^d \to \R^n, d\le n$, and any Borel set $E\subset \R^d$.\footnote{Inequality \eqref{isodiam} is a consequence of the multi-dimensional generalisation of the Crofton formula and Bezout's theorem (see Federer \cite{Fed} 2.10.5, 2.10.15 and 3.2.26, and Mattila \cite{Mat} 5.14).}

In \cite{OberlinMich}, by analogy with the definition of Hausdorff measure, Oberlin uses the Carath\'eodory construction to define, for $\alpha >0$,
\[
A^\alpha (E) := \lim_{\delta\to 0^+} \inf \bigg\{ \sum_{j=1}^\infty |R_j|^{\alpha/n} : E \subset \bigcup_{j=1}^\infty R_j, \, R_j \, \textrm{rectangles}, \, \textrm{diam} \, R_j < \delta \bigg\};
\]
$A^\alpha$ is an outer measure on $\R^n$ that restricts to a measure on the Borel subsets of $\R^n$, and ought to satisfy \eqref{Oberlincondition} when restricted to images of polynomial maps $\gamma:\R^d \to \R^n, d\le n$, for particular exponents $\alpha(d,n)$. By analogy with Hausdorff measure and dimension, these exponents should be equal to the affine dimension $\dim_a$,
\[
\dim_a(E) := \inf \{ \alpha>0 : A^\alpha(E) <\infty \},
\]
of a sufficiently smooth $d$-dimensional submanifold of $\R^n$. 

When $d=1$ or $d=n-1$, the Radon--Nikodym derivatives of $A^{2/(n+1)}$ and $A^{n(n-1)/(n+1)}$ with respect to $\mathcal{H}^1$ and $\mathcal{H}^{n-1}$, respectively, are equal to certain powers of torsion in the former case and Gaussian curvature in the latter (all the above measures being restricted to the submanifold). Indeed, the corresponding convolution operators with $1$ and $n-1$ dimensional surface measure weighted by these geometric quantities are known to satisfy the widest possible $L^p - L^q$ bounds and, on the critical edge, the above weights are the largest possible with which one can obtain such bounds (see \cite{CDSS,DLW,DS,Gressman2013,Oberlin2000,St}). It is natural to expect the same behaviour in intermediate dimensions.

This brings us to the fundamental work of Gressman \cite{Gressman2018}, where, given a $d$-dimensional submanifold $\Sigma$ of $\mathbb{R}^n$, he constructs a unique (up to multiplicative constants) equi-affine invariant\footnote{That is, if $T$ is an affine transformation of $\mathbb{R}^n$ that preserves volumes and $\mu'$ is the measure corresponding to $T(\Sigma)$ one has $\mu'(T(E)) = \mu(E)$ for all Borel sets $E$.} measure $\mu$, supported on $\Sigma$ and absolutely continuous with respect to $\mathcal{H}^d$. Moreover, $\mu$ satisfies \eqref{Oberlincondition} for $\alpha=dn/Q(d,n)$, $Q(d,n)$ being the ``homogeneous dimension" defined in \cite{Gressman2018}, and is the largest such measure up to multiplicative constants. Details of this construction will be provided in Section \ref{subsection:affine_invariant_measure}, however it is important to note that Gressman defines $\mu$ by constructing the density of $\mu|_\Sigma$. It turns out that $\mu|_\Sigma$ is, up to a multiplicative constant equal to $A^\alpha|_\Sigma$ for $\alpha=dn/Q(d,n)$; see \cite{Gressman2022} Sections 1.2 (Example 3), 3.2 and 4. Knowing the density allows us to give a definition of a well-curved submanifold (previously it was not even known what the affine dimension of a smooth $d$-dimensional submanifold of $\R^n$ is, except for $d=1, n-1$). Furthermore, using it as a weight and integrating on the submanifold with respect to $\mu|_\Sigma$, could allow us to obtain uniform $L^p$-improving estimates as has been done for curves and hypersurfaces. 

\subsection{Main result}\label{subsection:main_results}


In order to highlight the input of Geometric Invariant Theory (GIT) to this circle of problems and present GIT notions in a way that is accessible to analysts, we focus on what can be achieved by the simple inflation argument in \cite{Gressman2022}. To this end, we consider polynomial surfaces of co-dimension $2$ in even ambient dimension, that are given by graphs. We believe that the odd ambient dimension case can be treated in a similar way, but with a more complicated inflation argument following the analysis in \cite{GressmanKakeya}.

To state our main result, we first need to define a {\it well-curved} submanifold in terms the affine invariant measure described in Section \ref{subsection:affine_invariant_measure}.

\begin{definition}\label{definition:well-curved}
Given an embedded $d$-dimensional submanifold $\Sigma$ of $\mathbb{R}^n$, which is the image of an embedding $\phi : \Omega \to \R^n$, with $\Omega$ an open subset of $\R^d$, we say that $\Sigma$ is \emph{well-curved} if the Radon-Nikodym derivative of the measure $\nu_\mathcal{A}$, defined in Section \ref{subsection:affine_invariant_measure}, with respect to Lebesgue measure on $\R^d$ is bounded below by a positive constant uniformly on $\Omega$.
\end{definition}

We may now state our main theorem.

\begin{theorem}\label{theorem:main}
Let $\phi : \Omega \to \R^n$, with $\Omega$ an open subset of $\R^{n-2}$ and $n$ even, be given by $\phi(t) = (t, \varphi_1(t), \varphi_2(t))$ for $t\in\R^{n-2}$ and polynomials $\varphi_1, \varphi_2$. If $\phi(\Omega)$ is well-curved, in particular if the measure $\nu_\mathcal{A}$ defined in Section \ref{subsection:affine_invariant_measure} satisfies
\[
\frac{d\nu_\mathcal{A}}{d\mathcal{L}} \ge c >0,
\]
then the operator $T_\phi$ defined by
\[
T_\phi f (x)= \int_\Omega f (x-\phi(t)) \, dt
\]
for $f\in L^{(n+2)/n}$, satisfies the restricted strong-type endpoint inequality
\begin{equation} \label{restrictedstrongtype}
\|T_{\phi}\mathbf{1}_{E}\|_{L^{(n+2)/2}} \le C c^{-1} |E|^{n/(n+2)} \quad \text{for all Borel }E \subset \mathbb{R}^{n} 
\end{equation}
with $C$ depending only on $n$ and $\deg \phi$.
\end{theorem}
The necessity of the well-curvedness condition in the statemet follows readily from the characterisation of the affine invariant measure $\mu$ given in \cite{Gressman2018} in terms of \eqref{Oberlincondition}. We include the argument for completeness.
\begin{proof}[Proof of the necessity of well-curvedness in Theorem \ref{theorem:main}]
Let, for any Borel set $E\subset\R^n$,
\[
\lambda(E) := \int_\Omega \mathbf{1}_E (\phi(t)) \, dt.
\]
It was observed in \cite{Oberlin2000} that the restricted strong-type inequality 
\begin{equation}\label{eq:restricted_strong_type_endpoint} \|T_{\phi}\mathbf{1}_{E}\|_{L^{(n+2)/2}} \le C |E|^{n/(n+2)} \quad \text{for all Borel }E \subset \mathbb{R}^{n} 
\end{equation}
implies that if $R$ is an arbitrary rectangle then
\begin{equation}\label{eq:Oberlin_condition_surface_measure}
\lambda(R) \lesssim C |R|^{(n-2)/(n+2)},
\end{equation}
the implicit constant in ``$\lesssim$" being an absolute constant. Indeed, \eqref{eq:restricted_strong_type_endpoint} implies the restricted weak-type inequality
\[ \langle \mathbf{1}_{E} \ast \lambda, \mathbf{1}_F\rangle \le C |E|^{n/(n+2)} |F|^{n/(n+2)}, \]
which for $E = F = R$ becomes
\[ \int_{\R^n} \mathbf{1}_R \ast \mathbf{1}_R \, d\lambda \le C |R|^{2n/(n+2)}; \]
however, as $R$ is a rectangle we have $ \mathbf{1}_R \ast \mathbf{1}_R \gtrsim |R| \mathbf{1}_R$, and the claim follows.\par 
Now, it was shown in \cite{Gressman2018} Section 4 that the affine invariant measure $\mu$ dominates (up to a constant) any measure supported on $\phi(\Omega)$ that satisfies \eqref{eq:Oberlin_condition_surface_measure}, in particular
\[ \lambda \lesssim_n C \mu. \]
Hence $d\mu/d\lambda$ is bounded from below, which is to say that $\phi(\Omega)$ is well-curved.
\end{proof}

\subsection{Structure of the proof}
In Section \ref{preliminaries} we revisit the works of Gressman, \cite{Gressman2018} and \cite{Gressman2022}. In Section \ref{subsection:affine_invariant_measure} we present the construction of the affine invariant measure, focusing on the type of submanifolds under consideration in this article. In particular we define the affine curvature tensor $\mathcal{A}^\phi_p$ and the affine invariant measure which, when restricted to a submanifold has a density given in terms of an infimum over $\SL(\R^{n-2})$ of the norm of elements of an orbit created by an action of $\SL(\R^{n-2})$ on $\mathcal{A}^\phi_p$. In Section \ref{inflation} we present the inflation method of \cite{Gressman2022} which leads to an $L^p$-improving estimate provided a certain nonconcentration inequality holds. In the remainder of Section \ref{preliminaries} we give the definition of the so-called $\Phi$-Hausdorff measure, which is the largest measure satisfying the nonconcentration inequality. In Sections \ref{derPhi}, \ref{Bt}, we express the density of the $\Phi$-Hausdorff measure in terms of an infimum over $\SL(\R^{n-2})$ of the norm of elements of an orbit created by an action of $\SL(\R^{n-2})$ on another functional, $\mathcal{B}_t$. Then, in Sections \ref{funrel} and \ref{properties}, we explore the relationship between the two functionals $\mathcal{A}^\phi_p$ and $\mathcal{B}_t$ and construct an explicit map $\mathcal{F}$ that maps the former to the latter. Expessing the densities in terms of infima leads us directly to the notions of unstability/semistability of Geometric Invariant Theory (GIT). 

We show, in Section \ref{GIT}, that our main theorem reduces to a comparison of the two above densities (and hence of the two measures). This in turn reduces to showing that $\mathcal{F}$ maps semistable $\mathcal{A}^\phi_p$ to semistable $\mathcal{B}_t$. In doing so, we introduce various concepts of GIT, such as GIT quotients and the Hilbert-Mumford criterion which are essential for understanding the overall strategy of the subsequent proof. In particular, our proof is based on the simple fact (Lemma \ref{zerotozero}) that, under certain invariance conditions, a polynomial map between cones will map semistable points to semistable points if $0$ is the only point that is mapped to $0$. This is not true for the map $\mathcal{F}$, however we exploit invariance properties of $\mathcal{F}$ to express it as a composition of maps $\mathcal{G} \circ \tilde{\Psi}$, where $\mathcal{G}$ will turn out to satisfy $\mathcal{G}^{-1}(0)=0$ and $\Psi$ is a quotient map. Hence it will be important to understand what is mapped to zero in a GIT quotient (in other words what points are unstable for a certain action). 

In Section \ref{section:matrixform} we carefully analyse the structure of matrices of the form $sA+tB$, where $\det (sA+tB)\equiv 0$. The analysis culminates with the structural Corollary \ref{matrixform} which will then be used in Sections \ref{section6} and \ref{section:algorithm}. In Section \ref{section6}, we first observe that semistability of the affine curvature tensor is equivalent to semistability of pairs of symmetric matrices $A, B$ (which are the Hessians of $\varphi_1, \varphi_2$ evaluated at a point). We then use a characterisation of semistability of such pairs, that can be found in \cite{DMV}, in terms of the multiplicity of roots of the polynomial $(s,t) \mapsto \det(sA+tB)$ and show that the same characterisation holds for semistability of pairs of arbitrary (not necessarily symmetric) matrices. All in all, this allows us to say that if a submanifold is well-curved at a point, then the pair of Hessians of the polynomials $\varphi_1, \varphi_2$, coming from the embedding $\phi$, are semistable as elements in $\M_{n-2} \times \M_{n-2}$ under the product actions of left multiplication by elements of $\SL(\C^{n-2})$, right multiplication by elements of $\SL(\C^{n-2})$, and an $\SL(\C^2)$ action.

In Section \ref{section7} we exploit the fact that $\tilde{\mathcal{F}}$ (which is simply $\mathcal{F}$ with the enlarged domain of arbitrary pairs of matrices) is invariant under left multiplication and the $\SL(\C^2)$ action, so we have $\tilde{\mathcal{F}} = \mathcal{G} \circ \tilde{\Psi}$, where $\tilde{\Psi}$ is the double quotient map for the left multiplication and the $\SL(\C^2)$ actions. We characterise the unstable points under these two actions, which are precisely the points that are mapped to $0$ by $\tilde{\Psi}$. Finally, in Section \ref{section:algorithm} we describe an algorithm that shows that $\mathcal{G}^{-1}(0)=0$.

There is an overlap between Sections \ref{section7} and \ref{section:algorithm} and Gressman's recent work \cite{G2024}, in particular Theorem 2 therein, in which $L^p$-improving is obtained as a consequence of semistability of elements of $\M^{n-2}\times \M^{n-2}$ under the same actions that we consider in Section \ref{section6}. However, applying Theorem 2 of \cite{G2024} as stated, would not give us the dependence of \ref{restrictedstrongtype} on the lower bound $c$ of the density of the affine invariant measure; an important part of Theorem \ref{theorem:main}, for example in view of obtaining $L^p$-improving results for convolution with the affine invariant measure restricted to a submanifold. We have not undertaken to see if the same dependence on $c$ is implicit in the proof of Theorem 2 of \cite{G2024}, which in turn uses the testing condition of \cite{Gressman2025}. Our method of proof relies on the direct and elementary Lemma \ref{zerotozero}, whose only condition is that a map only maps $0$ to $0$.

\subsection*{Notation}
We will make use of multi-index notation: for $m \in \mathbb{N}$ fixed, a multi-index is any $\bm{\alpha} = (\alpha_1, \ldots, \alpha_m) \in \mathbb{N}^m$; the ``length'' of the multi-index is $|\bm{\alpha}| := \alpha_1 + \ldots + \alpha_m$. Given a multi-index $\bm{\alpha}$, by $\partial^{\bm{\alpha}}$ we will denote the derivative on $\mathbb{R}^m$ of order $|\bm{\alpha}|$ given by
\[ \partial^{\bm{\alpha}} := \partial_1^{\alpha_1} \cdots \partial_m^{\alpha_m}. \]
We will also make use of multi-indices of higher order, denoted by an underline: thus if $\bm{\underline{\alpha}} = (\bm{\alpha}_1, \ldots, \bm{\alpha}_k) \in (\mathbb{N}^m)^{k}$ and $f$ is a function in the variables $(t_1, \ldots, t_k) \in (\mathbb{R}^m)^k$, by $\partial^{\bm{\underline{\alpha}}}$ we denote the differential operator
\[ \partial^{\bm{\underline{\alpha}}}f := \partial_{t_1}^{\bm{\alpha}_1} \cdots \partial_{t_k}^{\bm{\alpha}_k}f, \]
where each $\partial_{t_j}^{\bm{\alpha}_j}$ is a differential operator on $\mathbb{R}^m$ of order $|\bm{\alpha}_j|$ acting on the variable $t_j$ as defined above. For such multi-indices we let $|\bm{\underline{\alpha}}|:= |\bm{\alpha}_1| + \ldots + |\bm{\alpha}_k|$.

By $A\lesssim B$, we mean $A\le CB$, where $C$ is a constant whose dependence we either make explicit in the text or we include as suffixes to the symbol $\lesssim$. By $A\sim B$ we mean $A\lesssim B$ and $A\gtrsim B$.

\section{Preliminaries: measures and $L^p$-improving estimates} \label{preliminaries}
In this section we will introduce the two main objects of our study -- the affine invariant measure of \cite{Gressman2018} and the weighted $\Phi$-Hausdorff measure of \cite{Gressman2022}. The general constructions will be outlined for completeness, but we will quickly specialise them to the surfaces we are interested in. We remind the reader that our task will be to show that the measures constructed in Sections \ref{subsection:affine_invariant_measure} and \ref{subsection:weighted_Hausdorff_measure} are comparable.
\subsection{Construction of the affine invariant measure}\label{subsection:affine_invariant_measure}
To avoid making the exposition too cumbersome, we will limit ourselves to the case of submanifolds of low codimension. Specifically, we will only consider $d$-dimensional submanifolds of codimension at most $d(d+1)/2$.\footnote{This has to do with the fact that there are $d(d+1)/2$ distinct monomials of degree $2$ in variables $X_1,\ldots,X_d$.} The construction we will describe extends with little effort to surfaces of larger codimension, but the notation required quickly becomes unwieldy; we direct instead the reader to \cite{Gressman2022} for the most general construction. The exposition below is largely borrowed from our article \cite{DMV}.\par
There are two main elements to the construction: the first one is a way to construct a density from a given $Q$-linear functional; the second one is a choice of a good $Q$-linear functional which enjoys affine invariance and captures the notion of (affine) curvature. First of all, some notation needs to be introduced. We let $\Lambda$ be a $Q$-linear functional on a vector space $V$ of finite dimension (that is, $\Lambda$ is an element of $(V^{\ast})^{\otimes Q}$); we let $\rho^Q$ denote the action of the special linear group $\SL(V)$ on $(V^{\ast})^{\otimes Q}$ given by 
\begin{equation}\label{eq:rho_action}
(\rho^Q_M \Lambda)(\bm{v}_1, \ldots, \bm{v}_Q) :=  \Lambda(M^{\top}\bm{v}_1, \ldots, M^{\top}\bm{v}_Q) 
\end{equation}
for any $M \in \SL(V)$ and any $\bm{v}_j \in V$. For $(\bm{v}_1, \ldots, \bm{v}_d)$ a choice of $d$ vectors in $V$, where $d = \dim V$, we let 
\[ \| \Lambda \|_{(\bm{v}_1, \ldots, \bm{v}_d)} := \| (\Lambda(\bm{v}_{j_1}, \ldots, \bm{v}_{j_Q}))_{j_1,\ldots, j_Q \in \{1, \ldots, d\}}\|, \]
where $\|\cdot\|$ denotes an arbitrary choice of norm on $\mathbb{R}^{d^Q}$. For instance, if one picks the $\ell^{\infty}$ norm then
\[ \| \Lambda \|_{(\bm{v}_1, \ldots, \bm{v}_d)} = \max_{\substack{j_1,\ldots, j_Q \\ \in \{1, \ldots, d\}}} |\Lambda(\bm{v}_{j_1}, \ldots, \bm{v}_{j_Q})|. \]
We will keep this choice below for the sake of fixing the norm once and for all.\par 
With this notation in place, one has the following lemma that allows to construct a density out of $\Lambda$.
\begin{lemma}[Prop. 1 of \cite{Gressman2022}]\label{lemma:density_construction}
Let $V$ be a real vector space with $d = \dim V$ and let $\Lambda \in (V^{\ast})^{\otimes Q}$ be a $Q$-linear functional on $V$. Then there is a constant $c_{\Lambda} \geq 0$ such that for every $\bm{v}_1,\ldots, \bm{v}_d$
\begin{equation}\label{eq:GIT_density_construction}
\inf_{M \in \SL(V)} \| \rho^Q_M \Lambda\|_{(\bm{v}_1, \ldots, \bm{v}_d)}^{d/Q} = c_{\Lambda} |\det\begin{pmatrix}
\bm{v}_1 & \cdots & \bm{v}_d
\end{pmatrix}|. 
\end{equation}
\end{lemma}
The lemma comes with the important caveat that the constant $c_\Lambda$ could vanish (this will correspond to the surface being ``flat'' at a point).\par
The multi-linear functional to which Lemma \ref{lemma:density_construction} will be applied to what is called the \emph{affine curvature tensor} and in the case of surfaces of low codimension $r$ (where $r \leq d(d+1)/2$, as specified above) it is defined as follows. Let $\phi : \Omega \to \mathbb{R}^{d+r}$ be an embedding of a $d$-dimensional manifold into $\mathbb{R}^{d+r}$ and for a fixed $p \in \Omega$ consider vector fields $X_1,\ldots, X_{d}, Y_1, Z_1, \ldots, Y_r, Z_r$ defined in a neighbourhood of $p$. Then we define the {\it affine curvature tensor} $\mathcal{A}_{p}^{\phi}$ to be
\begin{equation}\label{eq:A_definition}
\begin{aligned}
&\mathcal{A}_{p}^{\phi}(X_1,\ldots, X_{d}, Y_1, Z_1, \ldots, Y_r, Z_r) \\
& \hspace{1em} := \det \begin{pmatrix}
X_1 \phi(p) & \ldots & X_d \phi(p) & Y_1 Z_1 \phi(p) & \cdots & Y_r Z_r \phi(p)
\end{pmatrix}.
\end{aligned} 
\end{equation}
It can be shown that $\mathcal{A}_{p}^{\phi}$ is indeed a tensor, in the sense that its value depends only on the value of the vector fields at $p$ (see Prop. 2 of \cite{Gressman2022}); therefore $\mathcal{A}_{p}^{\phi}$ can be identified with an element of $((T_p \Omega)^{\ast})^{\otimes (d+2r)}$, that is, with a $(d+2r)$-linear functional on the tangent space at $p$. Heuristically, the affine curvature tensor probes the Taylor expansion of $\phi$ around any given point. It has moreover the important property of being \emph{equi-affine invariant}, meaning that if $T$ is any affine transformation of $\mathbb{R}^{d+r}$ that preserves volumes, then we have $\mathcal{A}_{p}^{T\circ \phi} = \mathcal{A}_{p}^{\phi}$.\par
Combining Lemma \ref{lemma:density_construction} with the affine curvature tensor one can then first construct a measure on $\Omega$ as follows. Define the density 
\[ \delta_{\mathcal{A}}^{p} (X_1,\ldots, X_d) := \inf_{M \in \SL(T_p \Omega)} \|\rho^{d+2r}_M \mathcal{A}_{p}^{\phi}\|_{(X_1,\ldots,X_d)}^{d/(d+2r)}. \]
For a ball $B \subset \mathbb{R}^d$ and a coordinate chart $\varphi : B \to \Omega$, we let
\[ \int_{\varphi(B)} g \,d\nu_{\mathcal{A}} := \int_{B} g(\varphi(y)) \,\delta_{\mathcal{A}}^{\varphi(y)}(d\varphi(\partial_{1}), \ldots, d\varphi(\partial_{d}))\,dy_1 \ldots \,dy_d, \]
for any nonnegative Borel function $g$ supported on $\varphi(B)$, where $\partial_j = \partial_{y_j}$. Finally, we define the \emph{affine invariant measure} $\mu_{\mathcal{A}}$ by 
\[ \int_{\R^{d+r}} f \,d\mu_{\mathcal{A}} := \int_{\Omega} f \circ \phi \,d\nu_{\mathcal{A}}, \]
for any nonnegative Borel function $f$ on $\R^{d+r}$. By Lemma \ref{lemma:density_construction}, the definition of $\nu_{\mathcal{A}}$ is consistent on overlapping charts, giving a measure on the whole $\Omega$; moreover, it is not hard to see that 
$\mu_{\mathcal{A}}$ inherits the equi-affine invariance of $\mathcal{A}_{p}^{\phi}$. \par 
We will be working with an embedding of the form $\phi(\xi) := (\xi, \varphi_1(\xi), \ldots, \varphi_r(\xi))$ with $\xi \in \Omega$, $\Omega$ an open subset of $\R^d$. We see then that the measure $\nu_{\mathcal{A}}$ is given by 
\[ \int_\Omega g \,d\nu_{\mathcal{A}} = \int_\Omega g(\phi(\xi))\, \delta^{\xi}_{\mathcal{A}}(\partial_1, \ldots, \partial_d) \,d\xi, \]
and will be made more explicit below. Identifying matrices with linear maps on the space of derivatives, let us write $(M \partial)_j := M^{\top} \partial_j$; thus if $M_{ij}$ denotes the $(i,j)$-entry of $M$, we have $(M\partial)_j = \sum_{k=1}^{d} M_{jk}\partial_k$. Expanding the definitions, we have for the density $d\nu_{\mathcal{A}}/d\xi$
\begingroup
\allowdisplaybreaks	
\begin{align*}
&\frac{d \nu_{\mathcal{A}}}{d\xi} = \delta^{\xi}_{\mathcal{A}}(\partial_1, \ldots, \partial_d) \\
& = \bigg[ \inf_{M \in \SL(\mathbb{R}^d)} \max_{\substack{i_1, \ldots, i_{d} \\ j_1, \ldots, j_r \\ k_1, \ldots, k_r}} \Big|\det \big(\begin{matrix}
(M \partial)_{i_1} \phi(\xi) & \cdots & (M\partial)_{i_d}\phi(\xi) \end{matrix} \\
& \hspace{7em} \begin{matrix} (M\partial)_{j_1}(M\partial)_{k_1} \phi(\xi) & \cdots & (M\partial)_{j_r}(M\partial)_{k_r} \phi(\xi)
\end{matrix}\big)\Big| \bigg]^{d/(d+2r)}.
\end{align*}
\endgroup
The expression simplifies significantly due to the special form of $\phi$. Indeed, observe that the first $d$ components of each vector $(M\partial)_i \phi$ correspond to the $i$-th column of $M^{\top}$, and the first $d$ components of $(M\partial)_{j_1}(M\partial)_{j_2} \phi$ are instead identically zero; therefore the determinant vanishes unless $(i_1, \ldots, i_d)$ is a permutation of $(1,\ldots, d)$. Since $\det M = 1$ we obtain for the determinants in the last expression
\begingroup
\allowdisplaybreaks
\begin{align*}
& \det \begin{pmatrix}
(M \partial)_{i_1} \phi(\xi) & \hspace{-0.3em} \cdots \hspace{-0.3em} & (M\partial)_{i_d}\phi(\xi) & \hspace{-0.3em} (M\partial)_{j_1}(M\partial)_{k_1}\phi(\xi) & \hspace{-0.3em} \cdots \hspace{-0.3em} & (M\partial)_{j_r}(M\partial)_{k_r} \phi(\xi)
\end{pmatrix} \\
& = \det \begin{pmatrix}
(M\partial)_{j_1}(M\partial)_{k_1} \varphi_1(\xi) & \cdots & (M\partial)_{j_r}(M\partial)_{k_r} \varphi_1(\xi) \\
\vdots & \ddots & \vdots \\
(M\partial)_{j_1}(M\partial)_{k_1} \varphi_r(\xi) & \cdots & (M\partial)_{j_r}(M\partial)_{k_r} \varphi_r(\xi)
\end{pmatrix}.
\end{align*} 
\endgroup
\begin{remark}
When $\varphi_1,\ldots, \varphi_r$ are quadratic forms the last expression is clearly independent of $\xi$ and thus we see that $d\nu_{\mathcal{A}}/d\xi$ is a constant. According to Definition \ref{definition:well-curved} the surface $\Sigma$ is well-curved if this constant is non-zero.
\end{remark}
The expression can be massaged further: it is immediate that 
\[ (M\partial)_{j}(M\partial)_{k} \varphi_i(\xi) = (M \nabla^2 \varphi_i(\xi) M^{\top})_{j,k}, \]
and therefore the maximum above coincides with 
\[  \max_{\substack{j_1, \ldots, j_r \\ k_1, \ldots, k_r}} \begin{vmatrix}
(M \nabla^2 \varphi_1 M^{\top})_{j_1, k_1} & \cdots & (M \nabla^2 \varphi_1 M^{\top})_{j_r, k_r} \\
\vdots & \ddots & \vdots \\
(M\nabla^2 \varphi_r M^{\top})_{j_1, k_1} & \cdots & (M \nabla^2 \varphi_r M^{\top})_{j_r, k_r}
\end{vmatrix}. \]
We can summarise the above as follows. For $r$ arbitrary $d\times d$ matrices $A_1, \ldots, A_r$ we define the $2r$-linear functional
\begin{equation}\label{eq:A_formula}
\mathscr{A}_{A_1, \ldots, A_r}(Y_1, Z_1; \ldots; Y_r, Z_r) := \begin{vmatrix}
\langle A_1 Y_1, Z_1 \rangle & \cdots & \langle A_1 Y_r, Z_r \rangle \\
\vdots & \ddots & \vdots \\
\langle A_r Y_1, Z_1 \rangle & \cdots & \langle A_r Y_r, Z_r \rangle 
\end{vmatrix} 
\end{equation}
(which is in fact the $r$-fold wedge of quadratic forms) and notice that $\rho^{2r}$ given by \eqref{eq:rho_action} acts on this functional by 
\[ \rho^{2r}_M \mathscr{A}_{A_1, \ldots,A_r} = \mathscr{A}_{MA_1 M^{\top}, \ldots, MA_r M^{\top}}. \]
Then, with $A_i = \nabla^2 \varphi_i, 1\le i \le r$, we have 
\begin{equation}\label{eq:nu_density}
\frac{d\nu_{\mathcal{A}}}{d\xi} = c_{d,r} \inf_{M \in \SL(\mathbb{R}^d)} \| \mathscr{A}_{MA_1 M^{\top},\ldots, MA_r M^{\top}}\|_{\partial}^{d/(d+2r)}, 
\end{equation}
where $c_{d,r}$ is an absolute constant and we have shortened $\|\cdot\|_{\partial} := \|\cdot\|_{(\partial_1, \ldots, \partial_d)}$. The fact that this quantity depends only on the Hessians has been made explicit. The reparametrisation and equi-affine invariances have also been made explicit in the following way: firstly, it is obvious that the density, as a function of the Hessians $A_1, \ldots, A_r$, is invariant with respect to the ``reparametrisation action'' of $\SL(\mathbb{R}^d)$ on $r$-tuples of symmetric matrices given by (with a little abuse of notation)
\begin{equation}\label{eq:rho_action_AB}
\rho^{2r}_M(A_1, \ldots, A_r) := (MA_1 M^{\top}, \ldots, MA_r M^{\top}). 
\end{equation}
Secondly (and only barely less obviously), the density is also invariant as a function of $A_1, \ldots, A_r$ with respect to the action $\sigma$ of $\SL(\mathbb{R}^r)$ given by, 
\begin{equation}\label{eq:sigma_action_AB}
\begin{aligned}
\text{ for } &N = \begin{pmatrix}
\lambda_{11} & \cdots & \lambda_{1 r} \\
\vdots & \ddots & \vdots \\
\lambda_{r 1} & \cdots & \lambda_{r r}
\end{pmatrix} \in \SL(\mathbb{R}^r), \\
&\sigma_N (A_1,\ldots, A_r) := \Big(\sum_{j} \lambda_{1 j} A_j, \ldots, \sum_{j} \lambda_{r j} A_j\Big); 
\end{aligned}
\end{equation}
this is a consequence of the fact that $\mathscr{A}_{\cdot, \ldots, \cdot}$ itself is $\sigma$-invariant, as can be seen by a straightforward calculation.

In this article, we will primarily be dealing with the $r=2$ case. It will therefore be convenient to denote $\rho:=\rho^4$. Let us also now define two more actions, $\rho^L$ and $\rho^R$ of $\SL(\mathbb{R}^d)$ on $r$-tuples of arbitrary $d\times d$ matrices, $A_1, \ldots, A_r$, that will be crucial to us later on. They are given by
\begin{equation}\label{rho_L_action}
\rho^L_M(A_1, \ldots, A_r) := (MA_1, \ldots, MA_r)
\end{equation}
and
\begin{equation}\label{rho_R_action}
\rho^R_M(A_1, \ldots, A_r) := (A_1 M^{\top}, \ldots, A_r M^{\top}),
\end{equation}
for any $M\in\SL(\mathbb{R}^d)$. It is immediate that, acting on $r$-tuples of symmetric matrices,
\[
\rho^L_M \rho^R_M = \rho^R_M \rho^L_M = \rho^{2r}_M.
\]
\subsection{Gressman's inflation method} \label{inflation}
The second measure we are going to present is a generalisation of the Hausdorff measure in which cubes are weighted not by their standard volume but by a functional constructed from a suitable multi-variable function $\Phi$. In order to make the construction appear more natural, we begin by reviewing Gressman's inflation method from \cite{Gressman2022}. This will provide the necessary motivation for the construction.\par
Consider a map $\gamma : \mathbb{R}^n \times \mathbb{R}^d \to \mathbb{R}^n$ and the associated Radon transform
\[ T_{\gamma}f(x) := \int_{\Omega} f(\gamma(x,t))\,dt, \]
where $\Omega \subset \mathbb{R}^d$ is a fixed open set. The Radon transforms that we are concerned with have $\gamma(x,t) = x - \phi(t)$, where $\phi$ is an embedding of the $d$-dimensional submanifold $\Sigma$ into $\mathbb{R}^n$, and are therefore translation-invariant. We are interested in proving restricted strong-type $L^p \to L^q$ inequalities for $T_{\gamma}$, that is inequalities of the form 
\[ \|T_{\gamma} \mathbf{1}_{F}\|_{L^q} \le C |F|^{1/p} \]
for some $C>0$ and $F \subset \mathbb{R}^n$ any Borel set of finite measure. Gressman provides an elegant inflation method that achieves this under the assumption that $n,d$ are such that for some integer $k$
\begin{equation}\label{eq:divisibility}
n + dk = nk. 
\end{equation}
Notice that in the case $\gamma(x,t) = x - \phi(t)$ this condition is equivalent to the co-dimension $r = n-d$ dividing the ambient dimension $n$, and more precisely $n = rk$. The argument is then as follows: consider the inflation map $\mathbb{R}^n \times (\mathbb{R}^d)^k \to (\mathbb{R}^n)^k$
\begin{equation}\label{eq:inflation_map}
\Psi(x,t_1, \ldots, t_k) := (\gamma(x,t_1), \ldots, \gamma(x,t_k)) 
\end{equation}
and observe that by the numerical condition above the domain and the image of $\Psi$ have the same dimension; this enables us to treat $\Psi$ as essentially a change of variables. We aim to prove an inequality for $T$ with $q/p = k$, that is 
\[ \int_{\mathbb{R}^n} |T_{\gamma}\mathbf{1}_F(x)|^q \,dx \le C |F|^k. \]
We write then 
\[ |F|^k = \int_{(\mathbb{R}^n)^k} \mathbf{1}_{F}(u_1) \cdots \mathbf{1}_{F}(u_k) \,du_1 \ldots du_k \]
and observe that if we assume that $\phi$ is a polynomial of degree $\deg \phi$ 
we have by the change of variables formula and as a consequence of B\'{e}zout's Theorem, 
\[ |F|^k \gtrsim_{\deg\phi} \int_{\mathbb{R}^n} \int_{\Omega^k} \mathbf{1}_{F}(\gamma(x,t_1)) \cdots \mathbf{1}_{F}(\gamma(x,t_k)) |\det J\Psi(x,t_1,\ldots,t_k)| \,dt_1 \ldots dt_k \,dx. \]
Let 
\[ E_x := \{ t \in \Omega : \gamma(x,t) \in F \} \]
and 
\begin{equation}\label{eq:Phi_x}
\Phi_x(t_1,\ldots,t_k) := \det J\Psi(x,t_1,\ldots,t_k), 
\end{equation}
so that we can rewrite the inequality above as 
\[ |F|^k \gtrsim_{\deg\phi} \int_{\mathbb{R}^n} \int_{(E_x)^k} |\Phi_x(t_1,\ldots,t_k)| \,dt_1 \ldots dt_k \,dx. \]
Suppose that for some $s>0$ the functional $\Phi_x$ satisfies the following: for every Borel measurable $E \subset \mathbb{R}^d$ we have 
\begin{equation}\label{eq:non_concentration_Phi_x}
\int_{E^k} |\Phi_x(t_1,\ldots,t_k)| \,dt_1 \ldots dt_k \ge c |E|^{k+s}, 
\end{equation}
for some $c>0$. Combined with the inequality above, the condition yields $|F|^k \gtrsim_{\deg\phi} c \int_{\mathbb{R}^n} |E_x|^{k+s} \,dx$, but since 
\[ |E_x| = \int_{\Omega} \mathbf{1}_F(\gamma(x,t))\,dt = T_{\gamma}\mathbf{1}_F(x) \]
we obtain the desired $L^p$-improving inequality
\[ \|T_{\gamma} \mathbf{1}_F\|_{L^{k+s}} \lesssim_{\deg\phi} c^{-1/(k+s)} |F|^{k/(k+s)}. \]\par
The task has been reduced to verifying that for some $s>0$ condition \eqref{eq:non_concentration_Phi_x} holds for the given $\Phi_x$. Gressman considers in more generality conditions (non-concentration inequalities) of the form 
\begin{equation}\label{eq:non_concentration_Phi_integral}
\int_{E^k} |\Phi(t_1,\ldots,t_k)| \,d\mu(t_1) \ldots d\mu(t_k) \ge c \mu(E)^{k+s} 
\end{equation}
for polynomials $\Phi$ and general non-negative Borel measures $\mu$. It is assumed that $\Phi$ vanishes to a certain order $q$ along the diagonal $\Delta := \{ (t,\ldots, t) : t \in \Omega\}$, in the sense encapsulated in the following definition.
\begin{definition}
Let $\Omega \subset \mathbb{R}^d$ be an open set and let $\Delta := \{(t,\ldots, t) \in (\mathbb{R}^d)^k : t \in \Omega\}$. We say that a polynomial $\Phi : \Omega^k \to \mathbb{R}$ \emph{vanishes to order $q$ along the diagonal $\Delta$} if $\partial^{\bm{\underline{\alpha}}} \Phi \big|_{\Delta} \equiv 0$ for all multi-indices $\bm{\underline{\alpha}} \in (\mathbb{N}^d)^k$ such that $|\bm{\underline{\alpha}}| < q$ and for some multi-index $\bm{\alpha'}$ with $|\bm{\alpha'}| = q$ instead $\partial^{\bm{\alpha'}}\Phi\big|_{\Delta} \not\equiv 0$.
\end{definition}
Observe that condition \eqref{eq:non_concentration_Phi_integral} cannot hold with $s>0$ if $q=0$. 
\begin{remark}
When $\Phi$ is given by the determinant Jacobian of $\Psi$ it is immediate to verify that $\Phi(t,\ldots,t)=0$, and therefore the order of vanishing automatically satisfies $q>0$. 
\end{remark}
The integral condition \eqref{eq:non_concentration_Phi_integral} turns out to be equivalent to the pointwise condition (another non-concentration inequality)
\begin{equation}\label{eq:non_concentration_Phi_sup}
\sup_{t_1, \ldots, t_k \in E} |\Phi(t_1,\ldots,t_k)| \ge c' \mu(E)^{s}, 
\end{equation}
with $c \sim c'$ (this is Theorem 2 of \cite{Gressman2018}). Gressman then constructs an explicit measure $\lambda_{\Phi}$ which satisfies \eqref{eq:non_concentration_Phi_sup} with a constant only depending on $d, n, q$ and $\deg \phi$, and which is the largest measure that satisfies \eqref{eq:non_concentration_Phi_sup} with $s = q/d$, in the sense that if $\mu$ satisfies \eqref{eq:non_concentration_Phi_sup} as well, then for some constant $C>0$ one has $\mu(E) \leq C \lambda_{\Phi}(E)$ for all Borel sets $E$. The construction of this measure is the subject of the next subsection -- see Theorem \ref{theorem:weighted_Hausdorff_measure}. The measure $\lambda_{\Phi}$ is absolutely continuous with respect to the Lebesgue measure $\mathcal{L}$ on $\mathbb{R}^d$, so if for some constant $c > 0$ it holds that $d\lambda_{\Phi} / d\mathcal{L} > c$ then condition \eqref{eq:non_concentration_Phi_x} is satisfied (with $s=q/d$), thanks to the equivalence of \eqref{eq:non_concentration_Phi_integral} and \eqref{eq:non_concentration_Phi_sup}. The inflation argument above thus yields a restricted strong-type inequality for the operator $T$. In conclusion, we can summarise this discussion in the following statement (relying on definitions provided in Section \ref{subsection:weighted_Hausdorff_measure}), which is an amalgamation of Theorems 1, 2 and 3 from \cite{Gressman2022}.
\begin{theorem}[\cite{Gressman2022}]\label{theorem:inflation}
Let $\gamma : \mathbb{R}^n \times \mathbb{R}^d \to \mathbb{R}^n$ be a polynomial map, where $n,d$ satisfy condition \eqref{eq:divisibility} for some integer $k$. Let $\Phi_x$ be given by \eqref{eq:inflation_map}, \eqref{eq:Phi_x}, and let $q$ be its order of vanishing along the diagonal $\Delta$. Furthermore, let $\lambda_{\Phi}$ be the measure given by \eqref{eq:definition_lambda_Phi_sigma}, \eqref{eq:definition_lambda_Phi}. If 
\begin{equation}\label{eq:lambda_density_lowerbound}
\frac{d\lambda_{\Phi}}{d\mathcal{L}} > c > 0 
\end{equation}
then the Radon average $T_{\gamma}$ satisfies
\[ \| T_{\gamma} \mathbf{1}_{F} \|_{L^{k + q/d}} \lesssim c^{-1/(k+q/d)} |F|^{k/(k+q/d)} \qquad \text{ for all Borel sets } F \subset \mathbb{R}^n, \]
with the implicit constant depending only on $d, n, q$ and $\deg \gamma$.
\end{theorem}

Thanks to this theorem, our main task will be reduced to verifying that \eqref{eq:lambda_density_lowerbound} holds for a well-curved surface of codimension 2 in $\R^n$, $n$ even.

\subsection{Construction of the weighted $\Phi$-Hausdorff measure}\label{subsection:weighted_Hausdorff_measure}
The construction that follows is somewhat technical, but the density of this measure will turn out to admit a nice expression in a similar spirit to that of Lemma \ref{lemma:density_construction}.\par 
Let $\Omega \subset \mathbb{R}^d$ be an open set and consider a polynomial $\Phi : \Omega^k \to \mathbb{R}$ that vanishes to order $q$ along the diagonal $\Delta = \{(t,\ldots,t) : t \in \Omega\}$. Define the functional $S_{\Phi}$ over sets $E \subset \mathbb{R}^d$ given by  
\[ S_{\Phi}(E):= \sup_{t_1, \ldots, t_k \in E} |\Phi(t_1, \ldots, t_k)|. \]
For any $\sigma>0$ we can use $S_{\Phi}$ to construct a measure in the following way:
\begin{equation} \label{eq:definition_lambda_Phi_sigma}
\begin{aligned}
\lambda_{\Phi}^{\sigma}(E):= \liminf_{\delta \to 0^{+}} \Big\{ \sum_{j} c_j S_{\Phi}(E_j)^{\sigma} &: c_j \geq 0 \text{ for all } j, \\
&\sum_{j} c_j \mathbf{1}_{E_j} \geq \mathbf{1}_{E}, \;\operatorname{diam}(E_j) < \delta \Big\}.
\end{aligned}
\end{equation} 
Besides the presence of the functional $S_{\Phi}$, the definition above differs from the usual definition of the Hausdorff measure also in the presence of the coefficients $c_j$; these objects are called \emph{weighted Hausdorff measures}. The reason for this particular choice is merely one of convenience, as the resulting measure is easier to treat. Observe that if we take $c_j =1$ for all $j$, take $k=2$ and $\Phi(t_1,t_2) = |t_1 - t_2|$ we obtain precisely the classical Hausdorff measure.\par 
We have the following.
\begin{theorem}[Theorem 3 of \cite{Gressman2022}]\label{theorem:weighted_Hausdorff_measure}
Let $\Phi: \Omega^k \to \mathbb{R}$ be a polynomial that vanishes to order $q$ along the diagonal $\Delta$. The weighted $\Phi$-Hausdorff measure 
\begin{equation} \label{eq:definition_lambda_Phi}
\lambda_{\Phi} := \lambda_{\Phi}^{d/q} 
\end{equation}
satisfies condition \eqref{eq:non_concentration_Phi_sup} with $s=q/d$, that is
\[ \sup_{t_1, \ldots, t_k \in E} |\Phi(t_1,\ldots,t_k)| \gtrsim \lambda_{\Phi}(E)^{q/d}. \]
Moreover, $\lambda_{\Phi}$ is absolutely continuous with respect to the Lebesgue measure $\mathcal{L}$ over $\mathbb{R}^d$, and in particular
\begin{equation}\label{eq:density_lambda_Phi}
\frac{d\lambda_{\Phi}}{d\mathcal{L}}(t) \sim \inf_{M \in \SL(\mathbb{R}^d)} \max_{|\alpha_1|+\ldots+|\alpha_k|=q} |(M\partial)_{t_1}^{\alpha_1} \cdots (M\partial)_{t_k}^{\alpha_k} \Phi(t,\ldots,t)|^{d/q}, 
\end{equation}
where the implicit constants depend only on $k,d,q$ and $\deg \Phi$. 
\end{theorem}

\subsection{Factorisation of $\Phi_x$ in the case of convolution}\label{subsection:factorisation}
We conclude this preliminary section with some computations whose result will be an explicit expression for $\Phi_x$ in the case of convolution with a surface of codimension $r$, 
under the assumption that $r$ divides the ambient dimension $n$, that is $n = rk$ (this is condition \eqref{eq:divisibility}). The surface is parametrised by 
\[ \phi(t):= (t, \varphi_1(t), \ldots, \varphi_r(t)), \]
where $t \in \mathbb{R}^d$ and $\varphi_j : \mathbb{R}^d \to \mathbb{R}$; thus
\[ \gamma(x,t) = x - \phi(t). \]
When $\Phi_x$ is given by \eqref{eq:Phi_x} it is possible to express it in terms of a convenient wedge product which will be very useful to us in the next section -- this is shown in full generality in Section 2 of \cite{Gressman2022}. Here we will re-derive this fact in the context of our surfaces in order to make the presentation more self-contained. Observe that 
\[ \Psi(x,t_1,\ldots,t_k) = (x - \phi(t_1), \ldots, x - \phi(t_k)) \]
and therefore the Jacobian of $\Psi$ is given by 
\begin{equation} \label{JPsi} J\Psi(x,t_1, \ldots, t_k) = \begin{pmatrix}
\begin{matrix}
I_d & \\ & I_r
\end{matrix} & \begin{matrix}
- I_d \\ - \nabla \phi(t_1)
\end{matrix} & & &  \\
\begin{matrix}
I_d & \\ & I_r
\end{matrix} & & \begin{matrix}
- I_d \\ - \nabla \phi(t_2)
\end{matrix} & & \\
\vdots & & & \ddots & \\
\begin{matrix}
I_d & \\ & I_r
\end{matrix} & & & & \begin{matrix}
- I_d \\ - \nabla \phi(t_k)
\end{matrix}
\end{pmatrix}, \end{equation}
where 
\[ \nabla \phi(t) := \begin{pmatrix}
\nabla \varphi_1(t) \\
\vdots \\
\nabla \varphi_r(t)
\end{pmatrix} = \begin{pmatrix}
\partial_1 \varphi_1(t) & \cdots & \partial_d \varphi_1(t) \\
\vdots & \ddots & \vdots \\
\partial_1 \varphi_r(t) & \cdots & \partial_d \varphi_r(t)
\end{pmatrix} \]
is an $r \times d$ matrix. 
\begin{remark}
Observe that in the case at hand $J\Psi$ is actually independent of $x$, due to the commutative nature of the Radon transforms considered.
\end{remark}

Performing column operations, it is not hard to see that the determinant of the Jacobian matrix in \eqref{JPsi} is equal to (up to an inconsequential overall sign $\epsilon = \pm 1$)
\[
\epsilon \left| \begin{array}{cc} I_r &  - \nabla \phi(t_1) \\ \vdots & \vdots \\ I_r & - \nabla \phi(t_k) \end{array} \right|.
\]
Define now for convenience 
\[ \theta_{i}(t) := e_i - \sum_{j=1}^{d} \partial_j \varphi_i(t) \, e_{r+j} \]
and 
\[ \omega(t) := \bigwedge_{i=1}^{r} \theta_i(t) = \bigwedge_{i=1}^{r} \Big(e_i - \sum_{j=1}^{d} \partial_j \varphi_i(t) \, e_{r+j} \Big), \]
where $\{e_1, \ldots ,e_n\}$ is the standard basis of $\R^n$.
The above calculation shows that 
\begin{equation}\label{eq:omega_factorisation_of_Phi_x}
\det J\Psi(x,t_1, \ldots, t_k)\, \bigwedge_{j=1}^{n} e_j = \epsilon \bigwedge_{\ell=1}^{k} \bigwedge_{i=1}^{r} \theta_i(t_{\ell})= \epsilon \bigwedge_{\ell=1}^{k} \omega(t_{\ell}).
\end{equation}
%
As a final observation, we remark that from the expression just obtained, it is easy to derive that the order of vanishing $q$ of $\Phi_x$ along the diagonal $\Delta$ satisfies $q \geq d$. Indeed, for $\bm{\underline{\alpha}} = (\bm{\alpha}_1, \ldots, \bm{\alpha}_k) \in (\mathbb{N}^d)^k$ we see from \eqref{eq:omega_factorisation_of_Phi_x} that
\begin{equation}\label{eq:omega_factorisation_derivatives} \partial^{\bm{\underline{\alpha}}} \Phi_x(t,\ldots, t)\, \bigwedge_{j=1}^{n} e_j = \bigwedge_{\ell=1}^{k} \partial^{\bm{\alpha}_{\ell}} \omega(t); 
\end{equation}
by Leibniz's rule for wedge products and multilinear expansion we see that \eqref{eq:omega_factorisation_derivatives} consists of a sum of terms of the form
\[ \bigwedge_{\ell=1}^{k} \bigwedge_{i=1}^{r} \partial^{\bm{\beta}_{i,\ell}} \theta_i(t) = \epsilon \bigwedge_{i=1}^{r} \Big( \bigwedge_{\ell=1}^{k} \partial^{\bm{\beta}_{i,\ell}} \theta_i(t)\Big), \]
where $\epsilon \in \{+1,-1\}$ is a sign that depends only on $r$ and $k$, and the multi-indices $\bm{\beta}_{i,\ell} \in \mathbb{N}^d$ satisfy for each $\ell$
\[ \sum_{i=1}^{r} \bm{\beta}_{i,\ell} = \bm{\alpha}_{\ell}. \]
In order for $\bigwedge_{\ell=1}^{k} \partial^{\bm{\beta}_{i,\ell}} \theta_i(t)$ to be non-zero it is necessary that $\bm{\beta}_{i,1}, \ldots, \bm{\beta}_{i,k}$ are all distinct; in particular, at most one of them can be zero. It follows that for each $i$ we have
\[ \sum_{\ell=1}^{k} |\bm{\beta}_{i,\ell}| \geq k-1, \]
but since 
\[ \sum_{\ell=1}^{k} \sum_{i=1}^{r} |\bm{\beta}_{i,\ell}| = \sum_{\ell=1}^{k} |\bm{\alpha}_{\ell}| = |\bm{\underline{\alpha}}| \]
we must have necessarily
\[ |\bm{\underline{\alpha}}| \geq r(k-1) = d \]
(see \eqref{eq:divisibility} for the last equality).
\begin{remark}
It will be shown later (as a consequence of the work in Section \ref{section:algorithm}; see Lemma \ref{lemma:order_of_vanishing}) that when the surface $\Sigma$ is well-curved the order of vanishing of $\Phi_x$ is precisely $d$.
\end{remark}

\section{The $\mathcal{B}_t$ functional} 
In this section we will specialise to the case of surfaces of codimension $r=2$ (satisfying \eqref{eq:divisibility}) and introduce a multilinear functional expression for the derivatives of $\Phi_x$ of order $d$. We will then establish a relation between this functional and the affine curvature tensor $\mathcal{A}$ that will be crucial to our proof of the main theorem.\par 
Recall that our surface is parametrised as a graph via
\[ \phi(t) = (t, \varphi_1(t), \varphi_2(t)) \]
and that we have introduced forms
\begin{align*}
\theta_1(t) &:= e_1 - \sum_{j=1}^{d} \partial_j \varphi_1(t) \, e_{2+j}, \\
\theta_2(t) &:=e_2 - \sum_{j=1}^{d} \partial_j \varphi_2(t) \, e_{2+j}, \\
\omega(t) &:= \theta_1(t) \wedge \theta_2(t),
\end{align*}
for which we have shown that 
\[ \Phi(t_1,\ldots, t_k) \,\bigwedge_{j=1}^{n} e_j = \omega(t_1) \wedge \ldots \wedge \omega(t_k), \]
where $n=d+2=2k$ and thus $d=2(k-1)$.
\subsection{Derivatives of $\Phi_x$ of order $d$} \label{derPhi}
Let us consider the derivatives of the map $\Phi_x$ of order exactly $d$ evaluated along the diagonal $\Delta$. Due to the combinatorial nature of the expressions involved, the possible number of distinct values the derivatives can take will be shown to be greatly constrained. For the sake of generality, let us fix an arbitrary list $X_1, \ldots, X_d$ of first-order derivatives in the variable $t \in \mathbb{R}^d$ and, for a multi-index $\bm{\alpha} = (\alpha_1, \ldots, \alpha_d) \in \mathbb{N}^d$, denote
\[ X^{\bm{\alpha}} := X_1^{\alpha_1} \cdots X_d^{\alpha_d}; \]
similarly, when $\bm{\underline{\alpha}} = (\bm{\alpha}_1, \ldots, \bm{\alpha}_k) \in (\mathbb{N}^d)^k$ is a higher order multi-index, we let 
\[ X^{\bm{\underline{\alpha}}} := (X^{\bm{\alpha}_1})_{t_1} \cdots (X^{\bm{\alpha}_k})_{t_k}, \]
where $(X^{\bm{\alpha}_j})_{t_j}$ denotes the derivative $X^{\bm{\alpha}_j}$ in the variable $t_j \in \mathbb{R}^d$.\par
First of all, we claim that out of all derivatives of order $d$ it suffices to consider those given by multi-indices $\bm{\underline{\alpha}} = (\bm{\alpha}_1, \ldots, \bm{\alpha}_k) \in (\mathbb{N}^d)^k$ with $|\bm{\underline{\alpha}}|=d$ and such that 
\[ |\bm{\alpha}_{\ell}| \leq 2 \quad \text{ for all }\ell = 1,\ldots, k, \]
for all the other derivatives will be zero (this holds true for generic $r$ as well, in the sense that it suffices to consider $|\bm{\alpha}_{\ell}|\leq r$). Suppose indeed that, without loss of generality, $|\bm{\alpha}_1|>2$. Recalling \eqref{eq:omega_factorisation_derivatives},
\begin{align}\label{eq:omega_factorisation_X_derivatives}
X^{\bm{\underline{\alpha}}} \Phi_x(t,\ldots, t)\, \bigwedge_{j=1}^{n} e_j &= \bigwedge_{\ell=1}^{k} X^{\bm{\alpha}_{\ell}} \omega(t)\\
&=X^{\bm{\alpha}_1} \omega(t) \wedge \Big(\bigwedge_{\ell=2}^{k} X^{\bm{\alpha}_{\ell}} \omega(t)\Big),  \nonumber
\end{align}
and the expression in brackets consists of a sum of terms of the form $\bigwedge_{\ell=2}^{k} (X^{\bm{\beta}_{1,\ell}} \theta_1(t) \linebreak \wedge X^{\bm{\beta}_{2,\ell}} \theta_2(t))$, where $\bm{\beta}_{1,\ell} + \bm{\beta}_{2,\ell} = \bm{\alpha}_{\ell}$ for all $\ell = 2, \ldots, k$. These terms are the wedge of $2(k-1)$ many vectors, but 
\[ \sum_{\ell=2}^{k} |\bm{\beta}_{1,\ell}| + |\bm{\beta}_{2,\ell}| = \sum_{\ell=2}^{k} |\bm{\alpha}_{\ell}| = 2(k-1) - |\bm{\alpha}_1| < 2(k-2) \]
and therefore there are at least $3$ multi-indices $\bm{\beta}_{i,\ell} =0$. Since there are only $2$ distinct $\theta_i$, in each term $\bigwedge_{\ell=2}^{k} (X^{\bm{\beta}_{1,\ell}} \theta_1(t) \wedge X^{\bm{\beta}_{2,\ell}} \theta_2(t))$ the same $\theta_i$ must appear twice among the factors, and thus the wedge product is necessarily zero.\par 
Secondly, we observe that it suffices to consider derivatives with multi-indices $\bm{\underline{\alpha}} = (\bm{\alpha}_1, \ldots, \bm{\alpha}_k) \in (\mathbb{N}^d)^k$ such that
\[ |\bm{\alpha}_1| = \ldots = |\bm{\alpha}_{k-1}| = 2, \quad |\bm{\alpha}_k|=0, \]
for all the other derivatives are either zero (as demonstrated above) or are equal in absolute value to one of these. Indeed, to begin with, observe that it is clear from \eqref{eq:omega_factorisation_X_derivatives} that for any permutation $\sigma$ of $\{1,\ldots, k\}$ 
\[ |(X^{\bm{\alpha}_1})_{t_1} \cdots (X^{\bm{\alpha}_k})_{t_k} \Phi(t,\ldots,t)| = |(X^{\bm{\alpha}_{\sigma(1)}})_{t_1} \cdots (X^{\bm{\alpha}_{\sigma(k)}})_{t_k} \Phi(t,\ldots, t)|. \]
Due to the constraints $\sum_{\ell=1}^{k} |\bm{\alpha}_{\ell}| = 2(k-1)$, $|\bm{\alpha}_{\ell}|\leq 2$ and the symmetry above, there is only one case to consider: namely, that of multi-indices $\bm{\underline{\alpha}}$ such that 
\[ |\bm{\alpha}_1| = \ldots = |\bm{\alpha}_{k-2}| = 2, \quad |\bm{\alpha}_{k-1}|=|\bm{\alpha}_{k}|=1, \]
for which we claim that 
\begin{align*}
&|(X^{\bm{\alpha}_1})_{t_1} \cdots (X^{\bm{\alpha}_k})_{t_k} \Phi(t,\ldots,t)| \\
&= |(X^{\bm{\alpha}_1})_{t_1} \cdots (X^{\bm{\alpha}_{k-2}})_{t_{k-2}}(X^{\bm{\alpha}_{k-1} + \bm{\alpha}_{k}})_{t_{k-1}} \Phi(t,\ldots,t)|, 
\end{align*}
where the derivative at the left-hand side is of the desired form. Indeed, this is an immediate consequence of \eqref{eq:omega_factorisation_X_derivatives} and the following simple identity: for all $\bm{\gamma}_1, \bm{\gamma}_2 \in \mathbb{N}^d$ such that $|\bm{\gamma}_1|=|\bm{\gamma}_2|=1$,
\[ X^{\bm{\gamma}_1}\omega \wedge X^{\bm{\gamma}_2}\omega = -X^{\bm{\gamma}_1 + \bm{\gamma}_2} \omega \wedge \omega. \]
The identity can be readily verified by hand: on the one hand
\begin{align*}
&X^{\bm{\gamma}_1}\omega \wedge X^{\bm{\gamma}_2}\omega = X^{\bm{\gamma}_1}(\theta_1 \wedge \theta_2) \wedge X^{\bm{\gamma}_2}(\theta_1 \wedge \theta_2) \\
&= (X^{\bm{\gamma}_1}\theta_1 \wedge \theta_2 + \theta_1 \wedge X^{\bm{\gamma}_1}\theta_2) \wedge (X^{\bm{\gamma}_2}\theta_1 \wedge \theta_2 + \theta_1 \wedge X^{\bm{\gamma}_2}\theta_2) \\
&= X^{\bm{\gamma}_1}\theta_1 \wedge \theta_2 \wedge \theta_1 \wedge X^{\bm{\gamma}_2}\theta_2 + \theta_1 \wedge X^{\bm{\gamma}_1}\theta_2 \wedge X^{\bm{\gamma}_2}\theta_1 \wedge \theta_2 \\
&= - (X^{\bm{\gamma}_1}\theta_1 \wedge X^{\bm{\gamma}_2}\theta_2 + X^{\bm{\gamma}_2}\theta_1 \wedge X^{\bm{\gamma}_1}\theta_2) \wedge \theta_1 \wedge \theta_2;
\end{align*}
and on the other hand,
\begin{equation}\label{eq:wedge_simplification_2_derivatives}
\begin{aligned}
&X^{\bm{\gamma}_1 + \bm{\gamma}_2} \omega \wedge \omega = X^{\bm{\gamma}_1 + \bm{\gamma}_2} (\theta_1 \wedge \theta_2) \wedge \theta_1 \wedge \theta_2 \\
&= (X^{\bm{\gamma}_1+ \bm{\gamma}_2}\theta_1 \wedge \theta_2 + X^{\bm{\gamma}_1}\theta_1 \wedge X^{\bm{\gamma}_2}\theta_2 \\
& \hspace{2em} + X^{\bm{\gamma}_2}\theta_1 \wedge X^{\bm{\gamma}_1}\theta_2 + \theta_1 \wedge X^{\bm{\gamma}_1+ \bm{\gamma}_2}\theta_2) \wedge \theta_1 \wedge \theta_2 \\
&= (X^{\bm{\gamma}_1}\theta_1 \wedge X^{\bm{\gamma}_2}\theta_2 + X^{\bm{\gamma}_2}\theta_1 \wedge X^{\bm{\gamma}_1}\theta_2)\wedge \theta_1 \wedge \theta_2,
\end{aligned}
\end{equation}
and thus the identity is verified.\par
From the facts just verified above, we can conclude that 
\begin{equation}\label{eq:reduced_maximum}
\begin{aligned}
& \max_{\substack{\bm{\underline{\alpha}} \in (\mathbb{N}^d)^k :\\ |\bm{\underline{\alpha}}|=d}} |(X^{\bm{\alpha}_1})_{t_1} \cdots (X^{\bm{\alpha}_k})_{t_k} \Phi(t,\ldots, t)| \\
&= \max_{\substack{\bm{\beta}_1, \ldots, \bm{\beta}_{k-1} \in \mathbb{N}^d :\\ |\bm{\beta}_1| = \ldots = |\bm{\beta}_{k-1}|=2}} |(X^{\bm{\beta}_1})_{t_1} \cdots (X^{\bm{\beta}_{k-1
}})_{t_{k-1}} \Phi(t,\ldots, t)| \\
&= \max_{i_1, j_1, \ldots, i_{k-1}, j_{k-1} \in \{1, \ldots, d\}} |(X_{i_1} X_{j_1})_{t_1} \cdots (X_{i_{k-1}} X_{j_{k-1}})_{t_{k-1}} \Phi(t,\ldots, t)|, 
\end{aligned}
\end{equation}
where the second equality is just a change in notation that unpacks the expressions $X^{\bm{\beta}}$.
\subsection{The definition of $\mathcal{B}_t$} \label{Bt}
Let us now introduce a multilinear form that will allow us to recognise the right-hand side of \eqref{eq:density_lambda_Phi} as an expression of the same form as the left-hand side of \eqref{eq:GIT_density_construction} in Lemma \ref{lemma:density_construction}. We let $\mathcal{B}_{t}$ denote the $d$-linear form defined by 
\begin{equation}\label{eq:B_definition}
\mathcal{B}_t(X_1,Y_1; \ldots; X_{k-1}, Y_{k-1}) \, \bigwedge_{j=1}^{n} e_j := \Big( \bigwedge_{\ell=1}^{k-1} X_{\ell} Y_{\ell}\, \omega(t) \Big) \wedge \omega(t), 
\end{equation}
where $X_1, Y_1, \ldots, X_{k-1}, Y_{k-1}$ are arbitrary first-order derivatives in $t \in \mathbb{R}^d$. Observe that by the factorisation \eqref{eq:omega_factorisation_X_derivatives} we have equivalently
\begin{equation}\label{eq:B_equivalent_definition}
\mathcal{B}_t(X_1,Y_1; \ldots; X_{k-1}, Y_{k-1}) = (X_1 Y_1)_{t_1} \cdots (X_{k-1} Y_{k-1})_{t_{k-1}} \Phi(t,\ldots, t).
\end{equation} \par 
Let $M \in \SL(\mathbb{R}^d)$ and let the vectors $X_j$ of the previous subsection be chosen to be
\[ X_j := M^{\top}\partial_j, \]
where with a negligible abuse of notation we are interpreting $M^{\top}$ as a linear operator on the first-order derivatives in $t \in \mathbb{R}^d$ and follow the established convention, 
\[ (M^{\top}\partial)^{\bm{\alpha}} = (M^{\top}\partial_1)^{\alpha_1} \cdots (M^{\top}\partial_d)^{\alpha_d}. \]
By \eqref{eq:B_equivalent_definition} and \eqref{eq:reduced_maximum} we have then
\[ \begin{aligned}
& \max_{\substack{\bm{\underline{\alpha}} \in (\mathbb{N}^d)^k :\\ |\bm{\underline{\alpha}}|=d}} |(M^{\top}\partial)^{\bm{\alpha}_1}_{t_1} \cdots (M^{\top}\partial)^{\bm{\alpha}_k}_{t_k} \Phi(t,\ldots, t)| \\
&= \max_{i_1, j_1, \ldots, i_{k-1}, j_{k-1} \in \{1, \ldots, d\}} |\mathcal{B}_t(M^{\top}\partial_{i_1}, M^{\top} \partial_{j_1}; \ldots; M^{\top}\partial_{i_{k-1}}, M^{\top} \partial_{j_{k-1}})|.
\end{aligned} \]
Given any $d$-linear operator $\Lambda$ on the space of first-order derivatives on $\mathbb{R}^d$, denote by $\|\Lambda\|_{\partial}$ the norm defined by 
\[ \|\Lambda\|_{\partial} := \max_{i_1, \ldots, i_d \in \{1,\ldots, d\}} |\Lambda(\partial_{i_1}, \ldots, \partial_{i_d})|. \]
We can then rewrite the last identity as 
\[ \max_{\substack{\bm{\underline{\alpha}} \in (\mathbb{N}^d)^k :\\ |\bm{\underline{\alpha}}|=d}} |(M^{\top}\partial)^{\bm{\alpha}_1}_{t_1} \cdots (M^{\top}\partial)^{\bm{\alpha}_k}_{t_k} \Phi(t,\ldots, t)| = \|\rho^d_M \mathcal{B}_t \|_{\partial}. \]
To ease notation, we denote from here on $\tilde\rho:=\rho^d$. We have then the following consequence of Theorem \ref{theorem:weighted_Hausdorff_measure} (and more specifically \eqref{eq:density_lambda_Phi}), which we encapsulate in a lemma for future ease of reference.
\begin{lemma}\label{lemma:lambda_density_infimum_B}
Let $\lambda_{\Phi}$ be given by \eqref{eq:definition_lambda_Phi} and $\mathcal{B}_t$ be given by \eqref{eq:B_definition}. If the order of vanishing of $\Phi$ along the diagonal $\Delta$ is $d$, then
\[ \frac{d\lambda_{\Phi}}{d\mathcal{L}}(t) \sim \inf_{M \in \SL(\mathbb{R}^d)} \|\tilde{\rho}_M \mathcal{B}_t\|_{\partial}, \]
where the implicit constants depend only on $d$ and $\deg \phi$. 
\end{lemma}
The term at the right-hand side above is indeed an expression of the same form as those encountered in Lemma \ref{lemma:density_construction}, as anticipated.
\subsection{Functional relationship between $\mathcal{B}_t$ and $\mathscr{A}_{\nabla^2 \varphi_1(t),\nabla^2 \varphi_2(t)}$} \label{funrel}
We will now show that the functional $\mathcal{B}_t$ is related to the functional $\mathscr{A}_t:=\mathscr{A}_{\nabla^2 \varphi_1(t),\nabla^2 \varphi_2(t)}$ via an explicit map $\mathcal{F}$, in the sense that $\mathcal{B}_t = \mathcal{F}(\mathscr{A}_t)$. This fact will be important for our later analysis.\par 
From the definition of $\mathcal{B}_t$ and the same calculation as in \eqref{eq:wedge_simplification_2_derivatives} we see that
\begin{align*}
&\mathcal{B}_t(X_1,Y_1; \ldots; X_{k-1}, Y_{k-1}) \, \bigwedge_{j=1}^{n} e_j \\
&= \Big( \bigwedge_{\ell=1}^{k-1} (X_{\ell} \theta_1(t) \wedge Y_{\ell} \theta_2(t) + Y_{\ell} \theta_1(t) \wedge X_{\ell} \theta_2(t)) \Big) \wedge \omega(t). 
\end{align*}
Recalling the definition of $\theta_1, \theta_2$, we see that the terms $X_{\ell} \theta_1(t) \wedge Y_{\ell} \theta_2(t) + Y_{\ell} \theta_1(t) \wedge X_{\ell} \theta_2(t)$ are linear combimations of $e_i \wedge e_j$ with $3\le i,j \le n$ 
and therefore, since \linebreak$2(k-1)=d$, the wedge product in brackets is
a multiple of $\bigwedge_{j=13}^{n} e_j$. As a consequence, we can simplify away the last wedge product with $\omega$ and write instead
\begin{equation}\label{eq:B_formula_1}
\begin{aligned}
&\mathcal{B}_t(X_1,Y_1; \ldots; X_{k-1}, Y_{k-1}) \, \bigwedge_{j=1}^n e_j \\
&= \Big( \bigwedge_{\ell=1}^{k-1} (X_{\ell} \theta_1(t) \wedge Y_{\ell} \theta_2(t) + Y_{\ell} \theta_1(t) \wedge X_{\ell} \theta_2(t)) \Big) \wedge e_1 \wedge e_2. 
\end{aligned}
\end{equation}
Now let us concentrate on the terms being wedged together. For any first-order derivatives $X,Y$ we have 
\[ X\theta_1(t) \wedge Y\theta_2(t) = \sum_{i,j=3}^n X\partial_i \varphi_1(t) Y\partial_j \varphi_2(t) \,e_i \wedge e_j, \]
and therefore 
\begin{align*}
& X\theta_1(t) \wedge Y\theta_2(t) + Y\theta_1(t) \wedge X\theta_2(t) \\
&= \sum_{i=3}^n \sum_{j=3}^n (X\partial_i \varphi_1(t) Y\partial_j \varphi_2(t) - Y\partial_j \varphi_1(t) X\partial_i \varphi_2(t)) \,e_i \wedge e_j. 
\end{align*}
When $r=2$, as is our case, formula \eqref{eq:A_formula} for $\mathscr{A}_t$ gives
\begin{align*}
\mathscr{A}_t(Z_1, W_1; Z_2, W_2) &= \begin{vmatrix}
Z_1 W_1 \varphi_1(t) & Z_2 W_2 \varphi_1(t) \\
Z_1 W_1 \varphi_2(t) & Z_2 W_2 \varphi_2(t)
\end{vmatrix} \\ 
&= Z_1 W_1 \varphi_1(t)Z_2 W_2 \varphi_2(t) - Z_2 W_2 \varphi_1(t)Z_1 W_1 \varphi_2(t), 
\end{align*}
from which we see that we can rewrite the identity above as 
\begin{equation}\label{eq:wedge_formula_containing_A}
X\theta_1(t) \wedge Y\theta_2(t) + Y\theta_1(t) \wedge X\theta_2(t) = \sum_{i=3}^n \sum_{j=3}^n \mathscr{A}_t(X, \partial_i; Y, \partial_j) \,e_i \wedge e_j. 
\end{equation}
Using \eqref{eq:wedge_formula_containing_A} in \eqref{eq:B_formula_1} we see that
\begin{align*}
&\mathcal{B}_t(X_1,Y_1; \ldots; X_{k-1}, Y_{k-1}) \, \bigwedge_{j=1}^n e_j \\
&= \Big(\bigwedge_{\ell=1}^{k-1} \sum_{i_{\ell}=3}^n \sum_{j_{\ell}=3}^n \mathscr{A}_t(X_{\ell}, \partial_{i_{\ell}}; Y_{\ell}, \partial_{j_{\ell}}) \,e_{i_{\ell}} \wedge e_{j_{\ell}} \Big) \wedge e_1 \wedge e_2 \\
&= \Big(\sum_{\substack{i_1, j_1, \ldots, i_{k-1}, j_{k-1} \\ \in \{3,\ldots, n\}}} \prod_{\ell=1}^{k-1} \mathscr{A}_t(X_{\ell}, \partial_{i_{\ell}}; Y_{\ell}, \partial_{j_{\ell}}) \bigwedge_{\ell=1}^{k-1} e_{i_{\ell}} \wedge e_{j_{\ell}}\Big) \wedge e_1 \wedge e_2.
\end{align*}
The wedge product $\bigwedge_{\ell=1}^{k-1} e_{i_{\ell}} \wedge e_{j_{\ell}}$ is non-zero only when $(i_1, j_1, \ldots, i_{k-1},j_{k-1})$ is a permutation of $(3,\ldots,n)$, in which case it equals the sign of the permutation times $\bigwedge_{j=3}^n e_j$. We have therefore reached the identity
\[ \mathcal{B}_t(X_1,Y_1; \ldots; X_{k-1}, Y_{k-1}) = \sum_{\sigma \in S_d} \operatorname{sgn}\sigma \prod_{\ell=1}^{k-1} \mathscr{A}_t(X_{\ell}, \partial_{\sigma(2\ell-1)}; Y_{\ell}, \partial_{\sigma(2\ell)}), \]
which is a functional relation between $\mathscr{A}_t$ and $\mathcal{B}_t$ as desired. In particular, let $\mathcal{F}$ be the map on $4$-linear functionals given by 
\begin{equation}\label{eq:F_definition}
\mathcal{F}(\mathcal{Z})(X_1,Y_1; \ldots; X_{k-1}, Y_{k-1}) := \sum_{\sigma \in S_d} \operatorname{sgn}\sigma \prod_{\ell=1}^{k-1} \mathcal{Z}(X_{\ell}, \partial_{\sigma(2\ell-1)}; Y_{\ell}, \partial_{\sigma(2\ell)}), 
\end{equation}
then we can write succintly
\begin{equation}\label{eq:B=F(A)}
\mathcal{B}_t = \mathcal{F}(\mathscr{A}_t).
\end{equation}\par
The expression just given for the map $\mathcal{F}$ will be convenient for the calculations of the next subsection, but from \eqref{eq:B_formula_1} we can obtain another expression that is useful in calculating explicit values of $\mathcal{B}_t$. We record it here for later use (see Section \ref{section:algorithm}). 
Observe that for any first-order derivative $X$, we have $(X\theta_1(t))_1=(X\theta_1(t))_2=0$ and, for $3\le j\le n$,
\[(X\theta_1(t))_j = -(\nabla^2 \varphi_1(t) \tilde{X})_{j-2},\]
where in the right we have matrix-vector multiplication between the Hessian of $\varphi_1$ and the $d$-tuple $\tilde{X}$ consisting of the coordinates of $X$. We will omit the tilde as no confusion will arise.
Analogous equalities hold for $\theta_2$. To simplify notation, let 
\[ A_t = \nabla^2 \varphi_1(t), \quad B_t = \nabla^2 \varphi_2(t). \]
Then, following \eqref{eq:B_formula_1}, we can write 
\begin{equation}\label{eq:B_explicit_formula}
\mathcal{B}_t(X_1,Y_1; \ldots; X_{k-1}, Y_{k-1}) \, \bigwedge_{j=1}^{n} e_j = \bigwedge_{\ell=1}^{k-1} (A_t X_{\ell} \wedge B_t Y_{\ell} + A_t Y_{\ell} \wedge B_t X_{\ell}) \, \wedge \, e_1 \, \wedge \, e_2,
\end{equation}
where the expressions $A_t X_{\ell}$ etc. stand for the vectors whose first two coordinates are equal to $0$ and the $3$rd through to the $n$th coordinates are given by the $d$-tuples obtained by the matrix-vector multiplications $A_t X_{\ell}$ etc. 
In general, given two $d\times d$ matrices $A,B,$ 
we can define a map $\tilde{\mathcal{F}}$ from $\M_d\times \M_d$ to the space of $d$-linear functionals, by
\[ \tilde{\mathcal{F}}[A,B](X_1, Y_1; \ldots; X_{k-1}, Y_{k-1}) \bigwedge_{j=1}^d e_j  := \bigwedge_{\ell=1}^{k-1} (A X_{\ell} \wedge B Y_{\ell} + A Y_{\ell} \wedge B X_{\ell}). \]
The relationship between $\mathcal{F}$ and $\tilde{\mathcal{F}}$ is 
\begin{equation}\label{eq:F_tilde_F_relation}
\mathcal{F}(\mathscr{A}_{A, B})  = \tilde{\mathcal{F}}[A, B]. 
\end{equation}
A direct consequence of \eqref{eq:F_tilde_F_relation} is the invariance of $\tilde{F}$ under the $\SL(\R^2)$ action $\sigma$, since, for any $N\in \SL(\R^2)$,
\[ \tilde{\mathcal{F}}[\sigma_N (A, B)] = \mathcal{F}(\mathscr{A}_{\sigma_N (A, B)}) = \mathcal{F}(\mathscr{A}_{A, B})  = \tilde{\mathcal{F}}[A, B]. 
\]
\subsection{Properties of the maps $\mathcal{F}$ and $\tilde{\mathcal{F}}$} \label{properties}
We conclude this section by highlighting two non-trivial properties of the maps $\mathcal{F}$ and $\tilde{\mathcal{F}}$. With a slight abuse of notation and following on from \eqref{rho_L_action} and \eqref{rho_R_action}, let us introduce the actions $\rho^{L}, \rho^{R}$ of $\SL(\mathbb{R}^d)$ on $4$-linear functionals given by 
\begin{align*}
\rho^{L}_{M}(\mathcal{Z})(X_1, Y_1; X_2, Y_2) &:= \mathcal{Z}(X_1, M^{\top}Y_1; X_2, M^{\top}Y_2), \\
\rho^{R}_{M}(\mathcal{Z})(X_1, Y_1; X_2, Y_2) &:= \mathcal{Z}(M^{\top}X_1, Y_1; M^{\top}X_2, Y_2).
\end{align*}
These actions are compatible with those defined by \eqref{rho_L_action} and \eqref{rho_R_action}, in the sense that
\begin{equation} \label{compatibility} 
\rho^L_M \mathscr{A}_{A,B} = \mathscr{A}_{\rho^L_M(A,B)} \quad \textnormal{and} \quad \rho^R_M \mathscr{A}_{A,B} = \mathscr{A}_{\rho^R_M(A,B)}.
\end{equation}
Observe also that $\rho^{L}, \rho^{R}$ commute with each other and that 
\begin{equation}\label{eq:left_right_diagonal_actions}
\rho^{L}_{M} \rho^{R}_{M} \mathcal{Z} = \rho_{M} \mathcal{Z}, 
\end{equation}
where $\rho$ is the action introduced in \eqref{eq:rho_action}. The map $\mathcal{F}$ has the properties described in the following statement.
\begin{lemma}\label{lemma:F_properties}
Let $\mathcal{F}$ be the map on $4$-linear functionals given by \eqref{eq:F_definition}. Then $\mathcal{F}$ is: 
\begin{enumerate}
\item[(i)]\label{lemma:F_properties_item_i} invariant with respect to the action $\rho^{L}$, that is
\[ \mathcal{F}(\rho^{L}_{M} \mathcal{Z}) = \mathcal{F}(\mathcal{Z}) \qquad \text{ for all } M \in \SL(\mathbb{R}^d); \]
\item[(ii)]\label{lemma:F_properties_item_ii} equivariant with respect to the actions $\rho^{R},\tilde{\rho}$, that is
\[ \mathcal{F}(\rho^{R}_{M} \mathcal{Z}) = \tilde{\rho}_{M} \mathcal{F}(\mathcal{Z})\qquad \text{ for all } M \in \SL(\mathbb{R}^d). \]
\end{enumerate}
\end{lemma}
Notice that by \eqref{eq:left_right_diagonal_actions} we can also write $\mathcal{F}(\rho_{M}\mathcal{Z}) = \tilde{\rho}_{M} \mathcal{F}(\mathcal{Z})$. 
\begin{proof}
Part (ii) is an immediate consequence of the definition of $\mathcal{F}$ \eqref{eq:F_definition}, so we concentrate on part (i). We have 
\begin{align*}
\mathcal{F}(\rho^{L}_{M}\mathcal{Z})&(X_1, Y_1; \ldots; X_{k-1}, Y_{k-1}) \\ &= \sum_{\sigma \in S_d} \operatorname{sgn}\sigma \prod_{\ell=1}^{k-1} \mathcal{Z}(X_{\ell}, M^{\top} \partial_{\sigma(2\ell-1)}; Y_{\ell}, M^{\top} \partial_{\sigma(2\ell)}).
\end{align*}
Since $M^{\top} \partial_i = \sum_{j=1}^{d} M_{ij} \partial_j$, expanding by multilinearity we have 
\[ \mathcal{Z}(X_{\ell}, M^{\top} \partial_{\sigma(2\ell-1)}; Y_{\ell}, M^{\top} \partial_{\sigma(2\ell)}) = \sum_{i,j=1}^{d} M_{\sigma(2\ell-1),i} M_{\sigma(2\ell),j} \mathcal{Z}(X_{\ell}, \partial_{i}; Y_{\ell}, \partial_{j}); \]
hence, changing the order of summation,
\begin{align*}
&\mathcal{F}(\rho^{L}_{M}\mathcal{Z})(X_1, Y_1; \ldots; X_{k-1}, Y_{k-1}) \\
&= \sum_{\substack{i_1, j_1, \ldots, i_{k-1}, j_{k-1} \\ \in \{1, \ldots, d\}}} \Big( \sum_{\sigma \in S_d} \operatorname{sgn}\sigma \prod_{\ell=1}^{k-1} M_{\sigma(2\ell-1),i_{\ell}} M_{\sigma(2\ell),j_{\ell}}\Big) \prod_{\ell=1}^{k-1} \mathcal{Z}(X_{\ell}, \partial_{i_{\ell}}; Y_{\ell}, \partial_{j_{\ell}}). 
\end{align*}
By inspection we see that, denoting by $M_i$ the $i$-th column of $M$, 
\[ \sum_{\sigma \in S_d} \operatorname{sgn}\sigma \prod_{\ell=1}^{k-1} M_{\sigma(2\ell-1),i_{\ell}} M_{\sigma(2\ell),j_{\ell}} = \det\begin{pmatrix}
M_{i_1} & M_{j_1} & \cdots & M_{i_{k-1}} & M_{j_{k-1}}
\end{pmatrix}; \]
thus this expression is identically zero unless $(i_1, j_1, \ldots, i_{k-1}, j_{k-1})$ is a permutation of $(1,\ldots, d)$. Assume this is the case and let $\tau \in S_d$ be the permutation such that for every $\ell=1, \ldots, k-1$
\[ \tau(2\ell - 1) = i_{\ell}, \quad \tau(2\ell) = j_{\ell}, \]
then we have 
\[ \sum_{\sigma \in S_d} \operatorname{sgn}\sigma \prod_{\ell=1}^{k-1} M_{\sigma(2\ell-1),i_{\ell}} M_{\sigma(2\ell),j_{\ell}} = \operatorname{sgn}\tau \det M = \operatorname{sgn}\tau. \]
We see therefore that the expression $\mathcal{F}(\rho^{L}_{M} \mathcal{Z})$ has been reduced to the expression
\[ \sum_{\tau \in S_d} \operatorname{sgn}\tau \prod_{\ell=1}^{k-1} \mathcal{Z}(X_{\ell}, \partial_{\tau(2\ell-1)}; Y_{\ell}, \partial_{\tau(2\ell)}); \]
but this is exactly $\mathcal{F}(\mathcal{Z})$. 
\end{proof}
A direct consequence of Lemma \ref{lemma:F_properties} and \eqref{compatibility} is the following.
\begin{corollary} \label{tildeFpropeties}
Given any $(A,B)\in \M_d\times \M_d$ and $M\in \SL(\R^d)$, we have
\begin{enumerate}
\item[(i)] $\tilde{\mathcal{F}}[\rho^L_M(A,B)] = \tilde{\mathcal{F}}[A,B]$; 
\item[(ii)] $\tilde{\mathcal{F}}[\rho^R_M(A,B)] = \rho_M \tilde{\mathcal{F}}[A,B]$. 
\end{enumerate}
\end{corollary}
\begin{proof}
By \eqref{eq:F_tilde_F_relation}, \eqref{compatibility} and Lemma \ref{lemma:F_properties}, we have
\[ \tilde{\mathcal{F}}[\rho^L_M(A,B)] = \mathcal{F}(\mathscr{A}_{\rho^L_M(A,B)}) = \mathcal{F}(\rho^L_M\mathscr{A}_{A,B}) = \mathcal{F}(\mathscr{A}_{A,B}) = \tilde{\mathcal{F}}[A,B]
\]
and
\[ \tilde{\mathcal{F}}[\rho^R_M(A,B)] = \mathcal{F}(\mathscr{A}_{\rho^R_M(A,B)}) = \mathcal{F}(\rho^R_M\mathscr{A}_{A,B}) = \rho_M\mathcal{F}(\mathscr{A}_{A,B}) = \rho_M\tilde{\mathcal{F}}[A,B].
\]
\end{proof}

\section{Reduction to a GIT problem} \label{GIT}
In this section we will perform the key reduction in the proof of Theorem \ref{theorem:main}; the next sections will then be devoted to the reduced problem. The main achievement of this section will be the reformulation of our problem into GIT language.
\subsection{Reduction to a density comparison} 
Theorem \ref{theorem:main} will follow from the next statement.
\begin{proposition}\label{prop:density_comparison}
Let $\Sigma = \Sigma(\varphi_1,\varphi_2)$ be well-curved and let $\mathcal{A}_t,\mathcal{B}_t$ be given respectively by \eqref{eq:A_definition} and \eqref{eq:B_definition}. It holds pointwise that
\[  \Big(\inf_{M \in \SL(\mathbb{R}^d)} \|\rho_M \mathcal{A}_t\|_{\partial}\Big)^{d/2} \sim_d \inf_{M \in \SL(\mathbb{R}^d)} \|\tilde{\rho}_M \mathcal{B}_t\|_{\partial}. \]
\end{proposition}
Let us see how the proposition implies the main theorem. The essence of the argument is that the proposition allows us to compare the density of $\nu_{\mathcal{A}}$ with that of $\lambda_{\Phi}$.
\begin{proof}[Proof of Theorem \ref{theorem:main} assuming Proposition \ref{prop:density_comparison}]
The fact that the inequality implies the well-curvedness of $\Sigma$ has already been proven in Section \ref{subsection:main_results}, so we concentrate on the reverse implication.\par
On one hand we have by definition (see \eqref{eq:nu_density}) that 
\[ \Big(\inf_{M \in \SL(\mathbb{R}^d)} \|\rho_M \mathcal{A}_t\|_{\partial}\Big)^{d/2} = \Big(\frac{d\nu_{\mathcal{A}}}{d\mathcal{L}}\Big)^{(d+4)/2}. \]
On the other hand, since $\Sigma$ is well-curved, Lemma \ref{lemma:order_of_vanishing} shows that the order of vanishing of $\Phi$ along the diagonal $\Delta$ is $d$; by Lemma \ref{lemma:lambda_density_infimum_B} this implies in turn that
\[ \frac{d\lambda_{\Phi}}{d\mathcal{L}} \sim_{d,\deg\phi} \inf_{M \in \SL(\mathbb{R}^d)} \|\tilde{\rho}_M \mathcal{B}_t\|_{\partial}. \]
Proposition \ref{prop:density_comparison} therefore implies that 
\[ \Big(\frac{d\nu_{\mathcal{A}}}{d\mathcal{L}}\Big)^{(d+4)/2} \sim_{d,\deg\phi} \frac{d\lambda_{\Phi}}{d\mathcal{L}}. \]
By assumption, $d\nu_{\mathcal{A}}/d\mathcal{L}> c$ for some $c > 0$, so we have 
\[ \frac{d\lambda_{\Phi}}{d\mathcal{L}} \gtrsim_{d,\deg\phi} c^{(d+4)/2}. \]
Thus by Theorem \ref{theorem:inflation} we have
\[ \|T_\phi \mathbf{1}_{F}\|_{L^{(d+4)/2}} \lesssim_{d,\deg\phi} c^{-1} |F|^{(d+2)/(d+4)} \quad \text{for all Borel sets} \ F \subset \mathbb{R}^{d+2}. \]
\end{proof}
%
%
Notice that in the proof just given we used only the $\lesssim$ direction of Proposition \ref{prop:density_comparison}. The $\gtrsim$ direction is indeed just a curiosity as far as we are concerned, and is almost trivial to establish -- as a matter of fact, it holds even without the infima. We provide a proof for the sake of completeness, even though we will not need it.
\begin{proof}[Proof of the $\gtrsim$ direction of Proposition \ref{prop:density_comparison}]
By \eqref{eq:B=F(A)}, Lemma \ref{lemma:F_properties} and the triangle inequality we have 
\begin{align*}
& |\mathcal{B}_t(M^{\top} \partial_{i_1},M^{\top} \partial_{j_1}; \ldots; M^{\top} \partial_{i_{k-1}},M^{\top} \partial_{j_{k-1}})| \\
& \leq \sum_{\sigma \in S_d} \prod_{\ell=1}^{k-1} |\mathcal{A}_t(M^{\top} \partial_{i_{\ell}},M^{\top} \partial_{\sigma(2\ell-1)}; M^{\top} \partial_{j_{\ell}}, M^{\top} \partial_{\sigma(2\ell)})| \\
& \leq \sum_{\substack{m_1, \ldots, m_d \\ \in \{1, \ldots, d\}}}\prod_{\ell=1}^{k-1} |\mathcal{A}_t(M^{\top} \partial_{i_{\ell}},M^{\top} \partial_{m_{2\ell-1}}; M^{\top} \partial_{j_{\ell}}, M^{\top} \partial_{m_{2\ell}})|.
\end{align*}
The latter equals 
\begin{align*}
&\prod_{\ell=1}^{k-1}\Big(\sum_{m_1, m_2 \in \{1,\ldots, d\}} |\mathcal{A}_t(M^{\top} \partial_{i_{\ell}},M^{\top} \partial_{m_1}; M^{\top} \partial_{j_{\ell}}, M^{\top} \partial_{m_2})| \Big) \\
&\leq \Big( d^2 \max_{i_1,j_1,i_2,j_2} |\mathcal{A}_t(M^{\top} \partial_{i_1},M^{\top} \partial_{j_1}; M^{\top} \partial_{i_2}, M^{\top} \partial_{j_2})|\Big)^{k-1}, 
\end{align*}
which shows that 
\[ \|\tilde{\rho}_M \mathcal{B}_t \|_{\partial} \lesssim_d \|\rho_M \mathcal{A}_t\|_{\partial}^{k-1} = \|\rho_M \mathcal{A}_t\|_{\partial}^{d/2}. \]
\end{proof}
\subsection{Cones, group actions and GIT quotients} \label{cgg}
We will now introduce the language and some of the concepts of Geometric Invariant Theory in order to perform the main reduction that is the subject of this section. Let $\mathbb{K}$ denote either $\mathbb{R}$ or $\mathbb{C}$.

\begin{definition}
Given positive integers $l_1, \ldots , l_n$, we define a {\it weighted cone} to be an affine variety of $\mathbb{K}^n$ given by the zero set of a collection of weighted homogeneous polynomials in $\mathbb{K}[X_1,\ldots, X_n]$, more precisely polynomials each of the form
\[
\sum_j a_j \prod_{i=1}^n x_i^{m_{i,j}} \quad {\rm with} \quad \sum_{i=1}^n l_i m_{i,j} = C,
\] 
for some $C\in\N$ which is independent of $j$ (but depends on the polynomial). In the special case where the polynomials are homogeneous, the affine variety is called a {\it cone}.
\end{definition}
Weighted cones always contain the origin $0 \in \mathbb{K}^n$ and are invariant with respect to the non-isotropic dilations $\delta_t(x_1,\ldots ,x_n) := (t^{l_1} x_1,\ldots ,t^{l_n}x_n)$ for $t \in \mathbb{K}$. That is, if $\mathscr{C}$ is a weighted cone, then $\delta_t(\mathscr{C}) = \mathscr{C}$.\par 
The main objects of our study are naturally seen as elements of specific (weighted) cones, as we will now illustrate. Consider indeed the subvariety of $\wedge^2 \operatorname{Sym}^2(\mathbb{R}^d)$ given by the pure wedge products, that is
\[ \mathscr{C}_d := \{ A \wedge B : A,B \in \operatorname{Sym}^2(\mathbb{R}^d) \}. \]
With the standard identification between symmetric matrices and quadratic forms, $\mathscr{C}_d$ can be thought of either as a cone in the space of wedge products of symetric matrices or in the space of wedge products of quadratic forms, the map between the two being the identity. 
Showing that $\mathscr{C}_d$ is indeed an affine variety, in particular a cone, can be done directly via the Pl\"{u}cker coordinates and relations, which are homogeneous. Each element of $\mathscr{C}_d$ is identified to a $4$-linear functional in a natural way: for any vectors $Y_1,Z_1, Y_2, Z_2 \in \mathbb{R}^d$ we have 
\[ (A \wedge B)(Y_1,Z_1; Y_2, Z_2) := \begin{vmatrix}
\langle A Y_1, Z_1 \rangle 	& \langle A Y_2, Z_2 \rangle \\
\langle B Y_1, Z_1 \rangle 	& \langle B Y_2, Z_2 \rangle
\end{vmatrix} = \mathscr{A}_{A,B} (Y_1,Z_1; Y_2, Z_2). \]

An affine space is trivially a cone and the functionals of the form $\mathcal{B} = \mathcal{F}(\mathscr{A})$ belong to the affine space $((\mathbb{R}^d)^{\ast})^{\otimes d}$.
In light of \eqref{eq:B=F(A)}, we are only interested in the map $\mathcal{F}$ restricted to elements of $\mathscr{C}_d$; we can therefore look at the map $\mathcal{F}$ as a map between two cones, namely
\[ \mathcal{F} : \mathscr{C}_d \to ((\mathbb{R}^d)^{\ast})^{\otimes d}. \]

Given an affine variety $\mathscr{V}$ in $\mathbb{K}^n$, we define the ring $R(\mathscr{V})$ of \emph{regular functions} over $\mathscr{V}$ to be the collection of polynomials in $\mathbb{K}[X_1, \ldots, X_n]$ restricted to $\mathscr{V}$.

Given a group $G$, an action of $G$ on a set $X$ is a map $\theta : G \times X \to X$ such that $\theta_e(x) = x$ for every $x \in X$ (here $e$ denotes the identity of $G$) and that $\theta_{g}(\theta_{h}(x)) = \theta_{gh}(x)$ for all $x \in X$ and for all $g,h \in G$. When $X$ is an affine variety in $\K^n$ we also require that $\theta$ is a regular map (an $n$-tuple of regular functions).

Let $\theta$ be an action of a group $G$ on an affine variety $\mathscr{V}$. A regular function $P$ on $\mathscr{V}$ is $\theta$-\emph{invariant} if for every $x \in \mathscr{V}$ and every $g \in G$
\[ P (\theta_g x) = P(x). \]
These invariant regular functions form a ring, denoted, $R(\mathscr{V})^\theta$, which is moreover finitely generated if $G$ is a linearly reductive group (this is a celebrated theorem of Hilbert \cite{Hilbert}). Choosing a set of generators, say $P_1,\ldots ,P_N$, we may define a map $\pi: \mathscr{V}\to \mathbb{K}^N$ by $\pi(x) = (P_1(x),\ldots ,P_N(x))$. The image of $\pi$ is an affine variety, defined by the relations of the $P_1,\ldots ,P_N$, whose ring of regular functions is isomorphic to $R(\mathscr{V})^\theta$. We call this affine variety the {\it GIT quotient} of $\mathscr{V}$ by $\theta$ and denote it by $\mathscr{V} \sslash \theta$. We call $\pi$ the {\it quotient map}. It is a fundamental result in GIT (see e.g. \cite{Do} Sections 6.1 and 6.2) that
\begin{itemize}
\item[(i)] $\pi$ is surjective;
\item[(ii)] for $x, y\in \mathscr{V}$,
\begin{equation} \label{piorbit}
\pi(x) = \pi(y) \quad \Longleftrightarrow \quad \overline{\{ \theta_g x : g \in G\}}^{\operatorname{Zar}}\cap \overline{\{ \theta_g y : g \in G\}}^{\operatorname{Zar}} \not= \emptyset,
\end{equation}
that is, the closure of the orbits of $x$ and $y$ have common elements.
\end{itemize}
The characterisation, given by \eqref{piorbit}, of when two points in $\mathscr{V}$ are mapped to the same point under $\pi$ justifies calling the affine variety $\mathscr{V} \sslash \theta$ a quotient.
%

 It is easy to see that, if $\mathscr{V}$ is a weighted cone and if $\theta$ commutes with the dilations $\delta_t$, then given any set of generators one can form a set of homogeneous generators, of possibly different degrees. With these generators, the GIT quotient defined by $\pi$ is a weighted cone.

\subsection{Translation into a semistability statement}
We will now introduce the most fundamental concept of GIT.
\begin{definition}
Let $\theta : G \times \mathscr{C} \to \mathscr{C}$ be the action of a linearly reductive algebraic group $G$ on a weighted cone $\mathscr{C}$. We say that $x \in \mathscr{C}$ is $\theta$-\emph{semistable} if the origin does not belong to the Zariski closure\footnote{Given $E \subset \mathscr{C} \subset \mathbb{K}^n$ its Zariski closure $\overline{E}^{\operatorname{Zar}}$ is the zero set in $\mathscr{C}$ of the collection of polynomials $P \in \mathbb{K}[X_1,\ldots, X_n]$ that vanish identically on $E$.} of the orbit of $x$:
\[ 0 \not\in \overline{\{ \theta_g x : g \in G\}}^{\operatorname{Zar}}. \]
If a point is not $\theta$-semistable then we say it is $\theta$-\emph{unstable}. 
\end{definition}

A consequence of \eqref{piorbit} is that, if $\theta$ commutes with dilations, an $x\in\mathscr{C}$ is $\theta$-semistable if and only if there exists a $\theta$-invariant polynomial $P$ on $\mathscr{C}$, such that $P(x) \not=0$.

Thanks to a key result of GIT, we can reformulate the non-vanishing of the infima in Proposition \ref{prop:density_comparison} in terms of semistability. The result we are referring to is the celebrated Hilbert-Mumford criterion which we state here in a formulation that suits our needs. For a complete discussion see e.g. \cite{Do} Sections 9.1 -- 9.2.

Before we proceed to the statement, we note that given a regular group homomorphism $\lambda : \mathbb{K}^\times \to G$ (i.e. a one-parameter algebraic multiplicative subgroup of $G$) and an action of $G$ on a vector space $V$, we can simultaneously decompose $V$ for all $t\in\mathbb{K}^\times$ into a direct sum of one-dimensional eigenspaces of $\theta_{\lambda(t)}$ (see e.g. \cite{Hu} Chapter 6, part (c) of Theorem in Section 15.3). That is
\begin{equation} \label{eigenspaces}
V = \bigoplus_i V_i \quad \mathrm{with} \quad \theta_{\lambda(t)} v_i = t^{m_i} v_i
\end{equation}
for any $v_i\in V_i$ , $V_i$ one-dimensional and integers $m_i$. We may choose a selection of such non-zero $v_i\in V_i$ to form a basis of $V$.

\begin{proposition}[Hilbert-Mumford criterion] \label{HMcriterion}
Let $\theta : G \times V \to V$ be the action of a linearly reductive algebraic group $G$ on a vector space $V$. A point $x \in V$ is $\theta$-unstable if and only if there exists a one-parameter algebraic multiplicative subgroup $\lambda : \mathbb{K}^{\times} \to G$ such that
\[
\min\{m_i:x_i \not=0\} >0,
\]
where $x_i$ denotes the $i$th coordinate of $x$ in the basis of $V$ formed by the chosen $v_i$ in \eqref{eigenspaces}. 

In particular,
\[ \lim_{t \to 0} \theta_{\lambda(t)}x = 0. \]
\end{proposition}

%

\begin{remark}
By the Hilbert-Mumford criterion as stated in Proposition \ref{HMcriterion}, if 
$\theta$ is an action on the whole of $V$, then $0$ is in the closure of an orbit with respect to the standard topology of $V$ if and only if it is in the Zariski closure. 
\end{remark}

\begin{remark} \label{complexification}
An easy consequence of the Hilbert-Mumford criterion is that $x \in V$ is $\theta$-semistable if and only if it is semistable for the complexification of $\theta$ (which entails complexifying $V, G$ as well). Indeed, if $x$ is $\theta$-unstable then the Hilbert-Mumford criterion with $\K=\R$ implies that $0$ is in the standard closure of the orbit of $x$, and therefore $0$ is also in the Zariski closure of the orbit under the complexified action; viceversa, if $x$ is $\theta$-semistable then for some $\theta$-invariant polynomial $P$ such that $P(0)=0$ we have $P(x)\neq 0$, but $P$ is also invariant with respect to the complexified action.

For example, the above means that a pair of real symmetric matrices $(A,B)$ is semistable under the action $\rho \times \sigma$ of $\SL(\mathbb{R}^d) \times \SL(\mathbb{R}^2)$ if and only if it is semistable under the same action of group $\SL(\mathbb{C}^d) \times \SL(\mathbb{C}^2)$ instead.
\end{remark}

We now state a lemma from \cite{Gressman2018} that will connect the notion of semistability and in particular the density $d\nu_{\mathcal{A}}/d\xi$ to certain invariant polynomials. The statement will be customised to our particular situation. 
The lemma states that one can estimate the density via any set of homogeneous generators.
\begin{lemma}[Lemma 2 of \cite{Gressman2018}]\label{lemma:Gressman_GIT_lemma}
Let $P_1, \ldots, P_N$ be homogeneous polynomials on $V = ((\mathbb{R}^d)^{\ast})^{\otimes Q}$ that generate the ring of $\rho^Q$-invariant polynomials. Then for every $\mathscr{A} \in V$ we have
\begin{equation} \label{GressmanLemma}
 \inf_{M \in \SL(\mathbb{R}^d)} \| \rho^Q_M \mathscr{A} \|_{\partial} \sim \max_{j \in \{1,\ldots,N\}} |P_{j}(\mathscr{A})|^{1/{\deg P_j}}. 
\end{equation}
The implicit constants depend on the choice of generators.
\end{lemma}
For $Q=4$ and taking $\mathscr{A} = \mathscr{A}_{A,B}$ the left-hand side of \eqref{GressmanLemma} becomes a multiple of $(d\nu_{\mathcal{A}}/d\xi)^{(d+4)/d}$, so that the lemma provides a way to estimate the density in terms of the generators via the expression at the right-hand side of \eqref{GressmanLemma}. 

The $\lesssim$ direction of Proposition \ref{prop:density_comparison} will therefore follow from the next theorem.
\begin{theorem}\label{theorem:F_maps_semistable_to_semistable}
If $\mathscr{A} \in \mathscr{C}_d$ is $\rho$-semistable then $\mathcal{F}(\mathscr{A})$ is $\tilde{\rho}$-semistable.
\end{theorem}
\begin{remark}
By Remark \ref{complexification}, it suffices to prove the analogue of Theorem \ref{theorem:F_maps_semistable_to_semistable} for the complexified versions of $\rho$ and $\tilde\rho$, that we also denote by $\rho$ and $\tilde\rho$ in order to not make notation overly complicated. Indeed the proof of this complex analogue of Theorem \ref{theorem:F_maps_semistable_to_semistable} is what the remainder of this article will be devoted to.
\end{remark}

\begin{proof}[Proof of Proposition \ref{prop:density_comparison} assuming Theorem \ref{theorem:F_maps_semistable_to_semistable}]
Using the fact that for any $\lambda >0$, $\mathcal{F}(\lambda \mathscr{A}) = \lambda^{d/2} \mathcal{F}(\mathscr{A})$ , suppose to obtain a contradiction that there exists a sequence ($\mathscr{A}_k)_k \subset \mathscr{C}_d$ such that
\[ \inf_{M \in \SL(\mathbb{R}^d)}\|\rho_M \mathscr{A}_j\|_{\partial} = 1 \quad \text{ and } \inf_{M \in \SL(\mathbb{R}^d)}\|\tilde{\rho}_M \mathcal{F}(\mathscr{A}_j)\|_{\partial} \to 0 \text{ as } j \to \infty. \]
Choose elements $M_j \in \SL(\mathbb{R}^d)$ such that 
\[ 1 \leq \|\rho_{M_j} \mathscr{A}_j\|_{\partial} \leq 2. \]
By compactness and eventually passing to a subsequence, we may assume that $(\rho_{M_j} \mathscr{A}_j)_j$ tends to an element $\mathscr{A} \in \mathscr{C}_d$ (with respect to the standard topology of $\mathscr{C}_d$). By continuity of each $\rho_M$ we have, for such $\mathscr{A}$,
\[ \inf_{M \in \SL(\mathbb{R}^d)} \|\rho_{M} \mathscr{A}\|_{\partial} \geq 1. \]
Hence, by the Hilbert-Mumford criterion (Proposition \ref{HMcriterion}), $\mathscr{A}$ is $\rho$-semistable. On one hand, by Theorem \ref{theorem:F_maps_semistable_to_semistable}, this implies that $\mathcal{F}(\mathscr{A})$ is $\tilde{\rho}$-semistable. On the other hand, we have that $\mathcal{F}(\rho_{M_j} \mathscr{A}_j) \to \mathcal{F}(\mathscr{A})$ (with respect to the standard topology of $((\mathbb{R}^d)^{\ast})^{\otimes d}$). Thus, given generators $P_1, \ldots , P_N$ of the $\tilde{\rho}$-invariant polynomials, we have by Lemmas \ref{lemma:F_properties} and \ref{lemma:Gressman_GIT_lemma}
\begin{align*}
\inf_{M \in \SL(\mathbb{R}^d)} \|\tilde{\rho}_{M} \mathcal{F}(\mathscr{A})\|_{\partial} 
& \sim \max_{i \in \{1,\ldots,N\}} |P_{i}(\mathcal{F}(\mathscr{A}))|^{1/{\deg P_i}} \\
& \sim \lim_{j \to \infty} \max_{i \in \{1,\ldots,N\}} |P_{i}(\mathcal{F}(\rho_{M_j}\mathscr{A}_j))|^{1/{\deg P_i}} \\
& = \lim_{j \to \infty} \inf_{M \in \SL(\mathbb{R}^d)} \|\tilde{\rho}_{M} \mathcal{F}(\rho_{M_j} \mathscr{A}_j)\|_{\partial} \\
& = \lim_{j \to \infty} \inf_{M \in \SL(\mathbb{R}^d)} \|\tilde{\rho}_{M} \mathcal{F}(\mathscr{A}_j)\|_{\partial} = 0, 
\end{align*}
which is a contradiction, since $0$ being in the closure with respect to the standard topology implies that it is also in the Zariski closure. 
\end{proof}
The proof of Theorem \ref{theorem:F_maps_semistable_to_semistable} will make use of the following elementary lemma.
\begin{lemma} \label{zerotozero}
Given actions $\theta$ and $\tilde\theta$ of a group $G$ on vector spaces $V$ and $W$ respectively, and $\mathscr{C}$ a weighted cone in $V$ that is invariant under non-isotropic dilations $\delta_t$. Suppose $\theta$ commutes with $\delta$, and $\phi :\mathscr{C}\to W$ is a $\K^\times \times G$-equivariant polynomial map, that is $\phi(\delta_t \theta_g \cdot) = t^k \tilde\theta_g \phi(\cdot)$ for some $k\in\N$ and all $g\in G$. If $\phi^{-1} (0) =0$, then, for any $x\in\mathscr{C}$, $\phi(x)$ is $\tilde\theta$-semistable if and only if $x$ is $\theta$-semistable.
\end{lemma}
\begin{proof}
By continuity of $\phi$, if $x$ is $\theta$-unstable then $\phi(x)$ is $\tilde\theta$-unstable.

Assume now that $x$ is $\theta$-semistable and $\phi(x)$ is $\tilde\theta$-unstable. By the Hilbert-Mumford criterion (Proposition \ref{HMcriterion}) there is a one-parameter subgroup $\lambda:\K^\times \to G$ 
such that 
\[
\lim_{t\to 0} \tilde\theta_{\lambda(t)} \phi(x) =0.
\]
Fixing this choice of $\lambda$, and using \eqref{eigenspaces}, we can decompose $V$ in a direct sum of eigenspaces, $V=\oplus_i V_i$ and pick a basis $\{v_i\}_i$ with $v_i\in V_i$ such that
\[
\theta_{\lambda(t)}x = \theta_{\lambda(t)}\sum_i x_i v_i = \sum_i t^{m_i} x_i v_i.
\]
Note that because $x$ is $\theta$-semistable, we have $m_i\le 0$ for at least one $m_i$. Let the non-isotropic dilations acting on $V$ be given by $\delta_t y = \sum_j t^{l_j} y_j e_j$, for $l_i\in\N$, any $y\in V$, where $y_j$ are the coordinates of $y$ in a given basis $\{e_j\}_j$. With $v_{i,j}$ denoting the $j$th coordinate of the vector $v_i$ in the basis $\{e_j\}_j$, we have for any $\alpha \in\R$,
\begin{eqnarray*}
\delta_{t^\alpha} \theta_{\lambda(t)}x &=& \delta_{t^\alpha} \sum_i t^{m_i} x_i \sum_j v_{i,j} e_j \\
&=& \sum_j \Big( \sum_i t^{m_i+\alpha l_j} x_i v_{i,j} \Big) e_j.
\end{eqnarray*}
Fix $\alpha\ge 0$ to be
\[
\alpha = \max_{i,j} \{ -m_i/l_j : x_iv_{i,j} \not=0 \}.
\]
With this choice of $\alpha$ we have
\[
\lim_{t\to 0} \delta_{t^\alpha} \theta_{\lambda(t)}x = \sum_{\{i,j \, : \, -m_i/l_j = \alpha\}} x_i v_{i,j} e_j \not=0.
\]
Hence 
\[
\phi\left(\sum_{\{i,j \, : \, -m_i/l_j = \alpha\}} x_i v_{i,j} e_j\right) = \lim_{t\to 0} t^{\alpha k} \tilde\theta_{\lambda(t)} \phi(x) = 0,
\]
contradicting the assumption $\phi^{-1} (0)=0$.
\end{proof}

\begin{remark} We cannot apply Lemma \ref{zerotozero} directly with $V=\wedge^2 \operatorname{Sym}^2(\C^d)$ and $\mathscr{C}=\mathscr{C}_d$, because there are non-zero $\rho$-unstable elements that are mapped to zero by $\mathcal{F}$. Instead we are going to apply Lemma \ref{zerotozero} with $\mathscr{C}$ being the weighted cone $\M_d\times \M_d \sslash \rho^L \times \sigma$, $W=((\C^d)^{\ast})^{\otimes d}$, $\tilde\theta = \tilde\rho$ and $\theta=\bar{\rho}^R$ defined as follows. 
Note that given any set of generators $P_1, \ldots , P_N$ of the algebra of $(\rho_L \times \sigma)$- invariant polynomials on $\M_d \times \M_d$, for $y\in \M_d\times \M_d \sslash \rho^L \times \sigma \subseteq \C^N$ we have $y=\sum_{i=1}^N P_i(x) e_i$ for some $x\in \M_d\times \M_d$ and $\{e_i\}_{i=1}^N$ the standard basis of $\C^N$. We define
\[
\bar{\rho}^R_M y:=\sum_{i=1}^N P_i(\rho^R_M x) e_i,
\]
for any $M\in \SL(\C^d)$. One may check that $\bar{\rho}^R$ defines an action that clearly leaves $\M_d\times \M_d \sslash \rho^L \times \sigma$ invariant.

To apply Lemma \ref{zerotozero} we must see $\M_d\times \M_d \sslash \rho^L \times \sigma$ as a weighted cone inside $\C^N$ for some $N$, with $\bar{\rho}^R$ acting on the whole of $\C^N$. Indeed, note first that because $\rho^L, \rho^R, \sigma$ commute and act linearly on $\M_d\times\M_d$, if $P$ is a $(\rho_L \times \sigma)$- invariant polynomial of a given degree, so is $P\circ \rho^R_M$, for any $M\in \SL(\C^d)$. Starting then with any set of generators $P_1, \ldots , P_{\tilde{N}}$ of the algebra of $(\rho_L \times \sigma)$- invariant polynomials on $\M_d \times \M_d$, let $V_i$, $1\le i\le \tilde{N}$, be the vector space of all $(\rho_L \times \sigma)$- invariant polynomials of degree equal to $\deg P_i$. We complete $P_1, \ldots , P_{\tilde{N}}$ into a basis of
\[ V= \bigoplus_{V_i \ {\rm distinct}, \ 1\le i \le \tilde{N}} V_i,
\]
and obtain a potentially larger set of generators $P_1, \ldots , P_N, N\ge\tilde{N}$, consisting of the basis of $V$. Suppose, for $1\le i\le N$ and $M\in \SL(\C^d)$,
\[
P_i (\rho^R_M \cdot ) = \sum_{j=1}^N c_{ij}(M) P_j.
\]
Since $\rho^R_M$ is an action on $\M_d\times\M_d$, we have 
\begin{equation} \label{caction}
c_{ij}(I_d) = \delta_{ij} \quad {\rm and} \quad c_{ik} (M_1 M_2) = \sum_{j=1}^N c_{ij}(M_1) c_{jk}(M_2).
\end{equation}
Then, for any $z=\sum_{i=1}^N z_i e_i \in \C^N$, define
\[
\bar{\rho}^R_M z = \sum_{i,j =1}^N c_{ij}(M) z_j e_i,
\]
which is indeed an action of $\SL(\C^d)$ on $\C^N$ as required.
\end{remark}

\section{On the form of the matrices $sA+tB$ when $\det(sA+tB)\equiv 0$.} \label{section:matrixform}

In what follows we will slightly abuse notation and denote by $A, B$ both the $d\times d$ matrices and the linear maps that they give rise to. The structure of matrices $sA+tB$ when $\det(sA+tB)\equiv 0$ is a key component of our analysis. However, the reader who would like initially to have a high level picture of our proof could skip this section, take Corollary \ref{matrixform} as a black box, and proceed to Section \ref{section6}.

Our initial goal is to describe {\it generic} matrices in the family $\{sA+tB:(s,t)\in\C^2, (A,B) \in \M_d\times \M_d\}$. A generic matrix $s_0A+t_0B$, for some $(s_0,t_0)\in\C^2$, will have the property that 
\begin{equation} \label{generic}
\dim \ker (s_0A+t_0B) \le \dim \ker (sA+tB) \quad \text{for any} \ (s,t)\in\C^2.
\end{equation}
The following discussion will show the existence and provide a precise description of such matrices. 

For any $A, B \in \M_d$ such that $\det (sA+tB) = 0$ for all $s, t \in\C$, define \linebreak $\pi : \C^d \times \C^2 \to \C^d \times \C^2$ by
\[
\pi(v,s,t) = ((sA+tB)v,s,t),
\]
for $v\in\C^d$ and $s,t \in \C$. Let $$\tilde{X}=\pi^{-1} (0 \times \C^2) = \bigcup_{(s,t)\in\C^2} \ker(sA+tB) \times (s,t),$$ 
and let $X$ be the image, under the projectivisation map, of $\tilde{X}\setminus [(0\times \C^2)\cup(\C^d \times 0)]$ in $\mathbb{P}^{d-1}\times \mathbb{P}^1$ i.e.
\[X=\bigcup_{[s:t]\in\mathbb{P}^1} \mathbb{P}(\ker(sA+tB)) \times [s:t].
\] 
The subset $\tilde{X}\subset \C^d \times \C^2$ is defined by homogeneous polynomials, so $X$ is a closed subset of $\mathbb{P}^{d-1} \times \mathbb{P}^1$, hence $X$ is a projective variety. Define $p$ on $X$ to be the projection to the second (last) coordinate. The fibre of a point $[s:t]\in \mathbb{P}^1$ under $p$ is $\mathbb{P}(\ker (sA+tB))\times [s:t]$
.

\begin{lemma} \label{components}
Let $X=\cup_{i=1}^k X_i$ be the decomposition of $X$ in irreducible components\footnote{An irreducible algebraic variety $Y$ is one that cannot be written as a union of two nonempty Zariski closed sets $Y=Y_1\cup Y_2$ such that neither $Y_1 \subset Y_2$ nor $Y_2 \subset Y_1$. A reducible algebraic variety $Y$ can be uniquely written as a finite union of irreducible closed subvarieties $Y_i$, i.e. $Y = \cup_{i=1}^n Y_i$ such that $Y_i\setminus Y_j \not = \emptyset$, for any $1 \le i \not = j \le k$. These subvarieties $Y_i$ are called irreducible components.}. There is one component of $X$, say $X_1$ such that all fibres of $p |_{X_1} : X_1\to \mathbb{P}^1$ have dimension equal to $\dim X_1-1$ and there exist points $q_2,\ldots ,q_k\in\mathbb{P}^1$ such that, for $2\le i \le k$, $X_i = p^{-1} (q_i)$ and $\dim X_i \ge \dim X_1$.
\end{lemma}
\begin{proof}
Since, for $1\le i\le k$, each $X_i$ is closed,  we have that each $p(X_i)$ is closed (see \cite{Sh} Section 5.2, Theorem 1.10). So $p(X_i)$ is either a point in $\mathbb{P}^1$ or $p(X_i)=\mathbb{P}^1$. 
Each fibre $\mathbb{P}(\ker (sA+tB))\times [s:t]$ is irreducible, so it is a subset of one and only one of the $X_i$. By the pigeonhole principle, there exists at least one component, say $X_1$, that contains infintely many fibres. For that component we must have $p(X_1)=\mathbb{P}^1$. We may then apply Theorem 1.25 of \cite{Sh} (Section 6.3) to $p |_{X_1} : X_1\to \mathbb{P}^1$ to deduce that all but finitely many fibres of $p |_{X_1}$ have dimension equal to $\dim X_1 -1$ and all fibres have dimension greater or equal to $\dim X_1 -1$. However, if a fibre had dimension equal to $\dim X_1$, that would contradict the fact that each fibre is a proper subvariety of $X_1$ (see Corollary 1.5 of \cite{Sh}, Section 6.2). Hence {\it all} fibres of $p |_{X_1} : X_1\to \mathbb{P}^1$ must have the same dimension, which is equal to $\dim X_1 -1$. 

Consider now the union $S$ of the infinitely many fibres contained in $X_1$, mentioned in the previous paragraph, i.e.
\[ S = \bigcup_{[s:t] \in \Omega} \mathbb{P}(\ker (sA+tB))\times [s:t],
\]
where $\Omega$ is an infinite subset of $\mathbb{P}^1$. 
Suppose that for some $i$, $2\le i\le k$, we also have $p(X_i)=\mathbb{P}^1$. Let $$T=\bigcup_{[s:t] \in \Omega} p|_{X_i}^{-1} ([s:t]).$$ Again, by  Theorem 1.25 of \cite{Sh} (Section 6.3), all but finitely many fibres $p|_{X_i}^{-1} ([s:t])$, $[s:t]\in\Omega$, have dimension $\dim X_i -1$ and are closed. Hence $\bar{T}$ is forced to have dimension equal to $\dim X_i$ and since both $\bar{T}$ and $X_i$ are closed, it must be that $\bar{T}=X_i$. Clearly $T\subset S$, therefore $X_i = \bar{T} \subset \bar{S} \subset X_1$, which contradicts the fact that $X_i\setminus X_1 \not = \emptyset$, for any $2 \le i \le k$. Therefore $X_1$ is the only irreducible component of $\tilde{X}$ that satisfies $p(X_1)=\mathbb{P}^1$ and, for $2\le i\le k$, we have $p(X_i)=q_i$ for points $q_i\in \mathbb{P}^1$. This implies that $X_i \subset p^{-1} (q_i)$. Recall that because $p^{-1} (q_i)$ is irreducible, it is contained in a single $X_j$, $1\le j \le k$. If $j\not = i$, this would be in contradiction to the definition of the $X_i$, hence $j=i$ and $X_i = p^{-1} (q_i)$.

Finally, for each of the $1\le i\le k$, 
\begin{equation} \label{dimensionsXi}
p^{-1}(q_i) \supset p|_{X_1}^{-1}(q_i) \quad \Rightarrow \quad \dim p^{-1}(q_i) \ge \dim p|_{X_1}^{-1}(q_i) =\dim X_1-1.
\end{equation}
However, if $p|_{X_1}^{-1}(q_i) = p^{-1}(q_i) = X_i$, then $X_i\subset X_1$ contradicting the fact that $X_1$ and $X_i$ are irreducible components of $X$. Therefore, since $p|_{X_1}^{-1}(q_i)$ is a proper subset of the projective variety $X_i$, their dimensions cannot be equal, implying that the inequality in \eqref{dimensionsXi} is strict and so  $\dim X_i \ge \dim X_1$ as required.
\end{proof}
Given $(A,B)\in \M_d\times \M_d$, we will call a pair $(s,t)\in\C^2$ {\it generic} if $[s:t]\not = q_i$, $2\le i\le k$, where the $q_i$ and $k$ are as in Lemma \ref{components}. We will also call the corresponding matrix $sA+tB$ generic.

To see \eqref{generic}, using the notation of Lemma \ref{components}, we have that for any generic $(s,t)$ and for $2\le i \le k$,
\[ \dim \ker (sA+tB) = \dim X_1 < \dim X_i +1 = \dim \ker (s_iA+t_iB),
\]
where $[s_i : t_i]=q_i$. Hence, we have the following equivalent characterisation of generic matrices and pairs $(s,t)\in\C^2$, whose proof is immediate from the above.

\begin{corollary} \label{equivgeneric}
A $d\times d$ matrix $s_0A+t_0B$ and the pair $(s_0,t_0)\in\C^2$ are generic within the family $\{sA+tB : (s,t)\in\C^2\}$ if and only if 
\[ \dim \ker (s_0A+t_0B) = \dim \ker (sA+tB)
\] 
for infinitely many $[s:t]\in\mathbb{P}^1$. If $(s_0,t_0)$ is generic and $(s_1,t_1)$ is not generic, then
\[ \dim \ker (s_0A+t_0B) < \dim \ker (s_1A+t_1B).
\]
There are only finitely many $[s:t]\in\mathbb{P}^1$ such that $(s,t)$ is not generic.
\end{corollary}

By Corollary \ref{equivgeneric} that, because the dimension of the kernel remains unchanged if both $A$ and $B$ are multiplied on the left and on the right by invertible matrices, the notion of generic extends to the linear maps that correspond to the given matrices.

We will also need the following elementary lemma.
\begin{lemma} \label{subspace}
Let $V_1$ be a linear subspace of a vector space $V$ and $f: V\to V$ a linear map such that $f(V_1)\subset V_1$. Then
\[ \det f = \det f|_{V_1} \det \bar{f},
\]
where $\bar{f}:V/V_1 \to V/V_1$ is the linear map induced by $f$ on $V/V_1$.
\end{lemma}
\begin{proof} Pick a basis $\{e_1,e_2,\ldots ,e_k\}$ of $V_1$ and complete it to a basis of $V$. Under this basis, the, say $n\times n$, matrix $M_f$ corresponding to the linear map $f$ takes the form
\[
M_f = \left(\begin{array}{cc} M_1 & * \\ 0 & M_2 \end{array}\right),
\]
where $M_1$ is a $k\times k$ matrix. We have
\[ \det M_f = \sum_{\sigma\in S_n} \mathrm{sgn} (\sigma) \prod_{i=1}^n a_{i\sigma(i)},
\]
where $a_{ij}$ denotes the entry of $M_f$ which is on the $i$th row and $j$th column. Notice that for any $\sigma$ such that $\sigma(j)>k$ for some $j\le k$, there exists $i>k$ such that $\sigma(i)\le k$, so $\prod_{i=1}^n a_{i\sigma(i)}=0$. As such, we can restrict to those $\sigma\in S_n$ such that $\sigma(i)\le k$ for all $i\le k$. So $\sigma =\sigma_1 \circ \sigma_2$, where $\sigma_1(i)=i$ for all $i>k$ and $\sigma_2(i)=1$ for all $i\le k$. Hence
\begin{eqnarray*}
\det M_f &=& \Bigg(\sum_{\sigma_1\in S_k} \mathrm{sgn} (\sigma_1) \prod_{i=1}^k a_{i\sigma_1(i)}\Bigg)  \Bigg(\sum_{\sigma_2\in S_{n-k}} \mathrm{sgn} (\sigma_2) \prod_{i=1}^n a_{i\sigma_2(i)}\Bigg) \\
&=& \det M_1 \det M_2.
\end{eqnarray*}
Since the determinant of an endomorphism on a vector space does not depend on the chosen basis of the vector space, we have that $\det f|_{V_1} =\det M_1$, $\det \bar{f} = \det M_2$ and so
\[ \det f = \det f|_{V_1} \det \bar{f}.
\]
\end{proof}

The corollary of the following proposition will be used in order to put all matrices in the family $\{sA+tB : (s,t)\in\C^2\}$ in a special form.
\begin{proposition} \label{formker}
Let $(A,B)\in \M_d \times \M_d$, with $\ker A \cap \ker B = \{0\}$, be such that $\det(sA+tB) = 0$ for all $s,t \in \C$. Assume $A, B$ are generic in the family $\{sA+tB : (s,t)\in\C^2\}$. Let
\[V = \mathrm{span}(\{\ker (sA+tB):(s,t) \ \mathrm{is} \  \mathrm{generic}\}).\] 
Then
\begin{itemize}
\item[(a)] $A(V)=B(V)$ and
\item[(b)] there exist $W_S\subset \C^d$ and $W_T\in \C^d$ such that $\C^d = W_S \oplus V$, $\C^d = W_T \oplus A(V)$, $A(W_S) \subset W_T$ and $B(W_S) \subset W_T$.
\end{itemize}
\end{proposition}
\begin{proof} Let $\dim \ker A = \dim \ker B =r$. We first consider a map $\varphi : \C^d \to \C^{d-r}$ such that $\ker \varphi \cap \mathrm{Im} A = \{0\}$ and $\ker \varphi \cap \mathrm{Im} B = \{0\}$. The existence of such a $\varphi$ can be deduced by making the simple observation that given any two hyperplanes in $\C^d$ one can always find a vector that is not contained in any of these two hyperplanes. Since $r\ge 1$, $\mathrm{Im} A$ and $\mathrm{Im} B$ are contained in two hyperplanes and one can produce a vector $v_1$ such that $v_1 \not\in \mathrm{Im} A \cup \mathrm{Im} B$. We can then repeat the argument with $\mathrm{span}(\mathrm{Im} A \cup v_1)$ in the place of $\mathrm{Im} A$ and $\mathrm{span}(\mathrm{Im} B \cup v_1)$ in the place of $\mathrm{Im} B$ to produce a vector $v_2\not\in \mathrm{span}(\mathrm{Im} A \cup v_1) \cup \mathrm{span}(\mathrm{Im} B \cup v_1)$. We may repeat this procedure $r$ times to produce linearly independent vectors $v_1, \ldots ,v_r$ such that $\mathrm{span}(v_1, \ldots ,v_r) \cap \mathrm{Im} A = \{0\}$ and $\mathrm{span}(v_1, \ldots ,v_r) \cap \mathrm{Im} B = \{0\}$. It then suffices to choose any linear map $\varphi : \C^d \to \C^{d-r}$ with $ \ker \varphi = \mathrm{span}(v_1, \ldots ,v_r)$.

Note that there exist linearly independent vectors $u_i, 1 \le i \le \dim V$ such that $u_i \in \ker (s_i A+t_i B)$ for $(s_i, t_i)$ generic and $s_i, t_i \not= 0$. The reason that we may choose $s_i, t_i \not= 0$ is that any vector $v\in\ker A$ or $v\in\ker B$ is the limit of a sequence of vectors in $V_0 := \{\ker (s A+t B) : (s, t) \ \mathrm{is} \ \mathrm{generic} \ \mathrm{and} \ s, t\not= 0\}$ and therefore $V=\mathrm{span}(V_0)$.
In turn, to see that any $v\in\ker A$ (similarly for $v\in \ker B$) is the limit of a sequence of vectors in $V_0$, take any open neighbourhood $U_v$ of $(v,1,0)$ in the inverse image of $X_1$ under the projectivisation map, which is an irreducible component of $\tilde{X}$ (here we use the notation of Lemma \ref{components}). The dimension of $U_v$ equals $\dim X_1 +1$. If $U_v$ contains no vectors of the form $(u,s,t)$ for $u\in\C^d$ and $s,t\not=0$, then $U_v\subset (\ker A \times (1,0)) \cup (\ker B \times (0,1))$ by Lemma \ref{components}, hence $\dim U_v = \dim X_1$ which is a contradiction. For $u_i$ as above, we have that $s_i Au_i = -t_iBu_i$. Since the $u_i$ generate $V$, it follows that $$A(V)=B(V).$$

Now let $A_1, B_1 : \C^d / V \to \C^{d-r} / \varphi(A(V))$ be the linear maps induced by $\varphi \circ A$ and $\varphi \circ B$ respectively. We have $\ker \varphi \circ A = \ker A \subset V$ and $\ker \varphi \circ B = \ker B \subset V$ so $A_1, B_1$ are injective. Moreover, $\dim (\C^d / V) = d- \dim V = \dim (\C^{d-r} / \varphi(A(V)))$, hence $A_1, B_1$ are invertible. We may then consider the linear map $A_1^{-1}B_1:\C^d / V\to\C^d / V$ and we let $S$ denote the set of roots of its characteristic polynomial. Pick $T\subset V$ such that $V=\ker A \oplus \ker B \oplus T$ and $T$ is generated by vectors $u$ such that $B(u)=\lambda A(u)$, $\lambda\in\C\setminus S$. Avoiding a finite set of $\lambda$ can be achieved by the same argument of the previous paragraph and it implies that $$A(T)=B(T).$$

We now decompose $\C^d = \ker \varphi \oplus A(\ker B) \oplus A(T) \oplus U$ for some subspace $U\subset\C^d$ and define $W'_T:=\ker\varphi \oplus A(T) \oplus U$. Note that since $\ker A \cap \ker B = \{0\}$, we have $\dim W'_T = d-r$. Let $W'_S := A^{-1}(W'_T)\cap B^{-1}(W'_T)$. Suppose that there is a $v\in W'_S \cap (\ker A \oplus \ker B)$. Then $Av\in W'_T$ and $Av\in A(\ker B)$. But $W'_T\cap A(\ker B) =\{0\}$ which implies that $v\in\ker A$. Furthermore, $Bv\in W'_T$ and $W'_T\cap B(V) = W'_T \cap A(V) = A(T) = B(T)$, implying that $Bv\in B(T)$. However, since $V=\ker A \oplus \ker B \oplus T$, we have $B(V)=B(\ker A) \oplus B(T)$, so $Bv=0$ i.e. $v\in\ker B$. Since we are working under the assumption that $\ker A \cap \ker B = \{0\}$, we must have $v=0$, hence
\begin{equation} \label{WS1}
W'_S \cap (\ker A \oplus \ker B) = \{0\}.
\end{equation}
In addition, 
\[\dim A^{-1}(W'_T)\ge d-r \quad \mathrm{and} \quad \dim B^{-1}(W'_T)\ge d-r,
\]
so
\begin{eqnarray}
\dim W'_S &=& \dim  A^{-1}(W'_T) + \dim  B^{-1}(W'_T) - \dim (A^{-1}(W'_T)+ B^{-1}(W'_T)) \nn \\
&\ge& d-2r. \label{WS2}
\end{eqnarray}
By \eqref{WS1} and \eqref{WS2}, we have that 
\begin{equation} \label{WS3}
\C^d = W'_S \oplus \ker A \oplus \ker B.
\end{equation}
Note that there is a canonical isomorphism $W'_S \simeq \C^d / \ker A \oplus \ker B$.

Let $A_2, B_2 : W'_S \to\varphi(W'_T)$ be the two linear maps induced by $A$ and $B$ respectively, i.e. $A_2 = \varphi \circ A|_{W'_S}$, $B_2 = \varphi \circ B|_{W'_S}$. Because of \eqref{WS3} both $A_2$ and $B_2$ are injective and $\dim W'_S=d-2r$. Also, since $\ker \varphi \subset W'_T$, $\dim \varphi(W'_T) = d-2r$, so $A_2$ and $B_2$ are invertible.  In addition, since $A(T)=B(T)\subset W'_T$, we have $T\subset W'_S$ and $A_2(T)=B_2(T)$. Therefore the map $A_2^{-1}B_2 : W'_S\to W'_S$ satisfies $A_2^{-1}B_2(T)=(T)$.

By Lemma \ref{subspace}, the characteristic polynomial of $A_2^{-1}B_2$ is $P_1P_2$ where $P_1$ is the characteristic polynomial of $A|_T^{-1}B|_T$ and $P_2$ is the characteristic polynomial of $A_1^{-1}B_1$ thought of as an endomorphism on $W'_S / T \simeq \C^d / V$. Since the roots of $P_1$ and $P_2$ are different, there exists $W_S$ such that $W'_S = W_S \oplus T$ (implying $\C^d=W_S \oplus V$ by \eqref{WS3}) and $\varphi\circ A(W_S)=\varphi\circ B(W_S)$. If we take $W_T=\varphi^{-1} A_2(W_S)$, then $A(W_S)\subset W_T$ and $B(W_S) \subset W_T$ trivially. To see that $\C^d = W_T \oplus A(V)$, assume first that $v\in A(V)$ and $v\in W_T$. The latter inclusion is equivalent to
\[ \varphi(v) \in A_2 (W_S) \Leftrightarrow \exists u\in W_S \ \mathrm{s.t.} \ \varphi(A(u)) = \varphi(v) \Leftrightarrow \exists u\in W_S \ \mathrm{s.t.} \ A(u)=v, 
\]
since $\varphi$ is injective on $\mathrm{Im} A$. But $\C^d = W_S \oplus V$, so $W_S\cap V = \{0\}$ which implies that $A(W_S)\cap A(V) = \{0\}$ because $\ker A \subset V$. Hence $W_T\cap A(V)=\{0\}$. Finally, $\dim W_T = d - r - \dim T$ and $\dim A(V) = r +\dim T$, so $\dim W_T + \dim A(V) = d$ and the assertion $\C^d = W_T \oplus A(V)$ is proven.
\end{proof}

\begin{corollary} \label{matrixform}
Let $(A,B)\in \M_d \times \M_d$ be such that $\mathrm{span}(\mathrm{Im} A, \mathrm{Im} B)= \C^d$ and $\det(sA+tB) = 0$ for all $s,t \in \C$. Assume $A, B$ are generic in the family $\{sA+tB : (s,t)\in\C^2\}$ and let
\[U = \bigcap_{(s,t) \ \mathrm{generic}} (sA+tB)(\C^d).\] 
Then
\begin{itemize}
\item[(a)] $A^{-1} (U) = B^{-1} (U)$ and
\item[(b)] there exist $W_S\subset \C^d$ and $W_T\in \C^d$ such that $\C^d = W_S \oplus A^{-1}(U)$, $\C^d = W_T \oplus U$, $A(W_S) \subset W_T$ and $B(W_S) \subset W_T$.
\end{itemize}
\end{corollary}

\begin{proof}
If $v\in \ker A^\top \cap \ker B^\top$, then $v\perp A(\C^d)$ and $v\perp B(\C^d)$. Since $\mathrm{span}(A(\C^d),$ $B(\C^d))= \C^d$, we have $v=0$. Hence $\ker A^\top \cap \ker B^\top = \{0\}$.
Now let
\[
V = \mathrm{span}(\{\ker (sA^\top+tB^\top):(s,t) \ \mathrm{is} \  \mathrm{generic}\}).
\]
Note here that because of Corollary \ref{equivgeneric}, the fact that the row rank and column rank of any matrix are equal, $A$ and $B$ are square matrices and the rank-nullity theorem, we have that $s_0A+t_0B$ is generic in the family $\{sA+tB : (s,t)\in\C^2\}$ if and only if $s_0A^\top +t_0B^\top$ is generic in the family $\{sA^\top +tB^\top : (s,t)\in\C^2\}$.

Observe that
\[
v\in\ker(sA^\top+tB^\top) \Leftrightarrow v\perp (sA+tB)(\C^d).
\]
So, $v\in V$ implies $v\in U^\perp$. Likewise, $v\in V^\perp$ imples $v\perp \ker(sA^\top+tB^\top)$ for all generic $(s,t)$, and so $v\in (sA+tB)(\C^d)$ for all generic $(s,t)$, i.e. $V^\perp \subset U$. Since $U^\perp \subset (V^\perp)^\perp = V$, we obtain $V=U^\perp$.

By part (a) of Proposition \ref{formker} we have $A^\top (V) = B^\top (V)$, which together with $A^\top (V) = (A^{-1}(U))^\perp$ and $B^\top (V) = (B^{-1}(U))^\perp$ gives
\[ A^{-1}(U) = B^{-1}(U). \]
We also use Proposition \ref{formker} to write $\C^d = W'_S \oplus V$ and $\C^d = W'_T \oplus V$ with $A^\top (W'_S) \subset W'_T$ and $B^\top (W'_S) \subset W'_T$. Picking $W_S=(W'_T)^\perp$ and $W_T=(W'_S)^\perp$ we have
\[ W_S = (W'_T)^\perp \subset \left(A^\top (W'_S)\right)^\perp = A^{-1}\left((W'_S)^\perp\right) = A^{-1}(W_T), \]
hence $A(W_S)\subset W_T$. Likewise  $B(W_S)\subset W_T$ completing the proof.
\end{proof}

\section{$(\rho^L \times \rho^R \times \sigma)$-semistability in $\M_d \times \M_d$} \label{section6}

The first part of the proof of Theorem \ref{theorem:F_maps_semistable_to_semistable} is to consider pairs of symmetric matrices as elements in the space of pairs of general matrices $\M_d \times \M_d$ and relate $\rho$-semistability in $\mathscr{C}_d$ to $(\rho^L \times \rho^R \times \sigma)$-semistability in $\M_d \times \M_d$. To this end we first recall the following result that can be found in \cite{DMV}.
\begin{lemma}[\protect{\cite[Lemma\@ 18]{DMV}}] \label{DMVLemma18}
Given $(A,B) \in \operatorname{Sym}^2(\C^d)\times \operatorname{Sym}^2(\C^d)$, an element $\mathscr{A}_{A, B}\in\mathscr{C}_d$ is $\rho$-semistable if and only if $(A, B)$ is $(\rho \times \sigma)$-semistable.
\end{lemma}
\begin{proof}
The implication that is actually relevant for the proof of Theorem \ref{theorem:F_maps_semistable_to_semistable} is nearly trivial. Indeed, if $\mathscr{A}_{A, B}\in\mathscr{C}_d$ is $\rho$-semistable, then there exists a $\rho$-invariant homogeneous polynomial $P$ on $((\mathbb{C}^d)^{\ast})^{\otimes 4}$ such that $P(\mathscr{A}_{A,B}) \neq 0$; but since $\mathscr{A}_{\cdot,\cdot}$ is $\sigma$-invariant and homogeneous, the homogeneous polynomial $Q := P(\mathscr{A}_{\cdot,\cdot})$ is $(\rho\times \sigma)$-invariant, and has $Q(A,B) \neq 0$.

The reverse implication relies on the First Fundamental Theorem for $\SL(2)$-invariants, is only slightly more involved, and is included in the statement for completeness. The full argument can be found in \cite{DMV}, Lemma 18. 
\end{proof}
With Lemma \ref{DMVLemma18} in mind, the purpose of the remainder of this section is to show the following.
\begin{proposition}\label{lemma:semistability_preservation}
An element $(A,B) \in \operatorname{Sym}^2(\C^d)\times \operatorname{Sym}^2(\C^d)$ is $(\rho \times \sigma)$-semistable if and only if it is $(\rho^L \times \rho^R \times \sigma)$-semistable as an element of $\M_d \times \M_d$.
\end{proposition}
The following characterisation of $(\rho\times\sigma)$-semistability was proven in \cite{DMV}.
\begin{theorem}[\protect{\cite[Proposition\@ 20]{DMV}}]\label{thm:rho_sigma_semistability_characterisation}
An element $(A,B) \in \operatorname{Sym}^2(\C^d)\times \operatorname{Sym}^2(\C^d)$ is $(\rho\times\sigma)$-semistable if and only if the homogeneous polynomial $(s,t) \mapsto \det(sA + tB)$ does not vanish identically and has no roots of multiplicity greater than $d/2$.
\end{theorem}
As it turns out, the same criterion characterises $(\rho^L \times \rho^R \times \sigma)$-semistability, from which Proposition \ref{lemma:semistability_preservation} is deduced at once.
\begin{theorem}\label{thm:rho_L_rho_R_sigma_semistability_characterisation}
An element $(A,B) \in\M_d \times \M_d$ is $(\rho^L \times \rho^R \times \sigma)$-semistable if and only if the homogeneous polynomial $(s,t) \mapsto \det(sA + tB)$ does not vanish identically and has no roots of multiplicity greater than $d/2$.
\end{theorem}
The remainder of the section is dedicated to the proof of Theorem \ref{thm:rho_L_rho_R_sigma_semistability_characterisation}, which will follow the same lines as the proof of Theorem \ref{thm:rho_sigma_semistability_characterisation} in \cite{DMV}, in particular by considering the cases of non-vanishing and vanishing $\det(sA+tB)$ separately. 
\subsection{The case $\det(sA+tB)$ not identically vanishing}
We will follow closely the argument in \cite{DMV} while being light on details -- the reader is invited to consult that reference should they feel the need for additional clarification. Let 
\[ \Delta_{(A,B)}(s,t) := \det(sA+tB) \]
for ease of reference; thus $\Delta$ is a map $\M_d \times \M_d \to \C_d[s,t]$, where the latter denotes the homogeneous polynomials in $\C[s,t]$ of degree $d$. It is immediate to see that $\Delta$ is $(\rho^L \times \rho^R)$-invariant. Define the action $\tilde{\sigma}$ of $\SL(\C^2)$ on polynomials in $\C_d[s,t]$ given by 
\[ \bar{\sigma}_N P(s,t) := P( (s,t)N), \]
where $(s,t)N$ denotes the product of the vector $(s,t)$ by the matrix $N \in \SL(\C^2)$ to the right. We can verify by a simple calculation that 
\[ \Delta_{\sigma_N (A,B)} = \bar{\sigma}_N \Delta_{(A,B)} \]
As a consequence, we have that if $(A,B)$ is $(\rho^L \times \rho^R \times \sigma)$-unstable, then $\Delta_{(A,B)}$ is $\bar{\sigma}$-unstable in $\C_d[s,t]$. It was shown in \cite{DMV} Lemma 23 (as an easy consequence of the Hilbert-Mumford criterion) that $P \in \C_d[s,t]$ is $\bar{\sigma}$-semistable if and only if $P$ does not have any roots of multiplicity greater than $d/2$. An immediate consequence is that if $(A,B)$ is $(\rho^L \times \rho^R \times \sigma)$-unstable then $\Delta_{(A,B)}$ has roots of multiplicity greater than $d/2$, thus showing one direction of the equivalence in Theorem \ref{thm:rho_L_rho_R_sigma_semistability_characterisation}. It therefore remains to prove the opposite direction, which we will do in the rest of the section.\par 
Assume from now on that $\Delta_{(A,B)}$ does not vanish identically but has a root of multiplicity greater than $d/2$; our task is to show that $(A,B)$ is $(\rho^L \times \rho^R \times \sigma)$-unstable. We first reduce to $A$ being in Jordan normal form and $B$ being equal to the identity. Indeed, there exist $s_0, t_0$, not both zero, such that $c:=\det(s_0A+t_0B)\not=0$. Say $t_0\not= 0$ and let
\[
N = \left(\begin{array}{cc} t_0^{-1} c^{1/d} & 0 \\ s_0 c^{-1/d} & t_0c^{-1/d}\end{array}\right).
\]
We have $\sigma_N (A,B) = ((c^{1/d}/t_0)A, c^{-1/d}(s_0A+t_0B))=:(\tilde{A},\tilde{B})$ and $\det \tilde{B} = 1$. Let $P\in \SL(\C^d)$ be such that $P^{-1} \tilde{B}^{-1} \tilde{A} P$ is in Jordan normal form. Then, for $(A',B'):=\rho^L_{P^{-1} \tilde{B}^{-1}} \rho^R_P \sigma_N (A,B)$ we have that $A'$ is in Jordan normal form and $B'=I_d$.
The pair $(A,B)$ is $(\rho^L \times \rho^R \times \sigma)$-unstable if and only if $(A',B')$ is. Notice that 
\[ \det(sA'+tI_d) = \det(s\tilde{A}+t\tilde{B}) = \bar{\sigma}_N \det(sA + tB); \]
thus from the assumption on the roots of $\Delta_{(A,B)}$ and the fact that a $\bar{\sigma}$-action leaves the multiplicities of the roots unchanged, we can conclude that $A'$ has an eigenvalue $\lambda_{\ast}$ of algebraic multiplicity $m_{\ast} > d/2$. Notice that 
\[ N_0 = \begin{pmatrix}
1 & -\lambda_{\ast} \\ 0 & 1
\end{pmatrix} \in \SL(\C^2) \]
and that $\sigma_{N_0}(A',I_d) = (A' - \lambda_{\ast}I_d ,I_d)$, where now $A' - \lambda_{\ast}I_d$ is in Jordan normal form and has $0$ as eigenvalue of algebraic multiplicity $m_{\ast}$. Thus it will suffice to show that if $X \in \M_d$ is in Jordan normal form and has $0$ as eigenvalue of algebraic multiplicity $m_{\ast} > d/2$, then $(X,I_d)$ is $(\rho^L \times \rho^R \times \sigma)$-unstable. 
Assume, without loss of generality, that $X$ has a Jordan block of size $\ell\times\ell$ with eigenvalue $0$ at its top left corner. Let $M_{\lambda} \in \SL(\C^d)$ be given by 
 \[ M_{\lambda} = \left(\begin{array}{cccccc} \lambda^{a_1} &&&&& \\ &\ddots &&&& \\ && \lambda^{a_\ell}&&& \\ &&& 1 && \\ &&&& \ddots & \\ &&&&& 1 \end{array}\right), \]
where we choose the $a_j \in \mathbb{Z}$, $1\le j\le\ell$, so that $a_1 + \ldots + a_\ell = 0$ and such that $a_j > a_{j-1}$ for all $j \in \{2, \ldots, \ell\}$. We see then by a direct calculation that 
\[
M_{\lambda}^{-1} X M_{\lambda} = \left(\begin{array}{ccccc} 0 & \lambda^{a_2 - a_1} &&& \\ & 0 & \ddots && \\ && \ddots & \lambda^{a_\ell - a_{\ell -1}} & \\ &&& 0 & \\ &&&& * \end{array}\right) .
\]
Let $X_0 := \lim_{\lambda \to 0} M_{\lambda}^{-1} X M_{\lambda}$. Since 
\[ \rho^{L}_{M_{\lambda}^{-1}} \rho^{R}_{M_{\lambda}^{\top}}(X,I_d) = (M_{\lambda}^{-1} X M_{\lambda},I_d), \]
we have that 
\[ \lim_{\lambda \to 0} \rho^{L}_{M_{\lambda}^{-1}} \rho^{R}_{M_{\lambda}^{\top}}(X,I_d)= (X_0,I_d), \]
and $(X,I_d)$ is $(\rho^L \times \rho^R \times \sigma)$-unstable if and only if $(X_0,I_d)$ is. Observe that the first $\ell$ columns of $X_0$ are zero. Repeating this process for all Jordan blocks of $X$ of eigenvalue $0$ we see that $\tilde{m}_{\ast} := \dim \ker X_0 \ge m_{\ast}$.

We will now show directly that $(X_0,I_d)$ is unstable for the $(\rho^R \times \sigma)$ action and thus $(\rho^L \times \rho^R \times \sigma)$-unstable a fortiori.\footnote{It is also unstable for the $(\rho^L \times \sigma)$ action, by an adaptation of the argument given.} Define $\tilde{M}_{\lambda} \in \SL(\C^d)$ by 
 \[ \tilde{M}_{\lambda} = \left(\begin{array}{c|c} \lambda^{-2(d-\tilde{m}_\ast)} I_{\tilde{m}_\ast} & \\ \hline &  \lambda^{2\tilde{m}_\ast} I_{d-\tilde{m}_\ast} \end{array}\right), \]
and for an integer $q$ such that $2\tilde{m}_{\ast} > q > 2(d-\tilde{m}_{\ast})$ let 
\[ N_{\lambda} := \begin{pmatrix}
\lambda^{-q} & 0 \\ 0 & \lambda^q
\end{pmatrix} \in \SL(\C^2) \]
(observe that $q$ exists because $\tilde{m}_{\ast} > d - \tilde{m}_{\ast}$ by assumption). Then $\rho^R_{\tilde{M}_{\lambda}^{\top}} \sigma_{N_{\lambda}}(X_0,I_d) \linebreak = (\lambda^{-q} X_0 \tilde{M}_{\lambda}, \lambda^q \tilde{M}_{\lambda})$ and a direct calculation shows that
\[ \lambda^q\tilde{M}_{\lambda} = \left(\begin{array}{c|c} \lambda^{q-2(d-\tilde{m}_\ast)} I_{\tilde{m}_\ast} & \\ \hline &  \lambda^{q+2\tilde{m}_\ast} I_{d-\tilde{m}_\ast} \end{array}\right) \]
and
\[
\lambda^{-q} X_0 \tilde{M}_\lambda = \lambda^{2\tilde{m}_{\ast} - q} X_0.
\]
As the exponents are all positive, we see that 
\[ \lim_{\lambda \to 0} \rho^R_{\tilde{M}_{\lambda}^{\top}} \sigma_{N_{\lambda}}(A,X_0) = (0,0), \]
so that $(X_0,I_d)$ is indeed unstable.

\subsection{The case $\det(sA+tB)$ identically vanishing}
It remains to address the case in which $\det(sA + tB) \equiv 0$, for which we have to show that $(A,B)$ is necessarily $(\rho^L \times \rho^R \times \sigma)$-unstable. A subcase of this which is dealt with effortlessly is that in which
\[ \operatorname{Im}A + \operatorname{Im} B \neq \C^d. \]
Indeed, if let us denote the strict subspace $\operatorname{Im}A + \operatorname{Im} B$ by $H$ and can pick any complement $H'$ (that is, such that $H \oplus H' = \C^d$). Choose a basis $\{f_1,\ldots ,f_{\dim H}\}$ of $H$ and $\{g_1,\ldots ,g_{\dim H'}\} $ and combine them to construct a basis $\{f_1,\ldots ,f_{\dim H}, g_1,\ldots ,\linebreak g_{\dim H'}\}$ of $\C^d$. We may scale $f_1$ to ensure that the change of basis matrix $P$ from the standard basis to this basis has $\det P=1$. Let $(M_{\lambda})_{\lambda} \subset \SL(\C^d)$ be given by
 \[ M_{\lambda} = \left(\begin{array}{c|c} \lambda^{d-\dim H} I_{\dim H} & \\ \hline &  \lambda^{-\dim H} I_{d-\dim H} \end{array}\right), \]
For such $(A,B)$'s we have then that 
\[
\lim_{\lambda \to 0} \rho^{L}_{M_{\lambda}} \rho^L_{P^{-1}} (A,B) = \lim_{\lambda \to 0} \lambda^{d - \dim H}(P^{-1}A,P^{-1}B) = (0,0)
\] 
and therefore they are $\rho^{L}$-unstable (hence $(\rho^L \times \rho^R \times \sigma)$-unstable a fortiori).\par
To treat the remaining subcase we will rely on the structural Corollary \ref{matrixform}, 
%
%
to construct a one-parameter subgroup in $\SL(\C^d)\times \SL(\C^d)$ that shows that $(A,B)$ is $(\rho^L \times \rho^R)$-unstable (hence $(\rho^L \times \rho^R \times \sigma)$-unstable a fortiori). Firstly, using a $\sigma$-action we may assume that $(A,B)$ are generic. Then, using Corollary \ref{matrixform} (and the notation within it), we choose a basis $\{f_1,\ldots ,f_{\dim A^{-1}(U)}\}$ of $A^{-1}(U)$ and $\{f_{\dim A^{-1}(U)+1},\ldots ,f_d\}$ of $W_S$ to construct a basis $\{f_1, \ldots ,f_d\}$ of $\C^d$ (as above we scale $f_1$ so that the change of basis matrix $Q$ from the standard basis to this basis has $\det Q=1$). Likewise, we choose a basis $\{g_1,\ldots ,g_{\dim U}\}$ of $U$ and a basis $\{g_{\dim U+1},\ldots ,g_d\}$ of $W_T$ to construct a basis $\{g_1,\ldots  ,g_d\}$ of $\C^d$ with change of basis matrix with respect to the standard basis $P$ (again we may assume that  $\det P=1$). Let $M_{\lambda}$ be given by 
\[ M_{\lambda} = \left(\begin{array}{c|c} \lambda^{d-\dim U} I_{\dim U} & \\ \hline &  \lambda^{-\dim U} I_{d-\dim U} \end{array}\right) \]
and $N_{\lambda}$ such that 
\[ N_{\lambda} = \left(\begin{array}{c|c} \lambda^{-d+\dim A^{-1}(U)} I_{\dim A^{-1}(U)} & \\ \hline &  \lambda^{\dim A^{-1}(U)} I_{d-\dim A^{-1}(U)} \end{array}\right). \]
Then we see by a direct calculation and the Corollary \ref{matrixform} that 
\[ \rho^L_{M_{\lambda}} \rho^R_{N_{\lambda}} \rho^L_{P^{-1}} \rho^R_Q (A,B) = \lambda^{\dim A^{-1}(U) - \dim U} (P^{-1}AQ,P^{-1}BQ), \]
which, since $\dim A^{-1}(U) > \dim U$, shows that $(A,B)$ is $(\rho^L \times \rho^R)$-unstable by taking $\lambda \to 0$.

\section{Semistability of elements of $\M_d\times \M_d\sslash\rho^L$ under an $\SL(\C^2)$ action} \label{section7}

We first need to describe the space $\M_d\times \M_d\sslash\rho^L$. To do so, we use the following lemma whose proof dates from the nineteenth century.
\begin{lemma}\label{lemma:left_nvariants}
Let $\bm{v}_i, 1\le i \le 2d$, denote the $i$th column of the $d \times 2d$ matrix $(A \ B)$. For $1\le i_1< \ldots <i_d \le 2d$, the polynomials 
\begin{equation} \label{left_invariants}
P_{i_1,\ldots,i_d}(A,B)=\det(\bm{v}_{i_1} \cdots \bm{v}_{i_d})
\end{equation}
in the entries of $(A,B)\in \M_d\times \M_d$ generate the algebra of $\rho^L$-invariant polynomials on $\M_d\times \M_d$.
\end{lemma}
\begin{proof} For a proof see e.g. Theorem 2.1 in \cite{Do}.
\end{proof}

A useful corollary of Lemma \ref{lemma:left_nvariants} is the following characterisation of $\rho^L$-unstable points of $\M_d\times \M_d$.

\begin{corollary} \label{cor:left_unstability}
An element $(A,B)\in \M_d\times \M_d$ is $\rho^L$-unstable if and only if \[\mathrm{Im}A + \mathrm{Im}B \not=\C^d.\]
\end{corollary}
\begin{proof}
Pick a maximal number of columns of $(A \ B)$ that are linearly independent, say $\bm{w}_1, \ldots, \bm{w}_k$. If $(A,B)$ is $\rho^L$-unstable, i.e. all $d\times d$ minors of $(A \ B)$ are equal to 0, we must have that $k<d$. The $d\times 2d$ matrix $(\bm{w}_1 \cdots \bm{w}_k \ \bm{0} \cdots \bm{0})$ has the same image as $(A \ B)$ and so $\dim (A \ B)(\C^{2d}) = k<d$. By considering the action of $(A \ B)$ on the standard unit vectors in $\C^{2d}$, we see that $A(\C^d)\cup B(\C^d)\subset (A \ B)(\C^{2d})\not= \C^d$.

Conversely, if $\mathrm{Im}A + \mathrm{Im}B \not=\C^d$, then  $\mathrm{Im}A + \mathrm{Im}B$ is contained in a hyperplane of $\C^d$, hence any $d$ columns of $(A \ B)$ forming a minor in \eqref{left_invariants} will be linearly dependent.
\end{proof}
Recal from Section \ref{cgg} that the map $\Psi : \M_d\times \M_d \to \C^{\frac{(2d)!}{(d!)^2}}$ defined by $$\Psi(A,B)=(P_{i_1,\ldots,i_d}(A,B))_{1\le i_1< \ldots <i_d \le 2d},$$ where $\bm{v}_i, 1\le i \le 2d$, denotes the $i$th column of the $d \times 2d$ matrix $(A \ B)$, is the quotient map from $\M_d\times \M_d \to \M_d\times \M_d \sslash \rho^L := \Psi(\M_d\times \M_d)$.

Since $\tilde{\mathcal{F}}$ is a $\rho^L$-invariant polynomial on $\M_d\times \M_d$, $\tilde{\mathcal{F}}$ factors through $\M_d\times \M_d\sslash\rho^L$, that is there exists a regular function $\tilde{\mathcal{F}}_L$ on $\M_d\times \M_d\sslash\rho^L$ such that $\tilde{\mathcal{F}}= \tilde{\mathcal{F}}_L \circ \Psi$. Moreover, because the actions $\rho^L$ and $\sigma$ on $\M_d\times \M_d$ commute, we can define an action $\tilde{\sigma}$ on $\M_d\times \M_d\sslash\rho^L$ such that the map $\tilde{\mathcal{F}}$ further factors through the quotient $(\M_d\times \M_d\sslash\rho^L)\sslash\tilde{\sigma}$. The action $\tilde{\sigma}$ is defined for any $N\in \SL(\C^2)$ as follows: given a point $\Psi(A,B)\in\M_d\times \M_d\sslash\rho^L$ for some $(A,B)\in \M_d\times \M_d$,  we let
\[ \tilde{\sigma}_N \Psi(A, B) := \Psi(\sigma_N(A,B)).
\]
The fact that $\tilde{\sigma}_N$ is well-defined and Zariski continuous being a consequence of \eqref{piorbit} and the fact that $\rho^L$ and $\sigma$ commute hence 
\[
\sigma_N\{\rho^L_M (A,B) : M \in\SL(\C^d)\} = \{\rho^L_M\sigma_N(A,B) : M \in\SL(\C^d)\}.
\]
Clearly, $\tilde{\sigma}_N$ is invertible with $\tilde{\sigma}_N^{-1}=\tilde{\sigma}_{N^{-1}}$ and as a consequence of Corollary \ref{cor:left_unstability} satisfies $\tilde{\sigma}_N(0)=0$. Indeed, $\sigma_N$ maps $\rho^L$-unstable points to $\rho^L$-unstable points because if $\mathrm{Im}A+\mathrm{Im}B\not=\C^d$, then  $\mathrm{Im}(\mu A +\nu B)+\mathrm{Im}(\mu'A + \nu' B)\not=\C^d$ for any $\mu,\nu,\mu',\nu'\in\C$. In addition,  $\tilde{\mathcal{F}}_L$ is $\tilde{\sigma}$-invariant because
\[ \tilde{\mathcal{F}}_L (\tilde{\sigma}_N \Psi(A, B)) = \tilde{\mathcal{F}}_L (\Psi(\sigma_N(A,B))) = \tilde{\mathcal{F}}_L (\Psi(A,B))
\]
for all $(A,B)\in \M_d\times \M_d$ and all $N\in \SL(\C^2)$, hence there exists a regular function $\mathcal{G}$ on $(\M_d\times \M_d\sslash\rho^L)\sslash\tilde{\sigma}$ such that 
\begin{equation} \label{G}
\tilde{\mathcal{F}}= \mathcal{G}\circ \tilde\Psi,
\end{equation} 
where $\tilde\Psi$ is the double quotient map $\tilde\Psi:\M_d\times \M_d \to (\M_d\times \M_d\sslash\rho^L)\sslash\tilde{\sigma}$.

Since $\rho^L$ and $\sigma$ commute, we may define an action $\rho^L \times \sigma$ on $\M_d\times\M_d$ by
\[
(\rho^L \times \sigma)_{M,N} (A,B) = \rho^L_M \sigma_N (A,B),
\]
for any $M\in\SL(\C^d)$, $N\in\SL(\C^2)$ and $(A,B)\in\M_d\times\M_d$. Given any generators $Q_1, \ldots , Q_K$ of the $\tilde\sigma$-invariant regular functions on $\M_d\times \M_d\sslash\rho^L$, one may check that $Q_1 \circ\Psi, \ldots , Q_K \circ\Psi$ generate the algebra of $(\rho^L \times \sigma)$-invariant regular functions on $\M_d\times \M_d$, hence
\[
\M_d\times \M_d \sslash \rho^L \times \sigma = (\M_d\times \M_d\sslash\rho^L)\sslash\tilde{\sigma}.
\]

It is the characterisation of the $\tilde{\sigma}$-semistability/unstability of elements of \linebreak $\M_d\times \M_d\sslash\rho^L$ that is the main goal this section.

\begin{proposition} \label{SL2semistability}
A non-zero element $\Psi(A,B)\in \M_d\times \M_d\sslash\rho^L$, where $(A,B)\in \M_d\times \M_d$, is $\tilde{\sigma}$-semistable if and only if for all $(s,t)\not= (0,0)$ we have
\[ \operatorname{rk}(sA + tB) \geq d/2.
\]
\end{proposition}
\begin{proof}
Suppose first that there exists $(s_0,t_0)\not= (0,0)$ such that $\operatorname{rk}(s_0A + t_0B) < d/2$. If $t_0=0$, then $\operatorname{rk}A<d/2$. Otherwise, for
\[ N=\left(\begin{array}{cc} s_0 & t_0 \\ -1/t_0 & 0 \end{array}\right),
\]
we have $\sigma_N (A,B) = (s_0A + t_0B, -t_0^{-1}A) =: (A',B')$ and $\operatorname{rk}A'<d/2$. Because $\tilde{\sigma}$-semistability of $\Psi(A,B)$ is the same as $\tilde{\sigma}$-semistability of $\tilde{\sigma}_N\Psi(A,B)=\Psi(\sigma_N(A,B))=\Psi(A',B')$, we may assume that $\operatorname{rk}A<d/2$. This implies that $A$ has strictly less than $d/2$ linearly independent columns so that the only $P_{i_1,\ldots,i_d}$ that are not zero at $(A,B)$ satisfy
\[ \#\{j:i_j>d\} > \#\{j:i_j\le d\},
\]
i.e. one has to pick more columns from $B$ than from $A$ in the determinants defining the $P_{i_1,\ldots,i_d}$. For all such $P_{i_1,\ldots,i_d}$ and
\begin{equation} \label{M_lambda}
M_\lambda = \left(\begin{array}{cc} 1/\lambda & 0 \\ 0 & \lambda\end{array}\right), 
\end{equation}
we have
\begin{eqnarray*}
\lim_{\lambda\to 0} \tilde{\sigma}_{M_\lambda}P_{i_1,\ldots,i_d}(A,B) & = & \lim_{\lambda\to 0} P_{i_1,\ldots,i_d}(\lambda^{-1}A,\lambda B) \\
& = & \lim_{\lambda\to 0} \lambda^{\#\{j:i_j>d\} - \#\{j:i_j\le d\}} P_{i_1,\ldots,i_d}(A,B) \ = \ 0,
\end{eqnarray*}
so $\Psi(A,B)$ is $\tilde{\sigma}$-unstable.

For the converse, observe first that for each $\Psi(A,B)\in \M_d\times \M_d\sslash\rho^L$ such that $\operatorname{rk} A = k \ge d/2$, $\operatorname{rk} B = l\ge d/2$, we can find indices $1\le i_1< \ldots <i_d \le 2d$ satisfying $\#\{j:i_j>d\} \le \#\{j:i_j\le d\}$ and $P_{i_1,\ldots,i_d}(A,B) \not= 0$. The indices may be found as follows. The columns of $(A \ B)$, $\bm{v}_i$, $1\le i\le 2d$, span $\C^d$ otherwise $P_{i_1,\ldots,i_d}(A,B) = 0$ for all $1\le i_1< \ldots <i_d \le 2d$, hence $\Psi(A,B)=0$. We then choose $k$ linearly independent columns of $A$ and complete this set to a basis of $\C^d$ by further choosing columns of $B$ - each column being considered after the initial selection iteratively and either included in the basis if it is linearly independent to the previously chosen columns or otherwise discarded. In addition, by swapping $A$ and $B$ in the above argument, we see that we can also find indices $1\le i'_1< \ldots <i'_d \le 2d$ satisfying $\#\{j:i'_j>d\} \ge \#\{j:i'_j\le d\}$ and $P_{i'_1,\ldots,i'_d}(A,B) \not= 0$.

We then use the Hilbert-Mumford criterion and consider all one-parameter subgroups of $\SL(\C^2)$. Recall that they are all of the form $N^{-1}M_\lambda N$, with $M_\lambda$ as in \eqref{M_lambda} and $N$ an element of $\SL(\C^2)$. By the properties of $\tilde{\sigma}_{N^{-1}}$, we have
\begin{align*}
0 \in \overline{\{\Psi(\sigma_{M_\lambda N}(A,B)):\lambda\in\C^\times\}}^\mathrm{Zar} \Leftrightarrow 0 & \in \tilde{\sigma}_{N^{-1}} \left(\overline{\{\Psi(\sigma_{M_\lambda N}(A,B)):\lambda\in\C^\times\}}^\mathrm{Zar}\right) \\
& = \overline{\tilde{\sigma}_{N^{-1}}\big(\{\Psi(\sigma_{M_\lambda N}(A,B)):\lambda\in\C^\times\}\big)}^\mathrm{Zar} \\
& = \overline{\{\Psi(\sigma_{N^{-1}M_\lambda N}(A,B)):\lambda\in\C^\times\}}^\mathrm{Zar},
\end{align*}
which, because $\C$ is algebraicly closed and $\{\Psi(\sigma_{M_\lambda N}(A,B)):\lambda\in\C^\times\}$ is a constructible set, is equivalent to showing that
\begin{equation} \label{orbit1}
0 \not\in \overline{\{\Psi(\sigma_{M_\lambda N}(A,B)):\lambda\in\C^\times\}},
\end{equation}
the latter closure being taken in the standard topology. Let
\[
N=\left(\begin{array}{cc} \mu & \nu \\ \mu' & \nu'
\end{array}\right).
\]
We may apply the argument in the previous paragraph to the pair of matrices $(\tilde{A},\tilde{B})=(\mu A+\nu B,\mu' A+\nu' B)$ to produce indices that correspond to choices of columns of $(\tilde{A} \ \tilde{B})$, $1\le i_1< \ldots <i_d \le 2d$ satisfying $\#\{j:i_j>d\} \le \#\{j:i_j\le d\}$ and $P_{i_1,\ldots,i_d}(\tilde{A},\tilde{B}) \not= 0$, and $1\le i'_1< \ldots <i'_d \le 2d$ satisfying $\#\{j:i'_j>d\} \ge \#\{j:i'_j\le d\}$ and $P_{i'_1,\ldots,i'_d}(\tilde{A},\tilde{B}) \not= 0$. This way we have isolated two components of $\Psi$ (only one in the case where $\#\{j:i_j>d\} = \#\{j:i_j\le d\}$) that are such that one of the two will diverge to $\infty$ as $\lambda\to 0$ or as $\lambda\to\infty$, except in the case where $\#\{j:i_j>d\} = \#\{j:i_j\le d\}$ in which case the sole component is left unchanged under the action of $\sigma_{M_\lambda}$ and is non-zero. In all cases, we see that \eqref{orbit1} is satisfied, so $\Psi(A,B)$ is $\tilde\sigma$-semistable.
\end{proof}

\section{Non-zero coefficients of $\mathcal{B}_t$}\label{section:algorithm}
%

Because generators of the algebra of invariant polynomials can always be taken to be homogeneous (of possibly different degrees), $(\M_d\times \M_d\sslash\rho^L)\sslash\tilde{\sigma} = \M_d\times \M_d \sslash \rho^L \times \sigma$ is a weighted cone. Because $\rho^R$ commutes with both $\rho^L$ and $\sigma$, by the same argument above Proposition \ref{SL2semistability}, we may define an action $\bar\rho^R$ on $(\M_d\times \M_d\sslash\rho^L)\sslash\tilde{\sigma}$ by
\[
\bar\rho^R_M \tilde\Psi (A, B) := \tilde\Psi (\rho^R_M (A,B)),
\]
for any $M\in\SL(\C^d)$. Hence
\begin{eqnarray*}
\mathcal {G}(\bar\rho^R_M \tilde\Psi (A, B)) &=& \mathcal{G}(\tilde\Psi (\rho^R_M (A,B))) = \tilde{\mathcal{F}}[\rho^R_M (A,B))]= \tilde\rho^R_M \tilde{\mathcal{F}}[A,B] \\ &=& \tilde\rho^R_M \mathcal{G}(\tilde\Psi (A,B)),
\end{eqnarray*}
so we are set up to use Lemma \ref{zerotozero} with the map $\mathcal{G}: (\M_d\times \M_d\sslash\rho^L)\sslash\tilde{\sigma} \to ((\C^d)^{\ast})^{\otimes d}$ and the actions $\bar{\rho}^R$ and $\tilde{\rho}^R$. Trivially, $\Psi$ maps $\rho^L \times \sigma \times \rho^R$-semistable points $(A,B)$ to $\bar\rho^R$-semistable points, so the proof of Theorem \ref{theorem:F_maps_semistable_to_semistable} will be complete once we show that $\mathcal{G}^{-1}(0)=0$.

\begin{proposition}\label{prop:F_not_vanishing}
Suppose $(A,B)\in \M_d\times \M_d$ satisfy 
\begin{equation} \label{span} \mathrm{Im}A + \mathrm{Im}B =\C^d \end{equation} and
\begin{equation} \label{rank} \operatorname{rk}(sA + tB) \geq d/2 \qquad \text{ for all } \ (s,t) \neq (0,0), \end{equation}
that is $\tilde\Psi(A,B) \not= 0$. Then $\mathcal{G}(\tilde\Psi(A,B)) = \tilde{\mathcal{F}}[A,B] \not= 0$.
\end{proposition}
\noindent{\it Proof of Proposition \ref{prop:F_not_vanishing}.} Recall that for any $(A,B)\in \M_d\times \M_d$, $\tilde{\mathcal{F}}[A,B]$ is a $d$-linear functional on $\C^d$, so showing that $\tilde{\mathcal{F}}[A,B] \not= 0$ means identifying $d$ vectors on which $\tilde{\mathcal{F}}[A,B]$ evaluates to a non-zero constant. Moreover, since $\tilde{\mathcal{F}}[A,B] \not= 0 \Leftrightarrow \tilde\rho^R_M \tilde{\mathcal{F}}[A,B] \not= 0$ for any $M\in \SL(\C^d)$ and since
\[ \tilde\rho^R_{M_1} \tilde{\mathcal{F}}[A,B] = \mathcal {G}(\bar\rho^R_{M_1} \tilde\Psi (A, B)) =  \mathcal {G}(\tilde\Psi (\rho^R_{M_1} \sigma_N \rho^L_{M_2} (A, B))) = \tilde{\mathcal {F}}[\rho^R_{M_1} \sigma_N \rho^L_{M_2} (A, B)],
\]
for any $M_1, M_2 \in \SL(\C^d)$ and any $N \in \SL(\C^2)$, we may substitute in our proof a pair of matrices $(A, B)$ by a pair of the form $\rho^R_{M_1} \sigma_N \rho^L_{M_2} (A, B)$ for appropriate $M_1, M_2 \in \SL(\C^d)$ and $N \in \SL(\C^2)$. With these considerations in mind, we bring the matrices $A$ and $B$ in convenient forms. We describe what these forms are, and how to obtain them by applying appropriate actions, by first considering the case where $\det(sA+tB)\not \equiv 0$ and then the case where $\det(sA+tB)\equiv 0$.

\vspace{.5em}
\noindent {\it Case of $\det(sA+tB)$ not identically vanishing.}

\vspace{.5em}
Note that in this case \eqref{span} is automatically satisfied. The assumption here implies that we may assume that one of the two matrices, say $B$, is equal to the identity and $A$ is in Jordan normal form. This is because there exist $s_0, t_0$, not both zero, such that $\det(s_0A+t_0B)\not=0$. Say $t_0\not= 0$ and let
\[
N = \left(\begin{array}{cc} 1/t_0 & 0 \\ s_0 & t_0\end{array}\right).
\]
We have $\sigma_N (A,B) = ((1/t_0)A, s_0A+t_0B)=:(\tilde{A},\tilde{B})$ and $\det \tilde{B} \not= 0$. Let $P\in \SL(\C^d)$ be such that $P^{-1} \tilde{B}^{-1} \tilde{A} P$ is in Jordan normal form. We then have that $\rho^L_{P^{-1} \tilde{B}^{-1}} \rho^R_P \sigma_N (A,B)$ is equal to a pair of matrices, the first of which is in Jordan normal form and the second one is the identity. Finally, if it happens that $A$ is in Jordan normal form with a zero eigenvalue and $B$ is the identity, then there exists $\epsilon >0$ such that $A+\epsilon B$ is also in Jordan normal form with no zero eigenvalues. We may then apply a further action $\sigma_{\tilde{N}}$ with 
\[
\tilde{N} = \left(\begin{array}{cc} 1 & \epsilon \\ 0 & 1\end{array}\right),
\]
leading to a pair of matrices, the first of which is in Jordan normal form with no zero eigenvalues and the second one is the identity. This has the effect that both $A$ ane $B$ are generic and $\ker A = \ker B = 0$. 

Condition \eqref{rank} guarantees that the number of Jordan blocks in $A$ corresponding to a single eigenvalue (say $\lambda$) must be less than or equal to $d/2$, otherwise the matrix $A-\lambda B$ would have more than $d/2$ zero columns, contradicting \eqref{rank}.

\vspace{.5em}
\noindent {\it Case of $\det(sA+tB)$ vanishing identically.}
\vspace{.5em}

Here we use Corollary \ref{matrixform} and the notation in its statement. Recall that $U$ is the intersection of the generic images of $sA+tB$, that is
\[U = \bigcap_{(s,t) \ \mathrm{generic}} (sA+tB)(\C^d).\] 
By possibly applying a $\sigma$ action, we may assume that $A$ and $B$ are generic. Let 
\[
k:=\dim\ker A=\dim\ker B,\quad k_1:=\dim (\ker A\cap \ker B),\quad k_2:=k-k_1. 
\]
Following Corollary \ref{matrixform} we choose bases for the source and target of $A$ and $B$ as follows. To build a basis for the source $\C^d$, first choose a basis $\{f_1,\ldots ,f_{k_1}\}$ of $\ker A \cap \ker B$ and complete it to a basis of $\ker B$ by picking extra vectors $\{u_1,\ldots ,u_{k_2}\}$ in $\ker B$. Complete this in turn to a basis of $B^{-1}(U)$ by further picking vectors $v_1,\ldots ,v_{\dim U}$ in $B^{-1}(U)$. Then choose a basis $\{w_1,\ldots ,w_{d-k-\dim U}\}$ of $W_S$. The set of vectors \[\{f_1,\ldots ,f_{k_1},u_1,\ldots ,u_{k_2},v_1,\ldots ,v_{\dim U},w_1,\ldots ,w_{d-k-\dim U}\}\] forms a basis for the source $\C^d$. To form a basis for the target $\C^d$, we pick the linearly independent vectors $\{Bv_1,\ldots ,Bv_{\dim U},Bw_1,\ldots ,Bw_{d-k-\dim U}\}$ and complete to a basis of $\C^d$ by choosing $k$ extra vectors arbitrarily. In the new bases the linear maps corresponding to $sA+tB$ are given by $d\times d$ matrices of the form
\begin{equation} \label{form}
\renewcommand*{\arraystretch}{0}
\begin{array}{cc}
&\begin{array}{ccc} \ \overbrace{\hphantom{0}}^{k_1} & \mspace{-9mu} \overbrace{\hphantom{\ \ \ * \ \ \ }}^{k_2+\dim U} & \hphantom{00} \end{array} \\ \renewcommand*{\arraystretch}{1}
\begin{array}{c} {\scriptstyle \dim U} \{ \\ \hphantom{0} \end{array} \mspace{-28mu} & \renewcommand*{\arraystretch}{1} \left(\begin{array}{c|c|c} \, \ 0 \, \ & \, \ \ \ * \ \ \ & 0 \\ \hline 0 & \, 0 & *\end{array}\right),
\end{array}
\end{equation}
that is the top left block has $\dim U$ rows and $k_1$ columns, the next block to its right  has $\dim U$ rows and $k_2+\dim U$ columns, etc. Moreover, in the chosen bases, $B$ is given by
\begin{equation} \label{Bform}
B=\left(\begin{array}{c|c}
0&I_{d-k} \\ \hline 0 & 0
\end{array}\right),
\end{equation}
with $I_{d-k}$ the $(d-k) \times (d-k)$ identity matrix. Changing the bases of source and target corresponds to applying $\rho^L_{P^{-1}}  \rho^R_Q$, for $P,Q\in \SL(\C^d)$, to $(A,B)$, which we can do. Hence we may assume from now on that all matrices $sA+tB$ have the form \eqref{form} and $B$ is given by \eqref{Bform}. By \eqref{form}, 
\begin{equation} \label{Aform}
A = \left(\begin{array} {c|c|c|c}
&A_1&A_2& \\ \hline &&& A_3 \\ \hline &&& A_4
\end{array}\right),
\end{equation}
where the blank spaces correspond to $0$ entries, $A_1$, $A_2$ have $\dim U$ rows and $k_2$, $\dim U$ columns respectively, and $A_3, A_4$ have $d-k-\dim U$ columns and $d-k-\dim U, k$ rows respectively. Furthermore, for $M\in \SL(\C^{\dim U}), N\in \SL(\C^{d-k-\dim U})$, we have
\begin{align*}
& \left(\begin{array}{c|c|c} M^{-1} && \\ \hline & N^{-1} & \\ \hline && I_k \end{array}\right) \left(\begin{array} {c|c|c|c}
&A_1&A_2& \\ \hline &&& A_3 \\ \hline &&& A_4
\end{array}\right)
\left(\begin{array}{c|c|c} I_k && \\ \hline & M & \\ \hline && N \end{array}\right) \\
&=  \left(\begin{array} {c|c|c|c}
&M^{-1}A_1&M^{-1}A_2M& \\ \hline &&& N^{-1}A_3 N \\ \hline &&& A_4 N
\end{array}\right),
\end{align*}
effectively allowing us to put the $A_2$ and $A_3$ blocks in Jordan normal form. At the same time, we have
\[
\left(\begin{array}{c|c|c} M^{-1} && \\ \hline & N^{-1} & \\ \hline && I_k \end{array}\right) \left(\begin{array}{c|c} &I_{d-k} \\ \hline  &  \end{array}\right) \left(\begin{array}{c|c|c} I_k && \\ \hline & M & \\ \hline && N \end{array}\right) = \left(\begin{array}{c|c} &I_{d-k} \\ \hline  &  \end{array}\right),
\]
so these same actions leave $B$ unchanged. Therefore we assume for the remainder of this section that both $A$ and $B$ are of the form \eqref{form}, $B$ is of the form \eqref{Bform} and $A$ is of the form \eqref{Aform} with $A_2$ and $A_3$ in Jordan normal form. We note further that the columns of $A_4$ must span the last $k$ coordinates of $\C^d$ because of condition \eqref{span}. Hence, there is at least one collection of $k$ columns of $A_4$ that are linearly independent and the algorithm presented below will pick one such collection. In fact, for each linearly independent column ${\bf a}$ of $A_4$ that we will want to pick, we make a "preparatory" $\rho^L$ action that ensures that $(0,\ldots ,{\bf a})$ is in the basis of the target $\C^d$. Equivalently, one can think of this as making a preparatory row reduction (which amounts to a $\rho^L$ action) that leaves the first $d-k$ rows of $A$ and $B$ unchanged and row reduces the last $k$ rows of $A$ so that the $k$-tuple $(1,0,\ldots ,0)$ appears in the place of ${\bf a}$. Finally, the columns of $A_1$ must be linearly independent. In the particular case of $k=0$ ($\det (sA+tB) \not\equiv 0$), $B$ is the identity matrix and $A$ is in Jordan normal form.

We now proceed to identify non-zero coefficients of $\tilde{\mathcal{F}}[A,B]$, first for the case when $k_2=0$ and then for the general case. Recall that for any vectors $v_j \in\C^d$, $w_j\in\C^d$, $1\le j \le d/2$, and $e_1,\ldots ,e_d$, the standard basis vectors in $\C^d$, the $d$-linear functional $\tilde{\mathcal{F}}[A,B]$ is given by
\begin{equation} \label{wedge}
\tilde{\mathcal{F}}[A,B](v_1, w_1; \ldots; v_{d/2}, w_{d/2}) \bigwedge_{i=1}^d e_i = \bigwedge_{j=1}^{d/2} (A v_j \wedge B w_j + A w_j \wedge B v_j).
\end{equation}
If the $v_j, w_j$ are picked to be standard basis vectors, then the terms in the wedges in the right hand side of \eqref{wedge} are simply columns of the matrices $A, B$. If, for a choice of $v_j, w_j$, $1\le j \le d/2$, the right hand side of \eqref{wedge} reduces to a $d$-fold wedge of linearly independent vectors, then for those $v_j, w_j$ we will have $\tilde{\mathcal{F}}[A,B](v_1, w_1; \ldots; v_{d/2}, w_{d/2}) \not= 0$ as required. In each of the two cases below, we present an algorithm that will iteratively build such a $d$-fold wedge on the right hand side of \eqref{wedge} in $d/2$ steps by picking a $v_j, w_j$ pair appropriately at each step. Our initial data are $d\times d$ matrices $A,B$ of forms \eqref{Bform}, \eqref{Aform}, that satisfy conditions \eqref{span} and \eqref{rank}. We describe one step in each algorithm and make sure that at the end of the step we have data that corresponds to a pair of $(d-2)\times (d-2)$ matrices of forms \eqref{Bform}, \eqref{Aform}, that still satisfy conditions \eqref{span} and \eqref{rank}. 

We define for convenience
\[
T(v,w) := Av\wedge Bw+Aw \wedge Bv,
\]
for any $v,w\in\C^d$, hence \eqref{wedge} becomes
\begin{equation} \label{T4}
 \tilde{\mathcal{F}}[A,B](v_1, w_1; \ldots; v_{d/2}, w_{d/2}) \bigwedge_{i=1}^d e_i  = \bigwedge_{j=1}^{d/2} T(v_j,w_j).
\end{equation}

\subsection{Case 1: $k_2=0$}

Here $k_1=k$ and $A_1$ is not present in \eqref{Aform}. We first record all computations of $T(v,w)$ for the specific types of $v,w$ pairs that will be used in the algorithm. 
Here ${\bf a}$ denotes a column of $A_4$.

\begin{enumerate}[leftmargin=0.4cm]
\item[1.] The $j$th column of $A$ contains the first column of a Jordan block of $A_3$ with eigenvalue $\lambda$. Then
\begin{equation} \label{1st1st}
T(e_j,e_j) = 2 \left(\begin{array}{c}  \vdots \\ \lambda \\ \vdots \\ {\bf a} \end{array}\right) \wedge \left(\begin{array}{c} \vdots \\ 1 \\ \vdots \\ \hphantom{{\bf a}} \end{array}\right) = 2 \left(\begin{array}{c}  \vdots \\ \hphantom{\lambda} \\ \vdots \\ {\bf a} \end{array}\right) \wedge \left(\begin{array}{c} \vdots \\ 1 \\ \vdots \\ \hphantom{{\bf a}} \end{array}\right).
\end{equation}
\item[2.] The $j$th column of $A$ contains the second column of a Jordan block of $A_3$ of eigenvalue $\lambda$, whose first column is of the form $(\ldots, \lambda ,\ldots, {\bf 0})^\top$. Then
\begin{equation} \label{1st2nd}
T(e_{j-1},e_j) =  \left(\begin{array}{c}  \vdots \\ \lambda \\ \hphantom{\lambda} \\ \vdots \\ \hphantom{{\bf 0}} \end{array}\right) \wedge \left(\begin{array}{c} \vdots \\ \hphantom{\lambda} \\ 1 \\ \vdots \\ \hphantom{{\bf a}} \end{array}\right) + \left(\begin{array}{c}  \vdots \\ 1 \\ \lambda \\ \vdots \\ {\bf a} \end{array}\right) \wedge \left(\begin{array}{c} \vdots \\ 1 \\ \hphantom{\lambda} \\ \vdots \\ \hphantom{{\bf a}} \end{array}\right) = \left(\begin{array}{c}  \vdots \\ \hphantom{\lambda} \\ \hphantom{1} \\ \vdots \\ {\bf a} \end{array}\right) \wedge \left(\begin{array}{c} \vdots \\ 1 \\ \hphantom{1} \\ \vdots \\ \hphantom{{\bf a}} \end{array}\right).
\end{equation}
\item[3.] The $j$th column of $A$ contains the second column of a Jordan block of $A_2$ or $A_3$ of eigenvalue $\lambda$, and the entries of $A$ under the first and second columns of that Jordan block are all $0$. Then
\begin{equation} \label{2nd2nd}
T(e_j,e_j) = 2 \left(\begin{array}{c}  \vdots \\ 1 \\ \lambda  \\ \vdots \\ \hphantom{{\bf 0}} \end{array}\right) \wedge \left(\begin{array}{c} \vdots \\ \hphantom{\lambda} \\ 1 \\ \vdots \\ \hphantom{{\bf a}} \end{array}\right) = 2 \left(\begin{array}{c}  \vdots \\ 1 \\ \hphantom{1} \\ \vdots \\ \hphantom{{\bf 0}} \end{array}\right) \wedge \left(\begin{array}{c} \vdots \\ \hphantom{\lambda} \\ 1 \\ \vdots \\ \hphantom{{\bf a}} \end{array}\right).
\end{equation}
\item[4.] The $i$th and $j$th columns of $A$ contain the first columns of two distinct Jordan blocks of $A_2$ or $A_3$ both of eigenvalue $\lambda$, and the entries of $A$ under at least one of them are all $0$. Then (say the $j$th column has its last $k$ entries equal to $0$) 
\begin{equation} \label{1st1stll}
T(e_i,e_j) = \left(\begin{array}{c}  \vdots \\ \lambda \\ \vdots \\ \hphantom{\lambda} \\ \vdots \\ {\bf a} \end{array}\right) \wedge \left(\begin{array}{c} \vdots \\ \hphantom{1} \\ \vdots \\ 1 \\ \vdots \\ \hphantom{{\bf a}} \end{array}\right) + \left(\begin{array}{c}  \vdots \\ \hphantom{\lambda} \\ \vdots \\ \lambda \\ \vdots \\ \hphantom{{\bf a}} \end{array}\right) \wedge \left(\begin{array}{c} \vdots \\ 1 \\ \vdots \\ \hphantom{1} \\ \vdots \\ \hphantom{{\bf a}} \end{array}\right) = \left(\begin{array}{c}  \vdots \\ \hphantom{\lambda} \\ \vdots \\ \hphantom{\lambda} \\ \vdots \\ {\bf a} \end{array}\right) \wedge \left(\begin{array}{c} \vdots \\ \hphantom{1} \\ \vdots \\ 1 \\ \vdots \\ \hphantom{{\bf a}} \end{array}\right).
\end{equation}
\item[5.] The $i$th and $j$th columns of $A$ contain the first columns of two Jordan blocks of $A_2$ or $A_3$ of distinct eigenvalues $\lambda, \mu$, and the entries of $A$ under both of them are all $0$. Then
\begin{equation} \label{1st1stlm}
T(e_i,e_j) = \left(\begin{array}{c}  \vdots \\ \lambda \\ \vdots \\ \hphantom{\lambda} \\ \vdots \end{array}\right) \wedge \left(\begin{array}{c} \vdots \\ \hphantom{1} \\ \vdots \\ 1 \\ \vdots \end{array}\right) + \left(\begin{array}{c}  \vdots \\ \hphantom{\lambda} \\ \vdots \\ \mu \\ \vdots \end{array}\right) \wedge \left(\begin{array}{c} \vdots \\ 1 \\ \vdots \\ \hphantom{1} \\ \vdots \end{array}\right) = (\lambda-\mu) \left(\begin{array}{c}  \vdots \\ 1 \\ \vdots \\ \hphantom{\lambda} \\ \vdots \end{array}\right) \wedge \left(\begin{array}{c} \vdots \\ \hphantom{1} \\ \vdots \\ 1 \\ \vdots \end{array}\right).
\end{equation}
\item[6.] The $i$th column of $A$ contains the first column of a Jordan block of $A_2$ or $A_3$ and is of the form  $(\ldots, \lambda ,\ldots, {\bf 0})^\top$ and the $j$th column of $A$ contains the second column of a Jordan block of $A_2$ or $A_3$ whose first and second columns are of the form  $(\ldots, \lambda ,\ldots, {\bf 0})^\top$ and $(\ldots, 1 , \lambda ,\ldots, {\bf 0})^\top$ respectively (emphasising here that all these columns of $A$ have their last $k$ entries equal to $0$). Then
\begin{equation} \label{1st2nd0}
T(e_i,e_j) = \left(\begin{array}{c}  \vdots \\ \lambda \\ \vdots \\ \hphantom{\lambda} \\ \hphantom{\lambda} \\ \vdots \end{array}\right) \wedge \left(\begin{array}{c} \vdots \\ \hphantom{1} \\ \vdots \\ \hphantom{1} \\ 1 \\ \vdots \end{array}\right) + \left(\begin{array}{c}  \vdots \\ \hphantom{\lambda} \\ \vdots \\ 1 \\ \lambda \\ \vdots \end{array}\right) \wedge \left(\begin{array}{c} \vdots \\ 1 \\ \vdots \\ \hphantom{1} \\ \hphantom{1} \\ \vdots \end{array}\right) = \left(\begin{array}{c}  \vdots \\ \hphantom{\lambda} \\ \vdots \\ 1 \\ \hphantom{1} \\ \vdots \end{array}\right) \wedge \left(\begin{array}{c} \vdots \\ 1 \\ \vdots \\ \hphantom{1} \\ \hphantom{1} \\ \vdots \end{array}\right).
\end{equation}
\end{enumerate}

Note that the vectors in each of the wedge products in the right hand sides of equations \eqref{1st1st}-\eqref{1st2nd0} are either of the form $(0,\ldots ,0,1,0,\ldots ,0)$ or $(0,\ldots ,0,{\bf a})$. In the latter case, we would have performed a preparatory row reduction as discussed  in the paragraph after equation \ref{Aform}, which changes the vector $(0,\ldots ,0,{\bf a})$ to $(0,\ldots ,0,1,0,\ldots ,0)$, with the $1$ in the $(d-k+1)$th position. Then, for each vector $(0,\ldots ,0,1,0,\ldots ,0)$ present in the wedge in the right hand sides of equations \eqref{1st1st}-\eqref{1st2nd0}, with the $1$ in the $j$th position say, we delete the $j$th row of both $A$ and $B$ (the $j$th direction of the target $\C^d$ has been spanned) and the $(j+k)$th column of $A$ and $B$ if $j\le d-k$, or any of the first ${\bf 0}$ columns of  $A$ and $B$ if $j=d-k+1$. Thus, having deleted the same two rows and two columns of $A$ and $B$, we have created two $(d-2)\times (d-2)$ matrices, say $A'$ and $B'$  which are still of the forms \eqref{Bform} and \eqref{Aform}, satisfy condition \eqref{span} and, due to the choice of the $e_i,e_j$ to be fed into $T(\cdot ,\cdot)$, will also satisfy \eqref{rank} with $d$ reduced by $2$.

Let us now consider the implications of condition \eqref{rank} for the form of matrix $A$. To this end, for each $\lambda\in\C$ that is an eigenvalue of the matrices $A_2$ and/or $A_3$, let $V_\lambda$ be the vector subspace of $\C^k$ spanned by the $k$-tuples of entries in the last $k$ rows of $A$ that are below leading columns of Jordan blocks of $A_2, A_3$ with eigenvalue $\lambda$. Let also $n_\lambda$ denote the total number of Jordan blocks in $A_2$ and $A_3$ that have eigenvalue $\lambda$. Applying then \eqref{rank} with $s=1$ and $t=-\lambda$ gives
\begin{equation} \label{kernel}
k+n_\lambda - \dim V_\lambda \le \frac{d}{2},
\end{equation}
for every eigenvalue $\lambda$ of the matrices $A_2, A_3$. Indeed, condition \eqref{rank} is equivalent to \eqref{kernel} holding for every eigenvalue $\lambda$ of $A_2, A_3$. Therefore, it suffices for \eqref{kernel} to hold at each step of our algorithm to ensure that at the start of each subsequent step we have the same setup as at the outset. At each step, the right hand side of \eqref{kernel} is reduced by $1$, hence our choices of vectors to feed into $T(\cdot ,\cdot)$ are made in such a way as to ensure that the updated left hand side will not be greater than $d/2-1$.

As a warm-up, let us first deal with the case $k=\frac{d}{2}$. In this case, $A$ is of the form
\[
A=\left(\begin{array}{c|c} & A_3 \\ \hline & A_4 \end{array} \right) 
\]
with both $A_3, A_4$ being $d/2\times d/2$ matrices and all columns of $A_4$ being linearly independent standard unit vectors in view of the row reduction in the last $k$ rows, discussed in the paragraph directly after \eqref{1st2nd0}. In addition, $n_\lambda =\dim V_\lambda$ for each eigenvalue of $A_3$. Assuming that the $j$th column of $A$ contains a leading column of a Jordan block of $A_3$, we then apply, at each step of the algorithm, \eqref{1st1st} and observe that this application has the effect of reducing $k$ by $1$, leaving $n_\mu$ and $\dim V_\mu$ unchanged for any eigenvalue $\mu\not=\lambda$ of $A_3$, and either reducing both $n_\lambda$ and $\dim V_\lambda$ by $1$, if the Jordan block in question is a $1\times 1$ block, or leaving both $n_\lambda$ and $\dim V_\lambda$ unchanged if the Jordan block is at least of size $2\times 2$. All in all, \eqref{kernel} remains satisfied at the outset of each step and the wedge product that is built by following this procedure is equal to 
\[
\bigwedge_{j=d/2+1}^d T(e_j,e_j) = \pm 2^{d/2} \bigwedge_{i=1}^d e_i .
\]

We therefore assume in what follows that $k<\frac{d}{2}$. We call an eigenvalue $\lambda$ of $A_2, A_3$ {\it critical} if \eqref{kernel} is satisfied with equality and {\it non-critical} if \eqref{kernel} is satisfied with strict inequality. We claim that at most two such eigenvalues can be critical. To see this, let $\tilde{n}_\lambda$ be the total number of columns of all Jordan blocks of $A_2, A_3$ with eigenvalue $\lambda$ and $W_\lambda$ the vector subspace of $\C^k$ spanned by the $k$-tuples of entries in the last $k$ rows of $A$ below all such columns. Observe that for each $\lambda$, $n_\lambda - \dim V_\lambda \le \tilde{n}_\lambda - \dim W_\lambda$. This can be seen iteratively since, for each extra column of $A$ added to the original selection of columns, $\tilde{n}_\lambda$ increases by one, whereas $\dim W_\lambda$ either remains unchanged or increases by one. Hence, if $\lambda_1,\dots ,\lambda_l$ denote all eigenvalues of $A_2, A_3$, we have
\begin{equation} \label{sumcritical}
\sum_{j=1}^l n_{\lambda_j} - \dim V_{\lambda_j} \le \sum_{j=1}^l \tilde{n}_{\lambda_j} - \dim W_{\lambda_j} \le d-2k,
\end{equation}
because
$\sum_{j=1}^l \tilde{n}_{\lambda_j} = d-k$ and $\sum_{j=1}^l \dim W_{\lambda_j} \ge k$. Clearly, from \eqref{sumcritical}, at most two distinct $\lambda_j$ can satisfy \eqref{kernel} with equality and in that case $n_{\lambda_j} = \dim V_{\lambda_j}$ for all other $\lambda _j$. The choices we make in our algorithm split into $3$ cases, namely all $\lambda_j$ are non-critical, one $\lambda_j$ is critical or two $\lambda_j$ are critical. The treatment of the case $k=0$ is contained in what is presented below, with the understanding that then $A_4$ is not present in \eqref{Aform} and, whenever reference is being made to the entries in the last $k$ rows of $A$, the treatment is the same as if these entries are all equal to $0$.

Let us first consider the case where no eigenvalue of $A_2, A_3$ is critical. We then look at the Jordan blocks of $A_2, A_3$ and:
\begin{enumerate}[leftmargin=0.4cm]
\item[1.] If there exists a leading column of a Jordan block, say the $j$th column of $A$, such that the $k$-tuple of entries underneath it is non-zero, we then apply \eqref{1st1st}. Then, after deleting the relevant rows and columns, $k$ is reduced by $1$ and for any eigenvalue $\lambda$ of $A_2, A_3$, $n_\lambda$ and $\dim V_\lambda$ either remain unchanged or are reduced by $1$. In the worst case where $n_\lambda$ is unchanged and $\dim V_\lambda$ is reduced by $1$, \eqref{kernel} still holds, possibly now with equality.
\item[2.] Assuming that the $k$-tuples below all leading columns of Jordan blocks of $A_2, A_3$ are zero (so $\dim V_\lambda =0$), we look at all 2nd columns of Jordan blocks of $A_2, A_3$. If there exists one, say the $j$th column of $A$, such that the $k$-tuple of entries below it is non-zero, then we apply \eqref{1st2nd}. This has the effect of reducing $k$ by $1$ and leaving both $n_\lambda$ and $\dim V_\lambda$ unchanged, hence \eqref{kernel} is still satisfied at the next step.
\item[3.] Assuming that the $k$-tuples below all leading and 2nd columns of all Jordan blocks of $A_2, A_3$ are zero, we apply \eqref{2nd2nd} where the $j$th column of $A$ contains the 2nd column of a Jordan block of $A_2$ or $A_3$. Note that because of condition $\eqref{span}$ we cannot have that all Jordan blocks of $A_2, A_3$ are $1\times 1$ blocks with all entries below them $0$. Applying \eqref{2nd2nd} leaves $k$ unchanged, and for each eigenvalue $\lambda$ of $A_2, A_3$, $n_\lambda$ is unchanged or reduced by $1$ and $\dim V_\lambda$ is either unchanged or increased by $1$. In any case, \eqref{kernel} remains satisfied at the outset of the next step.
\end{enumerate}

Let us now consider the case where there is a single critical eigenvalue, say $\lambda$, of $A_2, A_3$. We will call any corresponding Jordan block of $A_2, A_3$ with that eigenvalue, a $\lambda$-block.
\begin{enumerate}[leftmargin=0.4cm]
\item[1.] If the $j$th column of $A$ contains a $1\times 1$ $\lambda$-block and the $k$-tuple consisting of the last $k$ entries in that column is non-zero, we then apply \eqref{1st1st}, which has the effect of reducing $k, n_\lambda$ and $\dim V_\lambda$ by $1$, so that \eqref{kernel} is still satisfied with equality ($\lambda$ being critical) at the next step. Similarly, for all other eigenvalues of $A_2, A_3$, \eqref{kernel} is still satisfied, possibly now with equality. Recall however that by \eqref{sumcritical} we can have at most two critical eigenvalues of $A_2, A_3$ at any stage.
\item[2.] Assume now that no $1\times 1$ $\lambda$-blocks with a non-zero $k$-tuple consisting of the last $k$ entries underneath them remain. If there are two distinct $\lambda$-blocks such that one is a $1\times 1$ block, with entries in the last $k$ rows underneath it all equal to $0$, and the other a block of size at least $2\times 2$, with the last $k$ entries under the leading column of the block not all equal to $0$, we then use \eqref{1st1stll} with the $j$th column being the one containing the $1\times 1$ block and the $i$th column being the one containing the leading column of the larger block. Then $k, n_\lambda$ and $\dim V_\lambda$ all decrease by $1$, hence \eqref{kernel} is still satisfied at the outset of the next step. Similarly, since $k$ decreases by $1$, for all other eigenvalues of $A_2, A_3$ \eqref{kernel} is still satisfied, possibly now with equality.
\end{enumerate}
Let us now consider the situations where we cannot apply 1. or 2. from directly above. These split in the following six subcases (A.--F.), not all of which are nor do they need to be mutually exclusive.
\begin{enumerate}[leftmargin=0.5cm]
\item[A.] No $1\times 1$ $\lambda$-block remains and there are $\lambda$-blocks with the entries in the last $k$ rows underneath the leading column of these blocks, not all $0$.
\end{enumerate}
We claim that in this case, there exists one such $\lambda$-block with the $k$-tuple consisting of the last $k$ entries under its second column being linearly independent to the $k$-tuples consisting of the last $k$ entries under the leading columns of all $\lambda$-blocks. Assuming the claim to be true, and with the $j$th column of $A$ containing the leading column of this block, we apply \eqref{1st1st} which has effect of decreasing $k$ by $1$ while leaving $n_\lambda$ and $\dim V_\lambda$ unchanged in \eqref{kernel}. Again, since $k$ decreases by $1$, for all other eigenvalues of $A_2, A_3$ \eqref{kernel} is still satisfied. 

To prove the claim, recall that because of \eqref{span}, there must be $k$ linearly independent columns of $A_4$. Hence there must be $k-\dim V_\lambda$ of these that are linearly independent to those under leading columns of $\lambda$-blocks (that span $V_\lambda$). By simply inspecting the structure of $A$ in \eqref{form}, \eqref{Aform}, we see that if none of these columns could be under a second column of a $\lambda$-block, there would only be
\[
d-k-2n_\lambda = d-k-(d-2k+2\dim V_\lambda) = k - 2\dim V_\lambda
\]
colums available for them to be located. That  would imply $k-\dim V_\lambda \le k-2\dim V_\lambda$, forcing $\dim V_\lambda =0$, which is a contradiction.
\begin{enumerate}[leftmargin=0.5cm]
\item[B.] $1\times 1$ $\lambda$-blocks remain, $\dim V_\lambda =0$ and, for some other eigenvalue $\nu$ of $A_2, A_3$, $\dim V_\nu >0$.
\end{enumerate}
We then use \eqref{1st1st} with a leading column of a $\nu$-block, with the last $k$ entries under it not all zero, belonging to the $j$ column of  $A$. This decreases $k$ by $1$ and leaves $n_\lambda$ and $\dim V_\lambda$ unchanged.
\begin{enumerate}[leftmargin=0.5cm]
\item[C.] $1\times 1$ $\lambda$-blocks remain, $\dim V_\lambda =0$ and for some other eigenvalue $\nu$ of $A_2, A_3$, $\dim V_\nu =0$.
\end{enumerate}
We then use \eqref{1st1stlm} with the $i$th and $j$th columns of $A$ containing the $1\times 1$ $\lambda$-block and a leading column of a $\nu$-block respectively, which has the effect of decreasing $n_\lambda$ by $1$ and leaving all other quantities in the left hand side of \eqref{kernel} unchanged.
\begin{enumerate}[leftmargin=0.5cm]
\item[D.] $\dim V_\lambda =0$ and there exists a second column of a $\lambda$-block such that the last $k$ entries underneath it are not all $0$.
\end{enumerate}
We perform \eqref{1st2nd} with the above mentioned second column contained in the $j$th column of $A$. This decreases $k$ by $1$ and leaves all other quantities in the left hand side of \eqref{kernel} unchanged.
\begin{enumerate}[leftmargin=0.5cm]
\item[E.] All entries beneath the leading and second columns of all $\lambda$-blocks are equal to $0$ and there are $1\times 1$ $\lambda$-blocks.
\end{enumerate}
We perform \eqref{1st2nd0} which decreases $n_\lambda$ by $1$ and leaves all other quantities in the left hand side of \eqref{kernel} unchanged.
\begin{enumerate}[leftmargin=0.5cm]
\item[F.] All entries beneath the leading and second columns of all $\lambda$-blocks are equal to $0$ and there are no $1\times 1$ $\lambda$-blocks.
\end{enumerate}
Here, if in addition there is a $\lambda$-block of size $2\times 2$, with its second column contained in the $j$th column of $A$, we then apply \eqref{2nd2nd}, which decreases $n_\lambda$ by $1$ and leaves all other quantities in the left hand side of \eqref{kernel} unchanged. If however, all $\lambda$-blocks are of size at least $3\times 3$, then we claim that there must be at least one $\lambda$-block such that the last $k$ entries under its third column are not all zero. Otherwise, arguing as in Subcase A, there are only
\[
d-k-3n_\lambda = d-k-\left(\frac{3d}{2}-3k\right) = 2k - \frac{d}{2}
\]
columns where the $k$ linearly independent columns of $A_4$ can be located. This implies $k\le 2k - \frac{d}{2}$ which is only possible if $k=\frac{d}{2}$, which is a case that was dealt with at the very start.

It remains to deal with the case of two critical eigenvalues of $A_2, A_3$, say $\lambda$ and $\mu$. Let $Y$ be  the subspace of $\C^k$ spanned by the columns of $A_4$ that are not underneath any leading columns of a $\lambda$-block or a $\mu$-block. We observe that, due to \eqref{span}
\begin{eqnarray*} \dim(V_\lambda+V_\mu+Y) &\le& \dim V_\lambda + \dim V_\mu + \dim Y = n_\lambda +n_\mu + 2k -d +\dim Y \\
&\le& d-k+2k-d=k = \dim(V_\lambda+V_\mu+Y),
\end{eqnarray*}
forcing equality throughout. Also
\begin{eqnarray*}
\dim(V_\lambda+V_\mu+Y) &=& \dim (V_\lambda +V_\mu) +\dim Y - \dim((V_\lambda +V_\mu) \cap Y) \\
&=& \dim V_\lambda + \dim V_\mu + \dim Y - \dim(V_\lambda \cap V_\mu) \\ && - \dim((V_\lambda +V_\mu) \cap Y),
\end{eqnarray*}
which implies that 
\begin{equation} \label{Vlm}
\dim (V_\lambda \cap V_\mu) = 0
\end{equation}
and 
\begin{equation} \label{VlmY}
\dim((V_\lambda +V_\mu) \cap Y)=0.
\end{equation}
We then follow steps 1.--2. and subcase A. of the algorithm for a single critical $\lambda$, while making the following observations/modifications.
\begin{enumerate}[leftmargin=0.4cm]
\item[1.] As above. Performing \eqref{1st1st} for a $1 \times 1$ $\lambda$-block leaves $\dim V_\mu$ unchanged by \eqref{Vlm}. Hence \eqref{kernel} is still satisfied for $\mu$ when $d$ is reduced by $2$, since $k$ is reduced by $1$ and $n_\mu$ is unchanged. One may also swap the roles of $\lambda$ and $\mu$ and perform \eqref{1st1st} for a $1 \times 1$ $\mu$-block.
\item[2.] Likewise, \eqref{kernel} is still satisfied for $\mu$ and one may also swap the roles of $\lambda$ and $\mu$.
\end{enumerate}
\begin{enumerate}[leftmargin=0.5cm]
\item[A.] Applies verbatim for $\lambda$ and also with $\lambda$ replaced by $\mu$.
\end{enumerate}
Note now that we have two eigenvalues, $\lambda, \mu$ of $A_2,A_3$, with $\dim V_\lambda = \dim V_\mu=0$ (all other cases have been dealt with by 1., 2. and A. above). Indeed $\dim V_\lambda=0$ and $\dim V_\mu=0$ imply $n_\lambda + n_\mu = d/2 - k + d/2 - k = d-2k$, which in turn implies that all colums of $A$ that do not contain a leading column of a $\lambda$-block or $\mu$-block, contain a non-zero $k$-tuple consisting of the entries in the last $k$ rows and these $k$-tuples are linearly independent. Hence we may use \eqref{1st1stlm} with the $i$th column of $A$ containing a leading column of a $\lambda$-block and the $j$th column of $A$ containing the leading column of a $\mu$-block. Depending on whether the $\lambda$-block chosen is a $1 \times 1$ block or not, either $n_\lambda$ decreases by $1$ or $\dim V_\lambda$ increases by $1$, respectively. Likewise for $\mu$. Hence in all cases \eqref{kernel} remains satisfied for both $\lambda$ and $\mu$ at the outset of the next step.

At the end of this algorithm we have produced vectors $v_1,w_1, \ldots ,v_{d/2},w_{d/2}$, each of which is a standard unit vector being repeated at most twice, such that
\[ \bigwedge_{j=1}^{d/2} T(v_j,w_j) = \pm 2^a \prod_{i\not= j} (\lambda_i-\lambda_j)^{b_{ij}} \bigwedge_{j=1}^d e_j \not= 0,
\]
where $\lambda_i, \lambda_j$ are distinct eigenvalues of $A_2, A_3$ and $a$ and the $b_{ij}$ are some integers whose precise value is inconsequential.

\subsection{Case 2: $k_2\ge 1$}

We first observe that if \eqref{kernel} holds for all eigenvalues of $A_2,A_3$, then the algorithm of Case 1 applies, in effect we ignore $A_1$, and we are done. Therefore, we need only consider the situation where there exists at least one eigenvalue $\lambda$ of $A_2,A_3$ such that 
\begin{equation} \label{star}
k + n_\lambda - \dim V_\lambda = \frac{d}{2} + N,
\end{equation}
for some integer $N\ge 1$. In fact, there can be at most one such $\lambda$ satisfying \eqref{star}. Suppose there is another eigenvalue $\mu$ satisfying
\[
k+n_\mu - \dim V_\mu = \frac{d}{2} + M.
\]
Because of condition \eqref{span} we could start with a basis of $V_\lambda+V_\mu$ and extend that to a basis of $\C^k$ using extra $k$-tuples corresponding to the last $k$ entries of columns of $A$. Hence the matrix $A$ must have a number of columns at least equal to
\begin{align*}
k+n_\lambda &+n_\mu+k-\dim(V_\lambda+V_\mu) \\ &= d + \dim V_\lambda +\dim V_\mu - \dim(V_\lambda+V_\mu) + N + M \\ & = d+\dim(V_\lambda\cap V_\mu) + N + M \\ & \le d,
\end{align*}
since $A$ is a $d\times d$ matrix. This implies that $M\le -N \le -1$, i.e. in the language of Case 1, all other eigenvalues are non-critical. 
Our overall strategy is to reduce to a situation where we can apply the algorithm of Case 1, by first choosing pairs of vectors to feed into $\tilde{\mathcal{F}}[A,B]$, in a number of steps, such that at each step $d$ decreases by $2$ and $N$ either remains unchanged or decreases by $1$ and eventually decreases to $0$.

We need to refine our notation $n_\lambda$, for each eigenvalue $\lambda$ of $A_2, A_3$, to distinguish the number of $\lambda$-blocks in $A_2$ and $A_3$. To this end, we let $m_\lambda$ denote the number of $\lambda$-blocks in $A_2$ and $l_\lambda$ the number of  $\lambda$-blocks in $A_3$, hence $n_\lambda = m_\lambda + l_\lambda$. To express condition \eqref{rank} in an analogous way to \eqref{kernel}, we need to look at $\ker (A-\lambda B)$. With
\[
r_\lambda := \ker \left(A_1 | A_2 - \lambda I_{\dim U} \ \right),
\]
\eqref{span} implies
\begin{equation} \label{kernel2}
k_1 + r_\lambda + l_\lambda - \dim V_\lambda \le \frac{d}{2},
\end{equation}
for each eigenvalue $\lambda$ of $A_2, A_3$.

Let us first consider the case where the unique $\lambda$ that satisfies \eqref{star} is non-zero. By \eqref{star} and \eqref{kernel2} we have
\[
r_\lambda \le k_2 + m_\lambda - N,
\]
hence the dimension of the image of $(A_1 | A_2 - \lambda I_{\dim U} \ )$ is greater than $\dim U - m_\lambda +N$. This image also contains the span of the standard unit vectors 
\[
\{ e_i : 1\le i\le \dim U, i\not= j_p, 1\le p\le m_\lambda\},
\]
where the $j_p$th row is the last row of the $p$th $\lambda$-block in $A_2$. Note that 
\[
\dim ({\rm span} \{ e_i : 1\le i\le \dim U, i\not= j_p, 1\le p\le m_\lambda\}) = \dim U - m_\lambda.
\]
Therefore, there exist $N$ vectors, which are columns of $A$ in positions between $k_1+1$ and $k_1+k_2$ and which we call {\it special}, such that these special vectors together with $\{ e_i : 1\le i\le \dim U, i\not= j_p, 1\le p\le m_\lambda\}$ form a linearly independent set. This linearly independent set can then be completed to a basis of $\C^{\dim U}$ by adding extra unit vectors $e_i$, where $i=j_p$ for a number of values of $p$ between $1$ and $m_\lambda$. In effect, we have replaced $N$ vectors from the standard basis of $\C^{\dim U}$, by $N$ columns of $A_1$. We even go further and assign a special vector to each standard basis vector that has been replaced.

Consider first the subcase where the $\lambda$ that satisfies \eqref{star} is non-zero and there exists a special column vector of $A$, say its $i$th column, that is assigned to a standard unit vector $e_{j_p}$, such that the $(j_p+k)$th column of $A$ contains a $1\times 1$ $\lambda$-block of $A_2$. We will then pair $e_i$ with some $e_\ell$, where the $\ell$th column of $A$ contains the leading column of a $\lambda$-block of either $A_2$ or $A_3$ (and will also satisfy further properties as specified shortly). With the $i$th column of $A$ taking the form $({\bf b},0,\ldots ,0)^\top$, where ${\bf b}\in \C^{\dim U}$, we have
\begin{equation} \label{pair1}
T(e_i, e_\ell) = \left(\begin{array}{c} {\bf b} \\ 0 \\ \vdots \\ 0 \end{array}\right) \wedge e_{\ell-k},
\end{equation}
since the $i$th column of the matrix $B$ is a zero column. With the above selection, we then delete the $(j_p+k)$th and $\ell$th columns and the $j_p$th and $(\ell-k)$th rows of $A$ and $B$. These deletions have the effect of decreasing $d$ by $2$, deleting the $(j_p+k)$th column decreases $m_\lambda$ by $1$, so in order to decrease $N$ by $1$ in \eqref{star}, we need to pick $\ell$ in such a way that either $m_\lambda$ decreases by an extra $1$ or $l_\lambda$ decreases by $1$ or $\dim V_\lambda$ increases by $1$. At the same time \eqref{kernel2} has to continue being satisfied.

Situations where $\ell$ is chosen between $k+1$ and $k+\dim U$ (and which result in $m_\lambda$ decreasing by $2$ overall) occur when $m_\lambda > k_2$ and when the $\ell$th column of $A$ contains a $1\times 1$ $\lambda$-block of $A_2$. Let $P:\C^{\dim U} \to \C^{\dim U - m_\lambda}$ be the projection that omits all the $j_q$th coordinates, $1\le q\le m_\lambda$. The $j_q$th rows of the matrix $A_2-\lambda I_{\dim U}$ are all zero rows. Hence 
\[
P(A_2-\lambda I_{\dim U})(\C^{\dim U}) \subset P( A_1 | A_2 - \lambda I_{\dim U} )(\C^{k_2 +\dim U}) 
\]
and
\[
\dim P(A_2-\lambda I_{\dim U})(\C^{\dim U}) = \dim (A_2-\lambda I_{\dim U})(\C^{\dim U}) = \dim U - m_\lambda.
\]
So, 
\[
\dim ( A_1 | A_2 - \lambda I_{\dim U} )(\C^{k_2 +\dim U}) \le \dim U - m_\lambda + k_2
\]
and the image of  $( A_1 | A_2 - \lambda I_{\dim U} )(\C^{k_2 +\dim U})$ under $P$ (i.e. deleting all the $j_q$th, $1\le q\le m_\lambda$, rows) contains a $(\dim U - m_\lambda)$-dimensional subspace. Therefore,
\[
\dim (\ker P \cap ( A_1 | A_2 - \lambda I_{\dim U} )(\C^{k_2 +\dim U})) \le k_2.
\]
The last inequality implies that, if $P_q:\C^{\dim U} \to \C^{\dim U - 1}$, $1\le q\le m_\lambda$, denotes the projection that omits the $j_q$th coordinate of $\C^{\dim U}$, then there exist $m_\lambda - k_2$ distinct $q$ such that
\[
\ker P_q \cap  ( A_1 | A_2 - \lambda I_{\dim U} )(\C^{k_2 +\dim U}) = \{0\}
\]
or equivalently
\begin{equation} \label{sameimage}
\dim P_q  ( A_1 | A_2 - \lambda I_{\dim U} )(\C^{k_2 +\dim U}) = \dim ( A_1 | A_2 - \lambda I_{\dim U} )(\C^{k_2 +\dim U}).
\end{equation}
Note that no $q$ for which the $j_q$th standard unit vector has been replaced by a special vector can satisfy \eqref{sameimage} because such an $e_{j_q}$ belongs to both $\ker P_q$ and to $( A_1 | A_2 - \lambda I_{\dim U} )(\C^{k_2 +\dim U})$. We are now in a position to state that if $m_\lambda > k_2$ and, for a $q$ that satisfies \eqref{sameimage}, the $(j_q+k)$th column of $A$ contains a $1\times 1$ $\lambda$-block of $A_2$, we then let $\ell=j_q +k$ and apply \eqref{pair1}. This has the effect of decreasing $m_\lambda$ by $2$ in \eqref{star} and decreasing $r_\lambda$ by $1$ in \eqref{kernel2}. The latter assertion follows because $2$ zero columns have been deleted from $A-\lambda B$ and 
\[
\dim P_p P_q  ( A_1 | A_2 - \lambda I_{\dim U} )(\C^{k_2 +\dim U}) = \dim ( A_1 | A_2 - \lambda I_{\dim U} )(\C^{k_2 +\dim U}) -1.
\]

If $m_\lambda > k_2$ and no such $q$ is available to us (the corresponding $j_q$th rows are the last rows of $\lambda$-blocks of size at least $2$), we can count the number of columns of $A_2$ and obtain a lower bound on $\dim U$. Indeed, the number of columns of $A_2$ is equal to $\dim U$, $k_2$ of them are zero columns and there are $m_\lambda - k_2$ $\lambda$-blocks of size at least $2$. Hence
\[ 
\dim U \ge k_2 + k_2 + 2(m_\lambda - k_2) = 2m_\lambda.
\]

In these cases, and when $m_\lambda \le k_2$, we claim that there is a column of $A$, say the $\ell$th, that contains a $1\times 1$ $\lambda$-block of $A_3$ such that the span of all $k$-tuples made out of entries in the last $k$ rows of $A$ under all leading $\lambda$-block columns except the $k$-tuple in column $\ell$ is equal to $V_\lambda$, or there is a column of $A$, say again the $\ell$th, that contains the leading column of a $\lambda$-block of $A_3$ of size at least $2\times 2$ with the property that if the $k$-tuple consisting of the entries of the last $k$ rows in column $\ell$ is replaced by the $k$-tuple consisting of the entries of the last $k$ rows in column $\ell +1$ in the definition of $V_\lambda$, that has the effect of increasing $\dim V_\lambda$ by $1$. Choosing such values of $\ell$ to feed into \eqref{pair1} has the effect of reducing $l_\lambda$ by $1$ (in the former case) or increasing $\dim V_\lambda$ by $1$ (in the latter case) in both \eqref{star} and \eqref{kernel2}, which is what we set out to do in order to have $N$ reduced by $1$ while keeping \eqref{kernel2} satisfied  at the beginning of the subsequent step.

The validity of the claim follows by counting columns in $A$, using \eqref{star} and \eqref{span} and noting that since $\dim U \ge m_\lambda + k_2$, we may always use here the estimate $\dim U \ge 2m_\lambda$. If columns $\ell$ as in the previous paragraph could not be found, we could span $\C^k$ by starting with a spanning set of $V_\lambda$ consisting of $\dim V_\lambda$ $k$-tuples under leading columns of $\lambda$-blocks and completing to a basis of $\C^k$ by choosing extra columns of $A_4$. Note however that there are $2(l_\lambda -\dim V_\lambda)$ $k$-tuples that are not picked in the construction of this basis since there are $l_\lambda -\dim V_\lambda$ $k$-tuples under leading columns of $\lambda$-blocks of $A_3$ that are linearly dependent to those that were picked to span $V_\lambda$, these $l_\lambda -\dim V_\lambda$ columns contain leading columns of $\lambda$-blocks of size at least $2\times 2$ and whose adjacent $k$-tuples to the right are also linearly dependent so will not be picked in the completion to a basis of $\C^k$. Counting columns, these considerations imply that
\begin{align*}
2k + 2m_\lambda + 2l_\lambda - 2\dim V_\lambda &= d + 2N \\
& \ge 2k + \dim U + 2(l_\lambda -\dim V_\lambda) +2N,
\end{align*}
i.e. $0 \ge 2N$ which is a contradiction.

We proceed now to the subcase where the $\lambda$ that satisfies \eqref{star} is non-zero and the $N$ special column vectors of $A$ are assigned to standard unit vectors of the form $e_{j_p}$, such that each $j_p$th row of $A$ contains the last row of a $\lambda$-block of $A_2$ of size at least $2\times 2$. Suppose the $i$th column of $A$ contains the $2$nd column of a $\lambda$-block of $A_2$. We choose $\ell$ in exactly the same way as in the previous subcase. The $\ell$th column of $A$ will contain a leading column of a $\lambda$-block of $A_2$ or $A_3$ exactly as above, otherwise we are led to the same contradiction. With this choice we have
\begin{equation} \label{pair2}
T(e_i, e_\ell) = e_{i-k-1} \wedge e_{\ell-k} + \left(\begin{array}{c} 0 \\ \vdots \\ 0 \\ {\bf a} \end{array}\right) \wedge e_{i-k},
\end{equation}
with ${\bf a}\in\C^k$. We delete the $(i-k-1)$th and $(\ell - k)$th rows and $(i-1)$th and $\ell$th columns and move to the next step. The second term in the right hand side of \eqref{pair2} will not contribute to the final wedge, since the vector $(0,\ldots ,0,{\bf a})^\top$ will cancel when wedged with
\[
\bigwedge_{j=d-k+1}^d e_j,
\]
which will be produced from the algorithm of Case 1, once we have reduced to that case. This step leaves $N$ unchanged, however it reduces $d$ by $2$ and the size a $\lambda$-block of $A_2$ by $1$, until eventually we will fall into the previous subcase.

Finally, we turn our attention to the subcase of the $\lambda$ satisfying $\eqref{star}$ being equal to zero. Then \eqref{star} becomes
\begin{equation} \label{star0}
k_1 + 2k_2 = \frac{d}{2} +N.
\end{equation}
We have precisely $k_2$ $0$-blocks in $A_2$. Let the $j_p$th row, $1\le p\le k_2$, be the last row of the $p$th $0$-block of $A_2$. Then, the span of the columns of $A_2$ is equal to 
\[
{\rm span} \{e_i : 1\le i\le \dim U, i\not= j_p, 1\le p\le k_2\}
\]
which has dimension $\dim U - k_2$. Hence the columns of $A_1$ and $A_2$ together form a linearly independent set, otherwise the dimension of the image of the matrix $(A_1|A_2)$ would be strictly less than $\dim U$, which would mean that $\dim \ker (A_1|A_2) >k_2$, contradicting the fact that $A$ is generic (i.e. has $k$-dimensional kernel). Likewise, the columns of $A_1$ together with ${\rm span} \{e_i : 1\le i\le \dim U, i\not= j_p, 1\le p\le k_2\}$ are a linearly independent set. Furthermore, we can assign a distinct column of $A_1$ to each $e_{j_p}, 1\le p\le k_2$. We claim that at least $2$ $0$-blocks of $A_2$ are of size $1\times 1$. Otherwise, if at most $1$ $0$-block of $A_2$ is of size $1\times 1$, by counting columns of $A$ and using \eqref{span}, we have 
\[
d\ge 2k + 1 + 2(k_2-1) = 2k_1 + 4k_2 -1.
\]
Then by \eqref{star0},
\[
\frac{d}{2} +N = k_1 + 2k_2 \le \frac{d}{2} + \frac{1}{2},
\]
contradicting $N\ge 1$.

Suppose that we have $1\times 1$ $0$-blocks of $A_2$ in columns $j_p+k$ and $j_q+k$ of $A$ and that the $i$th column vector of $A$, say $({\bf b}, 0, \ldots , 0)^\top$, for some $k_1+1\le i\le k_1 +k_2$, is assigned to $e_{j_p}$. We then use
\[
T(e_i, e_{j_q+k}) = \left(\begin{array}{c} {\bf b} \\ 0 \\ \vdots \\ 0 \end{array}\right) \wedge e_{j_q}
\]
and delete columns $j_p+k$ and $j_q+k$ and rows $j_p$ and $j_q$ of $A$ and $B$. We also replace the columns of $A$ that were assigned to $e_{j_p}$ and $e_{j_q}$ by columns of zeros. The above deletions/replacements have the effect of decreasing $k_2$ by $2$ and increasing $k_1$ by $2$, which overall decreases the left hand side of \eqref{star0} by $2$ as required. Moreover, by counting columns of $A$ and using \eqref{span}, we have $2k_1+3k_2 \le d$, which together with \eqref{star0} implies
\[
k_1 + k_2 + N \le \frac{d}{2},
\]
i.e. even though the sum $k_1+k_2$ remains unchanged, we can perform the required $N$ steps just described, without violating condition \eqref{rank}. \qed

%
\begin{lemma}\label{lemma:order_of_vanishing}
Let $\Sigma$ be well-curved. Then the order of vanishing of $\Phi$ along the diagonal $\Delta$ is $d$.
\end{lemma}
\begin{proof}
Let $q$ denote the order of vanishing; it was shown at the end of Section \ref{subsection:factorisation} that $q \geq d$. By \eqref{eq:F_tilde_F_relation}, \eqref{eq:B=F(A)} and \eqref{eq:B_equivalent_definition} we have that 
\begin{align*}
&(X_1 Y_1)_{t_1} \cdots (X_{k-1} Y_{k-1})_{t_{k-1}} \Phi(t,\ldots, t) \\
&= \tilde{\mathcal{F}}[\nabla^2 \varphi_1(t), \nabla^2 \varphi_2(t)](X_1, Y_1; \ldots; X_{k-1}, Y_{k-1}). 
\end{align*} 
Since $\Sigma$ is well-curved, the pair $(\nabla^2 \varphi_1(t), \nabla^2 \varphi_2(t))$ is $\rho$-semistable; by Proposition \ref{lemma:semistability_preservation} it is also $(\rho^L \times \sigma)$-semistable and therefore Proposition \ref{prop:F_not_vanishing} applies, showing that $q \leq d$ and therefore $q=d$.
\end{proof}




\end{document}